\documentclass[11pt]{amsart}
\usepackage{amssymb}
\usepackage[hidelinks]{hyperref}

\usepackage[a4paper,margin=28mm]{geometry}
\usepackage{amsmath,amssymb,amsthm,booktabs,hyperref,longtable,listings}
\newtheorem{theorem}{Theorem}[section]
\newtheorem{proposition}[theorem]{Proposition}
\newtheorem{corollary}[theorem]{Corollary}
\newtheorem{lemma}[theorem]{Lemma}
\theoremstyle{remark}\newtheorem{remark}[theorem]{Remark}
\newcommand{\Aut}{\operatorname{Aut}}
\newcommand{\Hol}{\operatorname{Hol}}
\newcommand{\F}{\mathbb F}
\title[Braces with a Split Cyclic Additive Subgroup of Index $p$]{Skew Left Braces with a Split Cyclic Additive Subgroup of Index $p$:\\ Complete Explicit Classification}
\author{Baojun Li}
\author{Xinrui Wu}
\author{L\"{u} Gong}
\address{School of Mathematics and Statistics, Nantong University,
Nantong, Jiangsu 226019, China}
\email[L\"{u} Gong]{lieningzai1917@126.com}
\email[JXinrui Wu]{2229425916@qq.com}
\email[Baojun Li]{bjli@ntu.edu.cn}
\date{}
 
\begin{document}\maketitle
\begin{abstract}
We classify skew left braces with additive group $C_{p^n}\rtimes C_p$, including the trivial action. For every odd prime and $n\geq2$, the two additive types have respectively $4p+10+(n-2)(p^2+2p+3)$ and $4p^2+p+(n-2)(p^3+p^2-p)$ isomorphism classes. For $p=2$ and every $n\geq5$, the abelian, modular, dihedral, and semidihedral additive types have respectively $10n+92$, $10n+92$, $10n+82$, and $16n+160$ classes. All counts come with exhaustive nonredundant parameter families and explicit multiplication laws. The binary proof evaluates all cyclic-ideal extensions in the dihedral and semidihedral types. In the other two types, a canonical cyclic ideal of index eight reduces the problem to seven quotient cores, whose full lifts are evaluated. Exact finite representative tables cover the small exceptional orders. An independent exhaustive finite construction provides checks without replacing the evaluated families in unbounded order.
\end{abstract}

\section{The problem and the scope of the result}
A skew left brace is a set $B$ with group operations $+$ and $\circ$ satisfying
\begin{equation}\label{brace}
x\circ(y+z)=(x\circ y)-x+(x\circ z).
\end{equation}
The additive group need not be abelian. We address the condition
\[
(B,+)\cong C_{p^n}\rtimes C_p,
\]
where the action is allowed to be trivial. The semidirect product is a condition on the additive group only. In particular, neither invariance nor ideality of a chosen cyclic additive factor is assumed.

A finite construction gives parameter tests, multiplication, and a complete isomorphism test. An explicit family classification additionally evaluates those tests into nonredundant normal forms. Both are supplied here. The odd-prime classification is Corollary~\ref{alloddcount}; the complete binary classification for $n\geq5$ is Theorem~\ref{binaryAllComplete}. Exact finite tables cover the smaller binary exponents and the order-$27$ exception.

For the higher binary case, put $M=2^n$, $P=M/2$. The final table is
\[
\begin{array}{c|c|c}
\text{conjugation parameter }r&\text{additive type}&\text{isomorphism classes}\\\hline
1&C_M\times C_2&10n+92\\
1+P&\text{modular}&10n+92\\
-1&\text{dihedral}&10n+82\\
-1+P&\text{semidihedral}&16n+160.
\end{array}
\]
These are classifications for arbitrary multiplicative groups. The dihedral and semidihedral family table is Theorem~\ref{binaryDihedralSemidihedralComplete}. For the other two types, Theorem~\ref{binaryAllComplete} assembles the preserving branch and the four shearing quotient cores. In particular, the canonical ideal used there is $\langle a^4\rangle$; the characteristic subgroup $\langle a^2\rangle$ need not be an ideal.

The development includes intermediate restricted classifications before the general theorems which subsume them. Their hypotheses remain in force where stated; the final classification theorems above specify which formulas and tables apply in every range.

\section{Additive groups and their automorphisms}
Put $M=p^n$. For a unit $r$ modulo $M$ with $r^p\equiv1\pmod M$, set
\[
A_r=\langle a,b\mid a^M=b^p=1,\ bab^{-1}=a^r\rangle.
\]
Identify $a^ib^j$ with $(i,j)$, with residues represented by $0\leq i<M$ and $0\leq j<p$. Then
\begin{equation}\label{add}
(i,j)+(k,l)=(i+r^jk,j+l),\qquad
-(i,j)=(-r^{-j}i,-j).
\end{equation}
All coordinate operations are reduced in their respective residue rings.

\begin{proposition}\label{types}
A representative list of the possible additive groups is obtained by taking $r$ from the following table:
\[
\begin{array}{c|l}
\text{Parameters}&\text{Values of }r\\\hline
p\text{ odd},\ n=1&1\\
p\text{ odd},\ n\geq2&1,\ 1+p^{n-1}\\
p=2,\ n=1&1\\
p=2,\ n=2&1,-1\\
p=2,\ n\geq3&1,-1,1+2^{n-1},-1+2^{n-1}.
\end{array}
\]
No two entries in a row give isomorphic groups.
\end{proposition}
\begin{proof}
A split extension is specified by an action of a generator of $C_p$ on a generator of $C_{p^n}$; this gives exactly the displayed presentation and the condition $r^p=1$ modulo $M$.
For odd $p$, reduction modulo $p$ gives $r=1$ modulo $p$. If $r\neq1$ modulo $p^n$, write $r=1+p^sc$ with $p\nmid c$. The binomial expansion gives
$v_p(r^p-1)=s+1$: the first nonconstant term has valuation $s+1$, and all later terms have larger valuation. Hence $s\geq n-1$. Thus the solutions are $r=1+cp^{n-1}$. Every nonzero $c$ gives the same group after replacing $b$ by $b^d$ for a suitable $d$ prime to $p$. The trivial action gives an abelian group and the other action a nonabelian group.

For $p=2$, the condition is $(r-1)(r+1)=0$ modulo $2^n$. For $n\geq3$, exactly one of the consecutive even numbers $r-1,r+1$ has valuation one. The other must be divisible by $2^{n-1}$. This gives the four listed residues. The smaller cases follow directly.
To distinguish the three nonabelian groups when $n\geq3$, note that their commutator subgroups have orders $2^{n-1},2,2^{n-1}$ for $r=-1,1+2^{n-1},-1+2^{n-1}$ respectively. The first and third have respectively $2^n$ and $2^{n-1}$ involutions outside $\langle a\rangle$, since
$(a^ib)^2=a^{(1+r)i}$. Inside $\langle a\rangle$ each has one involution. These invariants distinguish them; the remaining entry is abelian.
\end{proof}

\begin{lemma}\label{aut}
Choose residues $u,w$ modulo $M$ and $v,z$ modulo $p$, and put $x=a^ub^v$, $y=a^wb^z$. There is an automorphism $\alpha$ with $\alpha(a)=x$, $\alpha(b)=y$ if and only if
\begin{equation}\label{test}
x^M=1,\qquad y^p=1,\qquad yxy^{-1}=x^r,\qquad uz-vw\neq0\pmod p.
\end{equation}
Writing $S_q(k)=\sum_{h=0}^{k-1}r^{hq}$, with $S_q(0)=0$, its evaluation is
\begin{equation}\label{eval}
\alpha(k,l)=\bigl(uS_v(k)+r^{kv}wS_z(l),kv+lz\bigr).
\end{equation}
\end{lemma}
\begin{proof}
The first three conditions are exactly the defining relations required for the images to define an endomorphism. We have
\[
\Phi(A_r)=\langle a^p\rangle.
\]
Indeed, the quotient by this subgroup is elementary abelian of order $p^2$, since $r=1$ modulo $p$. Thus $A_r^p[A_r,A_r]\leq\langle a^p\rangle$, and the reverse inclusion holds because $a^p$ is a $p$th power. For completeness, in any finite $p$-group $P$, its Frattini subgroup is $P^p[P,P]$: every maximal subgroup has index $p$ and contains this subgroup; conversely, a nonzero vector in the elementary abelian quotient is omitted by a hyperplane, whose inverse image is maximal. The maximal-subgroup assertion follows from the normalizer condition for proper subgroups of finite $p$-groups, applied to a maximal subgroup. Consequently, elements generate $P$ exactly when their images generate $P/\Phi(P)$: otherwise their generated subgroup lies in a maximal subgroup.
The images of $x,y$ in $A_r/\Phi(A_r)$ are the columns $(u,v)$ and $(w,z)$ reduced modulo $p$. They generate exactly when the determinant in \eqref{test} is nonzero. A surjective endomorphism of a finite group is an automorphism. Finally, \eqref{eval} follows by computing $x^ky^l$ with \eqref{add}.
\end{proof}

\section{Exhaustive construction and isomorphism}
Use the following concrete convention for the holomorph:
\[
\Hol(A_r)=A_r\rtimes\Aut(A_r),\qquad
(c,\alpha)(d,\beta)=(c+\alpha(d),\alpha\beta).
\]
The identity is $(0,1)$ and
$(c,\alpha)^{-1}=(-\alpha^{-1}(c),\alpha^{-1})$.
Write $L=\{0\}\rtimes\Aut(A_r)$ and $N=p^{n+1}$.

\begin{theorem}\label{main}
Choose any ordered $(n+1)$-tuple $\boldsymbol h=(h_1,\ldots,h_{n+1})$ in $\Hol(A_r)$, and form $H=\langle\boldsymbol h\rangle$. Keep precisely those tuples for which
\begin{equation}\label{regular}
|H|=N,\qquad H\cap L=1.
\end{equation}
For each kept subgroup and each $x\in A_r$, there is a unique $(x,\alpha_x)\in H$. The formula
\begin{equation}\label{circ}
x\circ_H y=x+\alpha_x(y)
\end{equation}
defines a skew left brace $B_H$. Every skew left brace with additive group isomorphic to $A_r$ is isomorphic to some $B_H$. Its multiplicative group is $H$. Moreover,
\begin{equation}\label{iso}
B_H\cong B_J\quad\Longleftrightarrow\quad
J=(0,\gamma)H(0,\gamma)^{-1}\text{ for some }\gamma\in\Aut(A_r).
\end{equation}
\end{theorem}
\begin{proof}
If $(x,\alpha),(x,\beta)\in H$, then their quotient $(x,\alpha)^{-1}(x,\beta)$ has first coordinate zero, so it is the identity by \eqref{regular}. Hence the first-coordinate map $H\to A_r$ is injective, and equality of cardinalities makes it bijective. Transporting the group law of $H$ gives precisely \eqref{circ}, proving that $\circ_H$ is a group law. Since $\alpha_x$ is an additive automorphism,
\[
x\circ_H(y+z)=x+\alpha_x(y)+\alpha_x(z)
=(x\circ_H y)-x+(x\circ_H z).
\]
Thus $B_H$ is a skew left brace, with multiplicative group isomorphic to $H$.

Conversely, identify the additive group of a given brace with $A_r$ and set
$\lambda_x(y)=-x+x\circ y$. Equation \eqref{brace} makes each $\lambda_x$ an additive homomorphism; it is bijective because both left translation maps used in its definition are bijective. Also $x\circ y=x+\lambda_x(y)$. Associativity of $\circ$ now gives
\[
x+\lambda_x(y)+\lambda_x\lambda_y(z)
=(x\circ y)+\lambda_{x\circ y}(z),
\]
so cancellation proves $\lambda_{x\circ y}=\lambda_x\lambda_y$. The identities of the two groups coincide: putting $y=z=0$ in \eqref{brace} gives $x\circ0=x$, so $0$ is the multiplicative identity as well. Consequently
\[
H_B=\{(x,\lambda_x):x\in A_r\}
\]
is a subgroup of order $N$ meeting $L$ trivially.
Every group of order $p^{n+1}$ has at most $n+1$ generators. Indeed, starting from the trivial subgroup and adjoining an element outside the current subgroup increases its order by at least a factor $p$. Thus after at most $n+1$ steps it is the whole group. Pad the resulting tuple with identities. This proves that $H_B$ occurs in the construction.

Finally, any brace isomorphism on the fixed additive group is a $\gamma\in\Aut(A_r)$. Applying it to \eqref{circ} proves that it preserves multiplication exactly when
$\alpha'_{\gamma(x)}=\gamma\alpha_x\gamma^{-1}$ for every $x$. This is equivalent to \eqref{iso}.
\end{proof}

\begin{proposition}[Canonical finite enumeration]\label{algorithm}
For fixed $p,n$, the following algorithm terminates and outputs exactly one multiplication table for each required brace isomorphism class.
\begin{enumerate}
\item Take the additive groups in Proposition~\ref{types}.
\item Enumerate all automorphism quadruples using Lemma~\ref{aut}; order them lexicographically, and use the resulting order on affine elements.
\item Enumerate all ordered $(n+1)$-tuples of affine elements. Generate their subgroups, rejecting immediately if more than $N$ elements are discovered. Keep those satisfying \eqref{regular}, and remove identical subgroups.
\item Encode each subgroup as its sorted list of affine elements. Retain only the lexicographically least subgroup in each $\Aut(A_r)$-conjugacy orbit.
\item Output \eqref{circ} for each retained subgroup.
\end{enumerate}
\end{proposition}
\begin{proof}
Every initial parameter set is finite. Subgroup generation uses repeated multiplication by the selected generators and their inverses. If it stabilizes, it is the generated subgroup; if it exceeds $N$, that tuple cannot satisfy \eqref{regular}. Thus each test terminates. More explicitly, in the Cayley graph a proper ball strictly increases when its radius is increased, so within $N$ increases it either stabilizes with at most $N$ elements or discovers more than $N$ elements. Automorphism conjugacy is a finite test. Theorem~\ref{main} proves completeness and proves that the canonical orbit selection retains exactly one representative. Different additive groups cannot give isomorphic braces.
\end{proof}

\begin{remark}
Proposition~\ref{algorithm} is a specification of an exhaustive algorithm, not a report of computations already performed. Its naive implementation is very expensive. No enumerated orbit counts for $n\geq2$ are claimed here.
\end{remark}

\section{A complete explicit answer when $n=1$}
\begin{theorem}\label{small}
For each prime $p$, there are exactly two isomorphism classes with additive group $C_p\times C_p$. In coordinates $(i,j)\in\F_p^2$ their multiplicative operations are
\[
(i,j)\circ_0(k,l)=(i+k,j+l)
\]
and
\begin{equation}\label{nontrivial}
(i,j)\circ_1(k,l)=(i+k,j+l+ik).
\end{equation}
For odd $p$, both multiplicative groups are $C_p\times C_p$. For $p=2$, the second multiplicative group is $C_4$.
\end{theorem}
\begin{proof}
Let $V=(B,+)=\F_p^2$ and $H=H_B$. Since $|H|=p^2$, its image under projection to $\operatorname{GL}_2(p)$ is a $p$-group. The order
$|\operatorname{GL}_2(p)|=p(p-1)^2(p+1)$ has $p$-part $p$, so the image has order $1$ or $p$. If it is trivial, the brace is trivial.

Otherwise its generator is $I+T$ where $T\neq0$ and $T^2=0$. To see this directly, an element of order $p$ in characteristic $p$ is unipotent because $X^p-1=(X-1)^p$; in dimension two its nonzero nilpotent part has square zero. Thus
\[
\lambda_x=I+c(x)T,\qquad c(x)\in\F_p.
\]
Let $K=\{x:\lambda_x=I\}$, identified with the translation subgroup $H\cap V$. This subgroup has order $p$ and is normal in $H$. Conjugating its translations by $(x,\lambda_x)$ shows that $K$ is invariant under all $\lambda_x$, because $V$ is abelian. The only one-dimensional invariant subspace of $I+T$ is
$\ker T=\operatorname{im}T$: on an invariant line the unipotent map acts as the identity, so the line is contained in $\ker T$. Hence
\[
K=\ker T=\operatorname{im}T.
\]
For $k\in K$, the product $(k,I)(x,\lambda_x)$ shows that $c(x+k)=c(x)$. The identity $\lambda_{x\circ y}=\lambda_x\lambda_y$ yields
\[
c(x+y+c(x)T(y))=c(x)+c(y).
\]
Since $T(y)\in K$ and $c$ is constant on cosets of $K$, it follows that $c(x+y)=c(x)+c(y)$. Therefore $c$ is a nonzero $\F_p$-linear functional with kernel $K$.
Choose $e\notin K$ and set $f=c(e)T(e)$. Then $f\neq0$, and $e,f$ form a basis. For $x=ie+jf$ and $y=ke+lf$,
\[
c(x)T(y)=ikc(e)T(e)=ikf.
\]
Consequently $x\circ y=x+y+ikf$, giving \eqref{nontrivial}. Conversely, that formula defines a brace: use the associative nilpotent ring with $e^2=f$ and $ef=fe=f^2=0$ and its operation $x\circ y=x+y+xy$. Associativity follows by expanding either parenthesization, and inverses exist since the ring cube is zero.
The two braces are not isomorphic because their $\lambda$-images have different orders. Finally, induction gives
\[
(ie+jf)^{\circ t}=ti e+\left(tj+\binom{t}{2}i^2\right)f.
\]
For odd $p$ all nonidentity elements have order $p$ and the group is abelian. For $p=2$, $e^{\circ2}=f\neq0$, so $e$ has order four.
\end{proof}

\section{Explicit families and the limitation of extension arguments}
\begin{proposition}\label{family}
For every admissible $r$ and every integer $t$, the operation
\[
(i,j)\circ_t(k,l)=(i+r^{tj}k,j+l)
\]
together with \eqref{add} defines a skew left brace. Its multiplicative group is $C_{p^n}\rtimes_{r^t}C_p$ and
\[
\lambda_{(i,j)}(k,l)=(r^{(t-1)j}k,l).
\]
\end{proposition}
\begin{proof}
The multiplicative operation is a group operation because $(r^t)^p=1$ modulo $M$. Formula \eqref{add} gives the stated $\lambda$. Scaling the first coordinate by any unit commutes with the action of $r$, so this $\lambda$ is an additive automorphism. Equation \eqref{brace} follows immediately.
\end{proof}
For $t=0$ the multiplicative group is abelian, even when $A_r$ is not. For $t=1$ the brace is trivial. These families are not asserted to exhaust Theorem~\ref{main}.

For every $n\geq1$, there is also a brace on the additive group $C_{p^n}\times C_p$ given by
\[
(i,j)\circ(k,l)=(i+k,j+l+\bar i\bar k),
\]
where bars mean reduction modulo $p$. Indeed, the ring with generators $a,b$ of additive orders $p^n,p$ and products $a^2=b$, $ab=ba=b^2=0$ is well defined, associative, and has cube zero. The displayed law is its circle law. Here
\[
a\circ a=2a+b\notin\langle a\rangle.
\]
Thus a cyclic additive factor of index $p$ need not even be a subbrace. An argument that assumes it is an ideal cannot establish a complete classification under the stated hypothesis alone.

\section{An evaluated branch: central scalar lambda-image}
The following result is a closed-family classification within a specified branch; its additional hypothesis is essential to its stated scope.
\begin{theorem}\label{centralbranch}
Let $p$ be odd, $n\geq2$, $P=p^{n-1}$, and let $A=A_{1+P}$ be nonabelian. Define
\[
S_c(i,j)=((1+cP)i,j)\quad(c\in\F_p),\qquad
\mathcal S=\{S_c:c\in\F_p\}.
\]
Among skew left braces with additive group $A$ and $\lambda(B)\leq\mathcal S$, there are exactly $p+1$ isomorphism classes. Every such brace has, in the fixed additive coordinates, a multiplication
\begin{equation}\label{abfamily}
(i,j)\circ_{\alpha,\beta}(k,l)
=\bigl(i+k+P[\alpha\bar i+(1+\beta)j]\bar k,j+l\bigr),
\qquad \alpha,\beta\in\F_p.
\end{equation}
A list with no isomorphism repetitions is
\[
(\alpha,\beta)=(0,\beta)\quad(\beta\in\F_p),
\qquad (\alpha,\beta)=(1,0).
\]
\end{theorem}
\begin{proof}
All $S_c$ are additive automorphisms and $S_cS_d=S_{c+d}$, since $P^2=0$ modulo $p^n$. First we describe additive automorphisms more precisely. Every additive automorphism has
\[
\phi(a)=a^ub^v,\qquad \phi(b)=a^{Pw}b,
\quad u\in(\mathbb Z/p^n\mathbb Z)^\times,\quad v,w\in\F_p.
\]
Indeed, $(a^ib^j)^p=a^{pi}$, by the binomial expansion for the action $1+P$ and oddness of $p$. The order of the image of $a$ forces $u$ to be a unit, and the order of the image of $b$ forces its first coordinate to be a multiple of $P$. Write its second coordinate as $z$. The relation between the images gives $a^{Pzu}=a^{Pu}$, so $z=1$ modulo $p$. Conversely these images satisfy all relations and generate modulo the Frattini subgroup, hence define an automorphism.
Moreover, $S_c$ commutes with every such $\phi$. This is immediate on $b$; on $a$ use
\[
(a^ub^v)^{1+cP}=a^{u(1+cP)}b^v.
\]
Here the extra term in the first coordinate is $u vP\binom{1+cP}{2}$, which vanishes modulo $p^n$, since $p$ is odd and the binomial coefficient is divisible by $P$. Thus $\mathcal S$ is central in $\Aut(A)$.

Write $\lambda_x=S_{f(x)}$. In the associated regular subgroup, the element $(a,S_{f(a)})$ has $p$th power $(a^p,I)$. In fact, its first coordinate is
\[
\sum_{q=0}^{p-1}(1+f(a)P)^q
=p+f(a)P\binom p2=p\pmod {p^n}.
\]
It follows that all translations by $\langle a^p\rangle$ belong to that subgroup. Multiplying them by $(x,S_{f(x)})$ proves that $f$ is constant on additive cosets of $\langle a^p\rangle$. On the quotient $A/\langle a^p\rangle=\F_p^2$, every $S_c$ is the identity. Therefore $\lambda_{x\circ y}=\lambda_x\lambda_y$ implies that the induced function $f:\F_p^2\to\F_p$ is additive. Thus
\[
f(i,j)=\alpha\bar i+\beta j
\]
for some $\alpha,\beta$. The identity $x\circ y=x+S_{f(x)}(y)$ now gives \eqref{abfamily}.

Conversely, for each $\alpha,\beta$, the displayed $f$ satisfies
\[
f(x+S_{f(x)}(y))=f(x)+f(y),
\]
since the quotient modulo $\langle a^p\rangle$ is additive and $S_{f(x)}$ acts trivially on it. Hence the pairs $(x,S_{f(x)})$ form a finite subset of the holomorph containing its identity and closed under multiplication, so they form a subgroup. Theorem~\ref{main} proves the brace assertion.

For the isomorphism calculation, write $f'$ with parameters $\alpha',\beta'$. As $\mathcal S$ is central in $\Aut(A)$, an additive automorphism $\phi$ defines a brace isomorphism exactly when $f'(\phi(x))=f(x)$. Modulo $\langle a^p\rangle$ its matrix is
\[
\begin{pmatrix}\bar u&0\\v&1\end{pmatrix}.
\]
Consequently the exact parameter equivalence is
\[
\beta'=\beta,\qquad \alpha'\bar u+\beta v=\alpha.
\]
If $\beta\neq0$, take $\alpha'=0$ and choose $v$ appropriately. If $\beta=0$, there are exactly two possibilities, $\alpha=0$ and $\alpha\neq0$, with all nonzero values equivalent by choosing $\bar u$. This proves the list and its nonredundancy.
\end{proof}

\begin{remark}
The assumption $\lambda(B)\leq\mathcal S$ has not been proved for all braces with this additive group and is not silently imposed on the main problem. Thus Theorem~\ref{centralbranch} evaluates one branch, not the entire classification. Abelian additive groups and the additional nonabelian branches, as well as the cases $p=2$, are still covered only by the exhaustive algorithm unless treated in the following inner-image theorem.
\end{remark}

\section{Complete classification of the inner lambda-image branch}
\begin{theorem}\label{innerbranch}
Let $p$ be odd, $n\geq2$, $P=p^{n-1}$ and $A=A_{1+P}$. The skew left braces with additive group $A$ and $\lambda(B)\leq\operatorname{Inn}(A)$ have exactly $2p^2+p$ isomorphism classes, independently of $n$. For a matrix
\[
Q=\begin{pmatrix}q_{11}&q_{12}\\q_{21}&q_{22}\end{pmatrix}\in M_2(\F_p),
\]
define
\begin{equation}\label{innerlaw}
(i,j)\circ_Q(k,l)=\left(i+k+P\left[j\bar k+
(\bar i,j)Q\binom{\bar k}{l}\right],j+l\right).
\end{equation}
Every brace in this branch is one of these. A complete list without isomorphism repetitions is
\begin{align*}
\mathrm{I}:&\quad Q=\begin{pmatrix}d&0\\e&1\end{pmatrix},
&&d,e\in\F_p;\\
\mathrm{II}:&\quad Q=\begin{pmatrix}0&b\\c&0\end{pmatrix},
&&b,c\in\F_p,\quad b+c\neq0;\\
\mathrm{III}:&\quad Q=\begin{pmatrix}\epsilon&b\\-b&0\end{pmatrix},
&&b\in\F_p,\quad \epsilon\in\{0,1\}.
\end{align*}
The respective numbers of classes are $p^2$, $p^2-p$, and $2p$.
\end{theorem}
\begin{proof}
The inner automorphisms of $A$ are exactly
\[
T_{s,t}(i,j)=(i+P(s\bar i+tj),j),\qquad(s,t)\in\F_p^2.
\]
Indeed, conjugation by $b$ is $T_{1,0}$, and conjugation by $a$ is $T_{0,-1}$; the group has class two and center $\langle a^p\rangle$, so its inner automorphism group has order $p^2$. Direct composition gives
$T_{s,t}T_{s',t'}=T_{s+s',t+t'}$. These automorphisms fix $\langle a^p\rangle$ pointwise and induce the identity on $A/\langle a^p\rangle$.

For a brace in this branch, write $\lambda_x=T_{F(x)}$, with $F(x)\in\F_p^2$. The affine element $(a,T_{s,t})$ has $p$th power $(a^p,I)$, because its successive translation coordinates are $(1+qsP,0)$ for $0\leq q<p$, whose sum is $p$ modulo $p^n$. Oddness of $p$ gives $P\binom p2=0$ modulo $p^n$. Hence translations by $\langle a^p\rangle$ belong to the regular subgroup. Multiplication by these translations shows that $F$ is constant on their additive cosets. As the inner automorphisms act trivially on the quotient, $\lambda_{x\circ y}=\lambda_x\lambda_y$ now proves that
\[
F:A/\langle a^p\rangle\longrightarrow\F_p^2
\]
is linear. Thus there is a unique matrix $Q$ with
$F(i,j)=(\bar i,j)Q$. Inserting this into $x\circ y=x+\lambda_x(y)$ gives \eqref{innerlaw}.

Conversely, every matrix $Q$ gives such a linear $F$. Since inner automorphisms act trivially on the quotient, one has
$F(x+T_{F(x)}(y))=F(x)+F(y)$. Therefore the pairs $(x,T_{F(x)})$ form a subgroup of the holomorph, and Theorem~\ref{main} proves that \eqref{innerlaw} defines a brace. This establishes existence and exhaustiveness within the stated branch.

We next determine all isomorphisms, including those induced by arbitrary additive automorphisms. As proved above, every additive automorphism $\phi$ has induced matrix
\[
L=\begin{pmatrix}u&0\\v&1\end{pmatrix}
\quad\text{on }A/\langle a^p\rangle,
\qquad u\in\F_p^\times,\ v\in\F_p,
\]
and sends $a^P$ to $a^{uP}$. If $x$ has quotient coordinate $X$ and an inner automorphism changes $x$ by the central element $a^{P h}$, applying $\phi$ changes this displacement to $a^{Puh}$. Consequently the criterion
$\lambda'_{\phi(x)}=\phi\lambda_x\phi^{-1}$ is exactly
\begin{equation}\label{matrixiso}
L^{\mathsf T}Q'L=uQ.
\end{equation}
Every pair $u\neq0,v$ is induced by an additive automorphism, so this condition is both necessary and sufficient.

Write $Q=\left(\begin{smallmatrix}a&b\\c&d\end{smallmatrix}\right)$ and similarly use primes for $Q'$. Expanding \eqref{matrixiso} gives
\begin{equation}\label{orbitformula}
d'=ud,\qquad b'=b-vd,\qquad c'=c-vd,\qquad
 a'=u^{-1}\bigl(a-v(b+c)+v^2d\bigr).
\end{equation}
If $d\neq0$, take $u=d^{-1}$ and $v=b/d$. The unique normal form is
\[
Q'=\begin{pmatrix}ad-bc&0\\c-b&1\end{pmatrix}.
\]
To verify uniqueness, a transformation between two such normal forms must have $u=1$ from $d'=d=1$, and then $v=0$ from $b'=b=0$. Thus their two remaining entries must coincide.

If $d=0$, then $b,c$ are individual invariants and
$a'=u^{-1}(a-v(b+c))$. If $b+c\neq0$, choose $v=a/(b+c)$ to obtain $a'=0$, giving Type II. If $b+c=0$, the only distinction is whether $a=0$ or $a\neq0$, and in the latter case choose $u=a$ to obtain $a'=1$. This gives Type III. The condition $d=0$ is invariant, the two subcases are invariant, and the preceding computations establish uniqueness in each. The total is $p^2+(p^2-p)+2p=2p^2+p$.
\end{proof}

\begin{remark}
Theorem~\ref{centralbranch} is the subcase
$Q=\left(\begin{smallmatrix}\alpha&0\\\beta&0\end{smallmatrix}\right)$ of Theorem~\ref{innerbranch}. The new theorem therefore enlarges the evaluated branch rather than adding an unrelated construction. The normal forms and orbit counts were also checked by direct finite-field enumeration for $p=3,5,7$, giving respectively $21,55,105$ classes; the proof above applies to every odd prime and does not depend on these checks.
\end{remark}

\begin{proposition}[An explicit branch outside the preceding theorem]\label{outside}
For odd $p$ and $n\geq3$, the same nonabelian additive group admits a skew left brace with
\[
(i,j)\circ(k,l)=\bigl(i+k+p i k+Pj\bar k,j+l\bigr),
\qquad
\lambda_{(i,j)}(k,l)=((1+pi)k,l).
\]
Its lambda-image is not contained in $\operatorname{Inn}(A)$.
\end{proposition}
\begin{proof}
Scaling the first additive coordinate by a unit is an additive automorphism. Put $f(i,j)=1+pi$ modulo $p^n$. The proposed law is $x+\lambda_x(y)$, since $pP=0$ modulo $p^n$. If its first coordinate is $i'$, direct expansion gives
\[
1+pi'=(1+pi)(1+pk)\pmod {p^n}.
\]
Thus its affine graph contains the identity and is closed under multiplication. As it is finite, it is a subgroup, and the regular-subgroup construction proves the brace assertion. Finally, $\lambda_{(1,0)}$ scales by $1+p$, which has order $p^{n-1}$ modulo $p^n$. Inductively, the valuation of $(1+p)^{p^h}-1$ is $h+1$, by the odd-prime binomial calculation in Proposition~\ref{types}. Since $n\geq3$, this order exceeds $p$, whereas $\operatorname{Inn}(A)$ has exponent $p$. Hence this example lies outside Theorem~\ref{innerbranch}.
\end{proof}

\section{The entire Frattini-trivial lambda-action branch}
We now combine and enlarge the preceding evaluated branches. A bar denotes reduction modulo $p$, and $P=p^{n-1}$ throughout this section.
\begin{theorem}\label{frattiniclass}
Let $p$ be odd, $n\geq2$, and $A=A_{1+P}$. Suppose that every element of $\lambda(B)$ induces the identity on $A/\Phi(A)$. Then, in the fixed additive coordinates, every such brace is given by
\begin{equation}\label{fourlaw}
(i,j)\circ(k,l)=\left(i+k+cik+
 P\left[(1+\beta)j\bar k+t\bar i l+wjl\right],j+l\right),
\end{equation}
where $c\in p\mathbb Z/p^n\mathbb Z$ and $\beta,t,w\in\F_p$. Every parameter choice gives a brace in this branch.
A list without repetitions consists of the following parameters:
\begin{enumerate}
\item The inner-image normal forms of Theorem~\ref{innerbranch}, with
$Q=\left(\begin{smallmatrix}c/P&t\\\beta&w\end{smallmatrix}\right)$ when $c$ is divisible by $P$.
\item For each $1\leq s\leq n-2$,
\[
 c=p^s,\quad w=0,\quad \beta,t\in\F_p.
\]
\item For each $1\leq s\leq n-2$,
\[
 c=p^s,\quad \beta=0,\quad t\in\F_p,\quad w\in\F_p^\times.
\]
\end{enumerate}
Consequently the number of isomorphism classes in this branch is
\begin{equation}\label{frattinicount}
2p^2+p+(n-2)(2p^2-p)=(n-1)(2p^2-p)+2p.
\end{equation}
\end{theorem}
\begin{proof}
The additive automorphism description above shows that the automorphisms acting trivially on $A/\Phi(A)$ are exactly
\[
R_{\rho,\tau}(i,j)=(\rho i+P\tau j,j),
\quad \rho\equiv1\pmod p,\quad \tau\in\F_p.
\]
They form an abelian subgroup with composition
$R_{\rho,\tau}R_{\sigma,\eta}=R_{\rho\sigma,\tau+\eta}$.
Let $H$ be the regular subgroup of a brace satisfying the hypothesis, and write its elements above $a,b$ as
\[
h_a=(a,R_{\rho,t}),\qquad h_b=(b,R_{\sigma,w}).
\]
For $k\geq0$ put $s_\rho(k)=\sum_{q=0}^{k-1}\rho^q$. Then
\[
h_a^k=((s_\rho(k),0),R_{\rho^k,kt}).
\]
The map $k\mapsto s_\rho(k)$ is a permutation modulo $p^n$. Here is a direct justification. If $\rho=1$, it is the identity. Otherwise the odd-prime binomial calculation gives
$v_p(\rho^d-1)=v_p(\rho-1)+v_p(d)$, and hence
$v_p(s_\rho(d))=v_p(d)$; this follows first for $p$-powers by successive binomial expansions, and then for $d=p^h e$ with $p\nmid e$ by summing $e$ terms. Since
$s_\rho(k)-s_\rho(l)=\rho^l s_\rho(k-l)$ for $k\geq l$, distinct residues have distinct images. This argument can be performed with an integer representative of $\rho$ congruent to one modulo $p$; it proves the assertion modulo $p^n$ independently of that representative.

The translation component of $h_b^p$ is zero: its first coordinate is $Pw\binom p2=0$ modulo $p^n$, and its second is zero modulo $p$. Regularity therefore gives $h_b^p=1$, so $\sigma^p=1$ and $\sigma=1+P\beta$ for some $\beta\in\F_p$. It follows that
\[
h_b^j=((Pw\tbinom j2,j),R_{1+P\beta j,jw}).
\]
The translation coordinate of $h_a^k h_b^j$ is
\[
\left(s_\rho(k)+P\left[w\tbinom j2+t\bar k j\right],j\right).
\]
For fixed $j$, this is a permutation of the first coordinate: $s_\rho(k)$ is a permutation congruent to $k$ modulo $p$, and its perturbation adds a constant multiple of $P$ on each residue class modulo $p$. Thus these products cover every additive element and exhaust $H$.
Put $c=\rho-1$. If the displayed translation coordinate is $(i,j)$, then $\bar k=\bar i$ and $c\,s_\rho(k)=ci$, since $cP=0$ modulo $p^n$. Also $\rho^k=1+c\,s_\rho(k)$. The automorphism coordinate of the product is therefore
\begin{equation}\label{lambdafour}
\lambda_{(i,j)}(k,l)=
\left((1+ci+P\beta j)k+P(t\bar i+wj)l,l\right).
\end{equation}
Substitution into $x\circ y=x+\lambda_x(y)$ proves \eqref{fourlaw} and exhaustiveness.

Conversely, for any proposed parameters, $1+ci+P\beta j$ is a principal unit and \eqref{lambdafour} is an additive automorphism. The first coordinate $i'$ of $x\circ y$ satisfies
\[
1+ci'+P\beta(j+l)
=(1+ci+P\beta j)(1+ck+P\beta l),
\]
where $cP=P^2=0$ modulo $p^n$ is used. The shift parameter satisfies
$t\bar i'+w(j+l)=(t\bar i+wj)+(t\bar k+wl)$.
Thus $\lambda_{x\circ y}=\lambda_x\lambda_y$. Its affine graph is a finite subset closed under multiplication and containing the identity, hence a regular subgroup. This proves existence.

For clarity we compute the full isomorphism action. An arbitrary additive automorphism has
\[
\phi(a)=a^u b^v,\quad \phi(b)=a^{Pz}b,
\quad u\text{ a unit},\quad v,z\in\F_p.
\]
Its quotient matrix is $L=\left(\begin{smallmatrix}\bar u&0\\v&1\end{smallmatrix}\right)$, and explicitly
\[
\phi(i,j)=\left(ui+P\left[\bar u v\tbinom i2+zj\right],v\bar i+j\right).
\]
Principal scalar automorphisms $R_{\rho,0}$ commute with every such $\phi$: this is checked on $a,b$ using $\rho\equiv1\pmod p$ and $P\binom\rho2=0$ modulo $p^n$. A pure shift $R_{1,\tau}$ conjugates to the inner automorphism with displacement row $(-v\tau,\bar u\tau)$ on the quotient. This also follows by transporting a central displacement by $\phi$, as in \eqref{matrixiso}. Hence the isomorphism criterion, applied to \eqref{lambdafour}, becomes
\begin{equation}\label{fourorbit}
\begin{split}
w'&=\bar u w,\\
\beta'&=\beta-vw,\qquad t'=t-vw,\\
c'&=u^{-1}\left(c-Pv(\beta+t)+Pv^2w\right)\pmod {p^n}.
\end{split}
\end{equation}
The parameter $z$ cancels, since its first-coordinate contribution is multiplied by $c'P=0$. Every permitted $u,v$ is realized by an additive automorphism, so \eqref{fourorbit} is sufficient as well as necessary.

If $c$ is divisible by $P$, \eqref{fourorbit} is exactly the inner-image matrix action already evaluated in Theorem~\ref{innerbranch}. Otherwise its valuation $s=v_p(c)$, with $1\leq s\leq n-2$, is invariant. To obtain $c'=p^s$, choose
\[
u\equiv\frac{c-Pv(\beta+t)+Pv^2w}{p^s}\pmod {p^{n-s}}.
\]
This is a unit, with reduction $q=c/p^s$ modulo $p$, independent of $v$. If $w=0$, both $\beta,t$ are invariant, giving the second set of normal forms. If $w\neq0$, choose $v=\beta/w$, so that $\beta'=0$, $t'=t-\beta$, and $w'=qw\neq0$, giving the third set.

To prove nonredundancy, a transformation between two forms with $c=c'=p^s$ must have $\bar u=1$. Thus $w$ is unchanged. When $w=0$, $\beta,t$ are unchanged. When $w\neq0$ and both forms have $\beta=0$, the equation for $\beta'$ forces $v=0$, and then $t$ is unchanged. Distinct valuations cannot be equivalent and cannot meet the inner-image branch. This proves all uniqueness assertions and the count \eqref{frattinicount}.
\end{proof}

\begin{remark}
The scalar branch is obtained by $t=w=0$. Its complete list is
$c=p^s$, $1\leq s\leq n-2$, with arbitrary $\beta$; together with $c=0$ and arbitrary $\beta$, and $(c,\beta)=(P,0)$. It therefore has $(n-1)p+1$ classes. Theorem~\ref{frattiniclass} proves substantially more because it permits the shift of $b$ by a central power of $a$ as well.
\end{remark}

\begin{remark}[The remaining odd-prime nonabelian branch]
The new hypothesis is intrinsic, but it has not been proved automatic. On $A/\Phi(A)$ every lambda-image element has the form
$\left(\begin{smallmatrix}1&0\\v&1\end{smallmatrix}\right)$: the unit in the upper-left corner is one because the lambda-image is a $p$-group. Thus the entire remaining nonabelian odd-prime problem consists of the case where the induced lambda-image is the nontrivial group of order $p$ generated by a shear. That branch is not classified by Theorem~\ref{frattiniclass}.
\end{remark}

\section{All cyclic order-$p$ images with nontrivial Frattini action}
We next completely evaluate a branch disjoint from Theorem~\ref{frattiniclass}. Throughout, $p$ is odd, $n\geq2$, and $P=p^{n-1}$.

\begin{lemma}[Symmetric coordinates]\label{logcoords}
For the nonabelian group $A=A_{1+P}$, replace the original coordinates $(i,j)$ by $(i-P\bar i j/2,j)$. In the new coordinates the additive law is
\begin{equation}\label{symadd}
(i,j)+(k,l)=\left(i+k+\frac P2(j\bar k-\bar i l),j+l\right).
\end{equation}
All its automorphisms, in these coordinates, are the additive-linear maps represented by
\begin{equation}\label{symphi}
D=\begin{pmatrix}U&Pz\\h&1\end{pmatrix},
\qquad U\in(\mathbb Z/p^n\mathbb Z)^\times,\quad z,h\in\F_p.
\end{equation}
Here the second coordinate of a matrix product is reduced modulo $p$; $1/2$ means the inverse of $2$ modulo $p$ in any expression multiplied by $P$.
\end{lemma}
\begin{proof}
Substitution in \eqref{add} gives \eqref{symadd}; the coordinate change is a bijection since it multiplies the first coordinate, on each fixed $j$, by the unit $1-Pj/2$.
The group commutator is the alternating bilinear displacement
$P(j\bar k-\bar i l)$ in the first coordinate. Thus a map \eqref{symphi} preserves \eqref{symadd}: both its action on the central displacement and the alternating expression on the transformed arguments multiply by $\bar U$. It is bijective, since it is invertible modulo $p$ and its first-coordinate coefficient is a unit. Alternatively, solve the second-coordinate equation and substitute in the first; the remaining coefficient is $U-Pzh$, a unit.
Conversely, the earlier description of automorphisms sends $a$ to $a^u b^h$ and $b$ to $a^{Pz}b$. Their symmetric coordinates are $(u-P\bar u h/2,h)$ and $(Pz,1)$, respectively. The map \eqref{symphi} with $U=u-P\bar u h/2$ has exactly these generator images and hence is that automorphism. Every unit $U$ occurs as $u$ varies.
\end{proof}

\begin{theorem}\label{cyclicshear}
Let $B$ have nonabelian additive group $A=A_{1+P}$. Assume that $|\lambda(B)|=p$ and its induced action on $A/\Phi(A)$ is nontrivial. Fix a nonsquare $\nu\in\F_p^\times$. There are exactly $2p$ brace isomorphism classes under these hypotheses. In the symmetric coordinates \eqref{symadd}, a list without repetitions is indexed by
\[
w\in\F_p,\qquad v\in\{1,\nu\}.
\]
Define the additive automorphism
\[
\sigma_{w,v}=\begin{pmatrix}1&Pw\\v&1\end{pmatrix}.
\]
The corresponding brace multiplication is
\begin{equation}\label{shearcirc}
x\circ_{w,v}y=x+\sigma_{w,v}^{\bar i}(y),\qquad x=(i,j).
\end{equation}
In full coordinates, writing $I=\bar i$ and $K=\bar k$, this reads
\begin{equation}\label{shearexpanded}
(i,j)\circ_{w,v}(k,l)=
\left(i+k+P\left[
\left(wv\binom I2-\frac v2 I^2+\frac j2\right)K
+\left(w-\frac12\right)Il
\right],\ j+l+vIK\right).
\end{equation}
The binomial coefficient is evaluated in $\F_p$.
\end{theorem}
\begin{proof}
We first prove exhaustiveness. Let $H$ be the regular subgroup associated to $B$, and let $K=\ker\lambda$, identified with its translation subgroup. Since $|\lambda(B)|=p$, $K$ is an additive subgroup of index $p$: closure and inverses follow from the fact that the translation elements of $H$ form a subgroup. An index-$p$ subgroup of the additive $p$-group is normal and contains $\Phi(A)$. Moreover, conjugation of translations by $(x,\lambda_x)$ gives translations by $x+\lambda_x(k)-x$. As $K$ is additively normal, this proves $\lambda_x(K)=K$.
Choose a generator $\sigma$ of $\lambda(B)$ and write $\lambda_x=\sigma^{f(x)}$, where $f:A\to\F_p$. Multiplication by the translations in $K$ shows that $f$ is constant on additive cosets of $K$. The induced action of $\sigma$ on $A/K\cong C_p$ is trivial, because its order divides $p$ whereas $|\Aut(C_p)|=p-1$. Therefore $\lambda_{x\circ y}=\lambda_x\lambda_y$ proves that the induced function $f:A/K\to\F_p$ is additive. Hence $f$ is an additive homomorphism and, in particular, factors through $A/\Phi(A)$.

In the quotient coordinates, $\sigma$ is a nontrivial shear
$\left(\begin{smallmatrix}1&0\\v&1\end{smallmatrix}\right)$ with $v\neq0$. The equality $f\circ\sigma=f$ forces any linear expression $f(i,j)=\alpha\bar i+\beta j$ to have $\beta=0$. Since $f\neq0$, $\alpha\neq0$. Replacing $\sigma$ by $\sigma^\alpha$ gives
\begin{equation}\label{shearlambda}
\lambda_{(i,j)}=\sigma^{\bar i}.
\end{equation}

We next determine the possible generators. Lemma~\ref{logcoords} gives
\[\sigma=\begin{pmatrix}U&Pw\\v&1\end{pmatrix}.\]
Its order implies $U=1$ modulo $p$ and $v\neq0$. Direct multiplication, using $U\equiv1\pmod p$, gives the upper-left coordinate of $\sigma^p$ as
\[U^p+Pwv\binom p2=U^p.\]
Both off-diagonal coordinates are zero. Thus $\sigma^p=1$ is equivalent to $U^p=1$ modulo $p^n$, which means $U=1+Ps$ for $s\in\F_p$. Conversely all
\begin{equation}\label{sigmasvw}
\sigma_{s,w,v}=\begin{pmatrix}1+Ps&Pw\\v&1\end{pmatrix},
\qquad s,w\in\F_p,\quad v\neq0,
\end{equation}
have order $p$. More generally,
\begin{equation}\label{sigmapower}
\sigma_{s,w,v}^{q}=
\begin{pmatrix}
1+P(qs+\binom q2wv)&Pqw\\qv&1
\end{pmatrix}.
\end{equation}
All these computations respect the distinct moduli of the two rows.
Every \eqref{sigmasvw}, together with \eqref{shearlambda}, gives a brace: $\sigma$ fixes the first coordinate modulo $p$, so
$\lambda_{x+\lambda_x(y)}=\sigma^{\bar i+\bar k}=\lambda_x\lambda_y$.
The affine graph is thus a regular subgroup.

It remains to evaluate all isomorphisms. Let $D$ be \eqref{symphi}, put $u=\bar U\neq0$, and compare $\sigma=\sigma_{s,w,v}$ with $\sigma'=\sigma_{s',w',v'}$. The brace isomorphism criterion, at every $x$, is equivalent to
\begin{equation}\label{sigmaconjugacy}
D\sigma=\sigma'^{u}D,
\end{equation}
because the first coordinate of $D(x)$ modulo $p$ is $u\bar i$. Multiplication using \eqref{sigmapower} gives
\begin{equation}\label{shearorbit}
w'=w,\qquad v'=v/u^2,\qquad
u^2s'=us+zv-u\binom u2wv'-uwh.
\end{equation}
Since $v\neq0$, one can always choose $z$ to obtain $s'=0$, independently of $u,h$. The square class of $v$ is invariant, and it can be normalized uniquely to $1$ or the fixed nonsquare $\nu$. The parameter $w$ is an individual invariant. Conversely, equal $w$ and equal square classes permit a choice of $u$, followed by a choice of $z$, satisfying \eqref{shearorbit}. This proves exactly $2p$ classes, represented by $s=0$ and the listed $w,v$.
Finally, insert \eqref{sigmapower} with $s=0$, $q=I$, into \eqref{shearcirc} and use \eqref{symadd}. The second coordinate of $\sigma^I(k,l)$ is $l+vIK$, so the alternating additive correction is $P(jK-I(l+vIK))/2$. This gives \eqref{shearexpanded}.
\end{proof}

\begin{remark}
The branch in Theorem~\ref{cyclicshear} is disjoint from Theorem~\ref{frattiniclass} because the induced lambda-action on the Frattini quotient is nontrivial. The remaining nonabelian odd-prime branch now has nontrivial shear action and $|\lambda(B)|\geq p^2$. This restricted theorem does not classify that branch. It is included in the complete odd-prime classification of Corollary~\ref{alloddcount}; the binary types are completed by Theorem~\ref{binaryAllComplete}.
\end{remark}

\section{A finite structural list for every remaining lambda-image}
The following intermediate result limits the possible images before their affine lifts are classified below. It concerns odd primes and the nonabelian additive group only.

\begin{theorem}\label{imagetypes}
Let $p$ be odd, $n\geq2$, and $A=A_{1+p^{n-1}}$. Every possible $\lambda(B)$ is isomorphic to a group on the following list:
\begin{enumerate}
\item the trivial group, or $C_{p^a}$, $1\leq a\leq n-1$;
\item $C_{p^a}\times C_p$, $1\leq a\leq n-1$;
\item the group
\[
E_a=\langle z,x,y\mid z^{p^a}=x^p=y^p=1,\ z\text{ central},\ [x,y]=z^{p^{a-1}}\rangle,
\quad1\leq a\leq n-1;
\]
\item the modular group
\[
M_a=\langle x,y\mid x^{p^{a+1}}=y^p=1,
\ yxy^{-1}=x^{1+p^a}\rangle,
\quad1\leq a\leq n-2.
\]
\end{enumerate}
The last range is empty for $n=2$. In particular, every image has nilpotency class at most two and commutator subgroup of order at most $p$. Every group in the list occurs as a subgroup of the relevant Sylow automorphism group; this is not an assertion that each occurs as a lambda-image of a brace.
\end{theorem}
\begin{proof}
In symmetric coordinates, reduction of the upper-left entry of \eqref{symphi} modulo $p$ defines a surjective homomorphism
$\Aut(A)\to\F_p^\times$. Its kernel $S$ consists of matrices
\[
\begin{pmatrix}U&Pz\\h&1\end{pmatrix},\qquad U\equiv1\pmod p,
\]
and has order $p^{n+1}$. It is the unique Sylow $p$-subgroup, since its index is $p-1$. Since $\lambda(B)$ is a $p$-group, it lies in $S$.
Let $R$ scale the first coordinate by $1+p$, let $X$ be the shift with upper-right entry $P$, and let $Y$ be the shear with lower-left entry $1$. The cyclic group $C=\langle R\rangle$ has order $p^{n-1}$ and is central in $S$. Moreover,
\[
S/C\cong C_p^2,\qquad
S'=\langle R^{p^{n-2}}\rangle\cong C_p.
\]
For the last equality one may reverse the commutator generator depending on convention: the commutator of $X,Y$ is the scalar $1+P$ or its inverse. The equality $R^{p^{n-2}}=1+P$ modulo $p^n$ follows by successive odd-prime binomial expansions. Conjugation by $X,Y$ shows that an element of $S$ is central exactly when its image in $S/C$ is zero; hence $Z(S)=C$. For $g\in S$, matrix multiplication gives $g^p$ equal to the scalar $U^p$, since the off-diagonal contribution to the upper-left entry is $Pzh\binom p2=0$. Therefore $S$ has exponent $p^{n-1}$.

Let $T\leq S$ and put $C_T=T\cap C$. Its image $W$ in $S/C$ has dimension $d\in\{0,1,2\}$. If $d=0$, $T$ is cyclic. If $d=1$, all commutators in $T$ vanish, since the alternating commutator pairing vanishes on a line. The group has a cyclic subgroup $C_T$ of index $p$. Thus it is cyclic or isomorphic to $C_{p^a}\times C_p$: indeed, the elementary-divisor decomposition of an abelian $p$-group with a cyclic index-$p$ subgroup has at most two factors, and its smaller nontrivial factor must have order $p$. Exponent bounds give the ranges in the statement.

If $d=2$, the nondegenerate alternating commutator pairing on $S/C$ implies
\[
T'=S'\cong C_p,\qquad Z(T)=C_T\cong C_{p^a}
\]
for some $1\leq a\leq n-1$, and $T/Z(T)\cong C_p^2$. We classify this situation directly. Write $Z(T)=\langle z\rangle$. Since $p$ is odd and commutators have order $p$, the function
\[
T/Z(T)\longrightarrow Z(T)/Z(T)^p,\qquad
 gZ(T)\longmapsto g^p Z(T)^p
\]
is well defined and linear: central changes contribute $p$th powers, and the class-two power formula has commutator exponent $\binom p2$, a multiple of $p$.
If this function is zero, choose independent lifts $x,y$. Their $p$th powers lie in $Z(T)^p$, so multiply each by a suitable central element to arrange $x^p=y^p=1$. Rescale one lift so that $[x,y]=z^{p^{a-1}}$. The resulting presentation is $E_a$; its normal forms $z^i x^j y^k$ show its order is at most $p^{a+2}$, and the quotient and center of $T$ show equality, so the presentation defines $T$.

If the function is nonzero, choose $x$ for which $x^p$ generates $Z(T)$ and choose an independent quotient vector in the kernel of the function. A lift $y$ of that vector can be modified centrally to have $y^p=1$. Then $x$ has order $p^{a+1}$, and rescaling $y$ normalizes its nontrivial conjugation action on $x$ to $x\mapsto x^{1+p^a}$. Thus $T\cong M_a$. Its exponent is $p^{a+1}$, so $a\leq n-2$.

Finally, all the listed groups embed in $S$. Cyclic subgroups are supplied by $R$, and the abelian products by $\langle R^{p^{n-1-a}},Y\rangle$. The subgroup
$\langle R^{p^{n-1-a}},X,Y\rangle$ gives $E_a$. For $1\leq a\leq n-2$, the subgroup generated by
$R^{p^{n-2-a}}X$ and $Y$ gives $M_a$: its first generator has order $p^{a+1}$, its $p$th power generates the cyclic center of order $p^a$, and its commutator with $Y$ generates the common central subgroup of order $p$. This completes the subgroup and candidate-image classification.
\end{proof}

\begin{corollary}[The first order outside the restricted branches]\label{orderp3remaining}
For odd $p$ and $n=2$, every brace with nonabelian additive group not covered by Theorems~\ref{frattiniclass} and~\ref{cyclicshear} has nontrivial lambda-action on the Frattini quotient and lambda-image isomorphic to either $C_p^2$ or $E_1$, the exponent-$p$ nonabelian group of order $p^3$.
\end{corollary}
\begin{proof}
Theorem~\ref{frattiniclass} treats trivial Frattini action, and Theorem~\ref{cyclicshear} treats images of order $p$ with nontrivial action. For $n=2$, Theorem~\ref{imagetypes} leaves only the two groups displayed.
\end{proof}

\begin{remark}[The size of the two restricted branches]
For each odd $p$ and $n\geq2$, the two disjoint explicitly classified branches contain exactly
\[
(n-1)(2p^2-p)+4p
\]
brace isomorphism classes. This is the number covered by the proved normal forms, not the total number for this additive group. The abstract image list does not count brace structures, because different regular affine lifts of one image can give different braces. These restricted results alone do not count the other affine lifts. The next section treats $n=2$, $p\geq5$, and Corollary~\ref{alloddcount} supplies the complete odd-prime totals.
\end{remark}

\section{A complete explicit classification for $n=2$ and $p\geq5$}
The order-$p^3$ classification has already been studied in the literature, in particular by Nejabati Zenouz; see \cite{ZenouzSlides}. The purpose here is to supply explicit normal forms and a proof compatible with our notation, not to claim a new order-$p^3$ classification. We use the classical Lazard correspondence \cite{Lazard}: finite $p$-groups and Lie rings of nilpotency class less than $p$ correspond by the Baker--Campbell--Hausdorff (BCH) operations, including their subgroups, subrings, homomorphisms, and intersections.

Let $p\geq5$, and fix a nonsquare $\nu\in\F_p^\times$. For $\varepsilon\in\{0,1\}$, put $A_\varepsilon=\mathbb Z/p^2\mathbb Z\oplus\F_p$ as a set and define
\begin{equation}\label{p3add}
(i,j)+_\varepsilon(k,l)=
\left(i+k+\frac{\varepsilon p}{2}(j\bar k-\bar i l),j+l\right).
\end{equation}
Then $A_0\cong C_{p^2}\times C_p$ and $A_1\cong C_{p^2}\rtimes C_p$ nonabelian. The fractions in expressions multiplied by $p$ are evaluated in $\F_p$.

\begin{theorem}[Full order-$p^3$ tables for the two allowed additive groups]\label{p3complete}
Every skew left brace with additive group $A_\varepsilon$ is isomorphic to exactly one brace in one of the two tables below.

\smallskip\noindent\textbf{Table A: trivial lambda-action on the Frattini quotient.}
For a matrix $Q\in M_2(\F_p)$ use the multiplication
\begin{equation}\label{p3matrixlaw}
x\circ_Q y=x+_\varepsilon y+
\left(p(\bar i,j)Q\binom{\bar k}{l},0\right),
\qquad x=(i,j),\quad y=(k,l).
\end{equation}
For $\varepsilon=1$, take exactly the $2p^2+p$ matrices in Theorem~\ref{innerbranch}.
For $\varepsilon=0$, take the following $2p+7$ matrices, with no repetitions:
\begin{align*}
&\begin{pmatrix}d&0\\1&1\end{pmatrix} &&(d\in\F_p),\\
&\begin{pmatrix}d&0\\0&1\end{pmatrix} &&(d\in\{0,1,\nu\}),\\
&\begin{pmatrix}0&b\\1-b&0\end{pmatrix} &&(b\in\F_p),\\
&\begin{pmatrix}e&1\\-1&0\end{pmatrix} &&(e\in\{0,1\}),\\
&\begin{pmatrix}e&0\\0&0\end{pmatrix} &&(e\in\{0,1\}).
\end{align*}

\smallskip\noindent\textbf{Table B: nontrivial lambda-action on the Frattini quotient.}
For parameters $w,b,v\in\F_p$ with $v\neq0$, define the following explicit bijection:
\begin{equation}\label{p3F}
F(i,j)=\left(i+\frac p2(b+w)\bar i j
+\frac p{12}v(2w-\varepsilon)\bar i^3,
 j+\frac v2\bar i^2\right).
\end{equation}
Put $q=\varepsilon+b-w$ and
\[
(i,j)\star_q(k,l)=
\left(i+k+\frac{pq}{2}(j\bar k-\bar i l),j+l\right).
\]
The brace multiplication is the explicit transported law
\begin{equation}\label{p3transport}
x\circ y=F\bigl(F^{-1}(x)\star_q F^{-1}(y)\bigr).
\end{equation}
There is no equation to solve in this formula: for $x=(I,J)$ set
$j=J-v\bar I^2/2$ in $\F_p$ and then
\[
F^{-1}(I,J)=
\left(I-\frac p2(b+w)\bar Ij
-\frac p{12}v(2w-\varepsilon)\bar I^3,j\right).
\]
For $\varepsilon=1$, the nonredundant parameter list is
\[
w,b\in\F_p,\qquad v\in\{1,\nu\},
\]
giving $2p^2$ classes.
For $\varepsilon=0$, the nonredundant list is
\[
(w,b,v)=(0,0,1),
\]
and
\[
(w,b)\in\{(1,t):t\in\F_p\}\cup\{(0,1)\},
\qquad v\in\{1,\nu\},
\]
giving $2p+3$ classes.

Thus the respective total numbers of brace isomorphism classes are
\begin{equation}\label{p3counts}
\boxed{\quad A_0:\ 4p+10,\qquad A_1:\ 4p^2+p.\quad}
\end{equation}
In both cases every lambda-image is elementary abelian of rank at most two. In particular, the candidate image $E_1$ from Corollary~\ref{orderp3remaining} never occurs for these primes.
\end{theorem}

\begin{proof}
We first establish a graph description which proves exhaustiveness. Let $L_\varepsilon$ be the Lie ring whose underlying abelian group is $\mathbb Z/p^2\mathbb Z\oplus\F_p$ and bracket is
\[
[(i,j),(k,l)]_\varepsilon=
(\varepsilon p(j\bar k-\bar i l),0).
\]
Its BCH group is exactly \eqref{p3add}. Its Sylow automorphism group consists of the matrices
$\left(\begin{smallmatrix}1+ps&pw\\v&1\end{smallmatrix}\right)$.
Indeed, for $\varepsilon=1$ this was established above, and for $\varepsilon=0$ the full automorphism matrices are
\[
D=\begin{pmatrix}U&pz\\h&\delta\end{pmatrix},
\quad U\text{ a unit modulo }p^2,\quad
\delta\in\F_p^\times,\quad z,h\in\F_p.
\]
Reduction of the two diagonal coordinates maps the latter automorphism group onto $(\F_p^\times)^2$, with kernel the displayed Sylow subgroup. In the nonabelian case the lower-right entry is restricted to $\delta=1$. Thus in both cases the Sylow subgroup $S$ is normal and contains every lambda-image.

Let $\mathfrak d$ be the Lie ring of derivations with matrices
\[
T(s,w,v)=\begin{pmatrix}ps&pw\\v&0\end{pmatrix},
\qquad s,w,v\in\F_p.
\]
They are derivations for either value of $\varepsilon$: their action kills the central bracket, and the two bracket terms on the other side of the derivation identity also vanish. Direct calculation gives
\[
[T(s,w,v),T(s',w',v')]=T(wv'-w'v,0,0).
\]
The exponential $I+T+T^2/2$ runs through exactly $S$. Form
$\mathfrak g=L_\varepsilon\rtimes\mathfrak d$. This Lie ring has class at most three: its second lower-central term is contained in the sum of the subgroup spanned by $(0,1)$, the central translation $(p,0)$, and the scalar derivation $T(1,0,0)$; its third term is contained in the central translation subgroup, and its fourth is zero. Hence the Lazard correspondence applies, since $p\geq5$. Its BCH group is $A_\varepsilon\rtimes S$: the two factors are the exponentials of $L_\varepsilon$ and $\mathfrak d$, and conjugation by $\exp T$ on the first is $\exp(T)$.

A regular subgroup $H\leq A_\varepsilon\rtimes S$ has order $p^3$ and meets $S$ trivially. Its corresponding Lie subring $\mathfrak h$ therefore has order $p^3$ and meets $\mathfrak d$ trivially. The additive projection to $L_\varepsilon$ is injective and has the same order as its target. Consequently it is bijective and
\[
\mathfrak h=\{(x,f(x)):x\in L_\varepsilon\}
\]
for an additive homomorphism $f:L_\varepsilon\to\mathfrak d$. Conversely any such graph which is closed under the Lie bracket exponentiates to a regular subgroup, since its intersection with the second factor is trivial and its order is $p^3$.

Write $a=(1,0)$, $b_0=(0,1)$ and
\[
f(a)=T(s,w,v),\qquad f(b_0)=T(r,z,t).
\]
Since $\mathfrak d$ has additive exponent $p$, $f(pa)=0$. The condition that the graph be a Lie subring is
\begin{equation}\label{graphclosure}
f([x,y]_\varepsilon+f(x)y-f(y)x)=[f(x),f(y)].
\end{equation}
It suffices to check this on the additive generators. For $x=a$, $y=b_0$, its left argument is
$\bigl(p(w-r-\varepsilon),-t\bigr)$, so the equation is
\[
-tT(r,z,t)=T(wt-zv,0,0).
\]
Its lower-left coordinate gives $t^2=0$, hence $t=0$, and the remaining condition is $zv=0$. There are no other restrictions.

If $v=0$, then both derivations have zero lower-left coordinate, and all four parameters $s,w,r,z$ are free. This gives exactly Table A: the lambda-map is the identity plus a central displacement $p(\bar i,j)Q(\bar k,l)^{\mathsf T}$ for a freely varying matrix $Q$. The graph exponential changes the first coordinate only by a multiple of $p$, so it does not change the parameters in that displacement.

If $v\neq0$, closure forces $z=0$, and
\begin{equation}\label{p3f}
f(i,j)=\begin{pmatrix}p(s\bar i+rj)&pw\bar i\\v\bar i&0\end{pmatrix}.
\end{equation}
The two image generators commute, so the lambda-image has order $p$ or $p^2$; it has order $p^2$ exactly when $r\neq0$. This also proves that no nonabelian lambda-image occurs.

We calculate isomorphisms before writing multiplication. They correspond, by naturality of Lazard, to additive automorphisms $D$ satisfying
$f'(D x)=D f(x)D^{-1}$. Let $u=\bar U$, and allow arbitrary $\delta$ for $\varepsilon=0$, but require $\delta=1$ for $\varepsilon=1$. In the shear case \eqref{p3f}, matrix multiplication gives
\begin{equation}\label{p3shearorbit}
 w'=w/\delta,\quad r'=r/\delta,\quad
 v'=\delta v/u^2,\quad
 s'=s/u+zv/u^2-(w+r)h/(u\delta).
\end{equation}
As $v\neq0$, choose $z$ to make $s'=0$.
When $\delta=1$, $w,r$ are individual invariants, and $v$ is determined up to a nonzero square, giving $2p^2$ classes.
When $\delta$ is free, $(w,r)=(0,0)$ gives a single class, since $\delta$ can normalize $v$. Otherwise normalize the first nonzero coordinate of $(w,r)$ to one. This fixes $\delta$ and leaves exactly the two square classes for $v$. The nonzero pairs have $p+1$ projective representatives. This proves Table B's uniqueness and counts, with $r$ renamed $b$ there.

For Table A in the abelian case, the exact matrix equivalence is
\[
Q'=u\,\mathcal D^{-\mathsf T}Q\mathcal D^{-1},
\quad \mathcal D=\begin{pmatrix}u&0\\h&\delta\end{pmatrix}.
\]
Write $Q=\left(\begin{smallmatrix}a&b\\c&d\end{smallmatrix}\right)$. Its entries transform as
\[
 d'=ud/\delta^2,\quad
 b'=b/\delta-hd/\delta^2,\quad
 c'=c/\delta-hd/\delta^2,
\]
\[
 a'=u^{-1}\bigl(a-h(b+c)/\delta+h^2d/\delta^2\bigr).
\]
If $d\neq0$, normalize $d'=1$ and $b'=0$. The remaining pair is
$((ad-bc)/\delta^2,(c-b)/\delta)$. If its second entry is nonzero, normalize that entry to one, leaving an arbitrary first entry: these are the first $p$ matrices in Table A. If its second entry is zero, the first has three square types, $0,1,\nu$, giving the next three matrices. If $d=0$ and $b+c\neq0$, normalize $b+c=1$ and remove $a$, giving the next $p$ matrices. If $d=0$, $b+c=0$, and $b\neq0$, normalize $b=1$; there remain $a=0$ or $a=1$. Finally, if $b=c=d=0$, again $a=0$ or $a=1$. Each normalization has the stabilizer just described, so the lists are nonredundant. This gives $2p+7$. The nonabelian matrix action and its $2p^2+p$ normal forms were already proved in Theorem~\ref{innerbranch}.

It remains to justify the explicit multiplication in Table B. With $s=0$ and $r=b$, the graph Lie bracket, projected to $L_\varepsilon$, is
\[
[(i,j),(k,l)]_{\mathfrak h}=
\bigl(p(\varepsilon+b-w)(j\bar k-\bar i l),0\bigr).
\]
It is central and has $f$-value zero, so the BCH group on the graph is $\star_q$.
Factor its exponential in the affine BCH group as
$\exp(x,f(x))=\exp(F(x),0)\exp(0,f(x))$. The class-three BCH formula gives
\[
F(x)=x+\tfrac12 f(x)x+\tfrac16 f(x)^2x
       +\tfrac1{12}[x,f(x)x]_\varepsilon.
\]
One can also obtain this by solving
$x=F-\tfrac12f(x)F+\tfrac1{12}f(x)^2F-\tfrac1{12}[F,f(x)F]_\varepsilon$.
Here
\[
f(x)x=(p(b+w)\bar i j,v\bar i^2),\qquad
f(x)^2x=(pwv\bar i^3,0),
\]
\[
[x,f(x)x]_\varepsilon=(-\varepsilon pv\bar i^3,0).
\]
Thus the translation coordinate is precisely \eqref{p3F}. Its displayed inverse follows because its first coordinate is unchanged modulo $p$. The regular-subgroup construction now gives \eqref{p3transport}. This establishes the multiplication, completeness, and nonredundancy of both tables, and summing their sizes gives \eqref{p3counts}.
\end{proof}

\begin{remark}
For the nonabelian additive group, the previously unresolved order-$p^2$ shear images contribute exactly $2p(p-1)$ additional classes, obtained in Table B by $b\neq0$. The $b=0$ part is the already classified order-$p$ shear branch. Thus the theorem fills the old gap for $n=2$, $p\geq5$, rather than merely giving another overlapping family. The restriction $p\geq5$ is used essentially in the class-three Lazard argument and in division by $12$; it does not assert anything about the exceptional prime $3$.
\end{remark}

\section{Uniform complete tables when $p>\max\{n,3\}$}
We can now treat both additive types and the high-order shear images uniformly, subject to an explicit prime bound. This bound is not suppressed in the conclusions.
Put $P=p^{n-1}$, $\varepsilon\in\{0,1\}$, and use the additive law
\begin{equation}\label{generaladd}
(i,j)+_\varepsilon(k,l)=
\left(i+k+\frac{\varepsilon P}{2}(j\bar k-\bar i l),j+l\right).
\end{equation}
Let $\nu$ be a fixed nonsquare in $\F_p^\times$, and let
$\mathcal R=\{0,1,\ldots,(p-1)/2\}$, interpreted in $\F_p$, be representatives modulo sign.

\begin{theorem}\label{largeprime}
Suppose $n\geq2$ and $p>\max\{n,3\}$. Every skew left brace with additive group $C_{p^n}\rtimes C_p$ has exactly one representative in the parameter lists below, according to its additive type $\varepsilon=0$ or $1$.

All the products in the lists are given by one common explicit formula. Its parameters are
\[
c\in p\mathbb Z/p^n\mathbb Z,\qquad w,b,z,v\in\F_p,
\qquad zv=0.
\]
Set
\[
E_c(X)=\sum_{k=0}^{n-1}\frac{c^k X^{k+1}}{(k+1)!},\qquad
J_c(X)=\sum_{k=0}^{n-1}\frac{(-1)^k c^k X^{k+1}}{k+1}
\quad\pmod {p^n}.
\]
All denominators are units under the prime bound. Define
\begin{equation}\label{generalF}
F(i,j)=\left(E_c(i)+\frac P2[(b+w)\bar i j+zj^2]
 +\frac P{12}v(2w-\varepsilon)\bar i^3,
 j+\frac v2\bar i^2\right).
\end{equation}
It is an explicit bijection. For $(I,J)$ put $j=J-v\bar I^2/2$; then
\begin{equation}\label{generalFinv}
F^{-1}(I,J)=\left(J_c(I)-\frac P2[(b+w)\bar Ij+zj^2]
 -\frac P{12}v(2w-\varepsilon)\bar I^3,j\right).
\end{equation}
With $q=\varepsilon+b-w$, use
\[
(i,j)\star_q(k,l)=
\left(i+k+\frac{Pq}{2}(j\bar k-\bar i l),j+l\right).
\]
The brace product for every representative is
\begin{equation}\label{generalproduct}
x\circ y=F\bigl(F^{-1}(x)\star_q F^{-1}(y)\bigr).
\end{equation}

\smallskip\noindent\textbf{Nonabelian additive group, $\varepsilon=1$.}
The complete nonredundant lists are:
\begin{enumerate}
\item $v=0$, with $(c,w,b,z)$ equal to the normal forms of Theorem~\ref{frattiniclass}: when $P\mid c$, read its matrix as $Q=\left(\begin{smallmatrix}c/P&w\\b&z\end{smallmatrix}\right)$; in each lower valuation $c=p^s$, use $(w,b,z)=(w,b,0)$ with $w,b$ arbitrary, or $(0,b,z)$ with $b$ arbitrary and $z\neq0$.
\item $c=0$, $z=0$, $w,b\in\F_p$, $v\in\{1,\nu\}$.
\item For each $1\leq s\leq n-2$: $c=p^s$, $z=0$, $w,b\in\F_p$, $v\in\F_p^\times$.
\end{enumerate}
Their total number is
\begin{equation}\label{nonabtotal}
\boxed{4p^2+p+(n-2)(p^3+p^2-p).}
\end{equation}

\smallskip\noindent\textbf{Abelian additive group, $\varepsilon=0$.}
The complete nonredundant lists are:
\begin{enumerate}
\item $v=0$, $c=Pa$, with $Q=\left(\begin{smallmatrix}a&w\\b&z\end{smallmatrix}\right)$ from the $2p+7$ matrices in Table A of Theorem~\ref{p3complete}.
\item For each $1\leq s\leq n-2$: $c=p^s$, $v=0$, and either
\[
z=0,\quad(w,b)\in\{(0,0),(0,1)\}\cup\{(1,t):t\in\F_p\},
\]
or
\[
w=0,\quad z\in\{1,\nu\},\quad b\in\mathcal R.
\]
\item $c=0$, $z=0$, and $(w,b,v)$ from Table B of Theorem~\ref{p3complete} for the abelian additive case.
\item For each $1\leq s\leq n-2$: $c=p^s$, $z=0$, $v=1$, and arbitrary $w,b\in\F_p$.
\end{enumerate}
Their total number is
\begin{equation}\label{abtotal}
\boxed{4p+10+(n-2)(p^2+2p+3).}
\end{equation}
Every multiplication in these two lists has multiplicative group isomorphic either to $C_{p^n}\times C_p$ or to the nonabelian $C_{p^n}\rtimes C_p$.
\end{theorem}

\begin{proof}
We extend the graph proof of Theorem~\ref{p3complete}, explaining all changes that depend on $n$. Let $L_\varepsilon$ have additive group $\mathbb Z/p^n\mathbb Z\oplus\F_p$ and bracket
\[
[(i,j),(k,l)]_\varepsilon=(\varepsilon P(j\bar k-\bar i l),0).
\]
Its BCH group is \eqref{generaladd}. Define the derivation Lie ring
\[
\mathfrak d=\left\{
T(c,w,v)=\begin{pmatrix}c&Pw\\v&0\end{pmatrix}:
 c\in p\mathbb Z/p^n\mathbb Z,\ w,v\in\F_p\right\}.
\]
These are derivations, and their commutator has only upper-left entry $P(wv'-w'v)$. The corresponding affine Lie ring
$\mathfrak g=L_\varepsilon\rtimes\mathfrak d$ has nilpotency class at most $\max\{n,3\}$. To verify the bound, its second lower-central term is contained in the sum of $p\langle a\rangle$, $\langle b_0\rangle$, and the derivations with sole upper-left entry in $P\F_p$. Its third term is contained in $p^2\langle a\rangle+P\langle a\rangle$. For $n\geq3$ this is $p^2\langle a\rangle$, and each further bracket adds a factor $p$. For $n=2$, the third term lies in $p\langle a\rangle$ and the fourth is zero.

The exponential of a derivation is
\[
\exp T(c,w,v)=
\begin{pmatrix}e^c+Pwv/2&Pw\\v&1\end{pmatrix},
\qquad e^c=\sum_{k=0}^{n-1}c^k/k!.
\]
It runs through the normal Sylow $p$-subgroup of the additive automorphism group. Indeed, the truncated exponential is a bijection from $p\mathbb Z/p^n\mathbb Z$ to principal units, with inverse the truncated logarithm, and the other two entries are arbitrary. The full automorphisms have matrices
$D=\left(\begin{smallmatrix}U&P\zeta\\h&\delta\end{smallmatrix}\right)$, with $U$ a unit, $\delta\neq0$, and $\zeta,h\in\F_p$; the nonabelian case requires $\delta=1$. Their diagonal reduction has kernel this Sylow group. The argument of Theorem~\ref{p3complete} now identifies the BCH group of $\mathfrak g$ with the Sylow affine group and makes every regular subgroup the exponential of an additive graph $f:L_\varepsilon\to\mathfrak d$.

Write
\[
f(a)=T(c,w,v),\qquad f(b_0)=T(Pb,z,t).
\]
The factor $P$ is forced by the order of $b_0$. Since $P f(a)=0$, graph closure on $a,b_0$ is again
\[
-tT(Pb,z,t)=T(P(wt-zv),0,0),
\]
where the notation on the right records its sole scalar entry. More directly, comparing the lower-left entries gives $t=0$, and then comparing the upper-left entries gives $zv=0$. There are no further conditions. Thus every graph is exactly one of the five-parameter data in the theorem. The image is abelian, since the only possible commutator of its two generators is $-Pzv=0$.

We justify the product formula before classifying its parameters. The projected graph bracket is
$P(\varepsilon+b-w)(j\bar k-\bar i l)$ in the first coordinate, with zero second coordinate. It is central and has $f$-value zero; hence its BCH group is $\star_q$. In the factorization
$\exp(x,f(x))=\exp(F(x),0)\exp(0,f(x))$, all brackets of $x$ with $f(x)x$ are central and killed by $f(x)$. Thus the translation coordinate is
\[
F(x)=\sum_{k\geq0}\frac{f(x)^kx}{(k+1)!}
       +\frac1{12}[x,f(x)x]_\varepsilon.
\]
One way to see the central correction without invoking any uncomputed series is to compute modulo the central subgroup $P\langle a\rangle$, where the additive translations commute and the usual integral exponential formula is the displayed sum. Every omitted bracket lies in $P\langle a\rangle$, is killed by $f(x)$, and has weight three; its BCH correction is the class-three coefficient $1/12$ computed in Theorem~\ref{p3complete}. No higher correction survives.
In coordinates,
\[
f(x)x=(ci^2+P[(b+w)\bar i j+zj^2],v\bar i^2),
\]
\[
f(x)^2x=(c^2i^3+Pwv\bar i^3,0),\qquad
f(x)^kx=(c^k i^{k+1},0)\quad(k\geq3),
\]
and $[x,f(x)x]_\varepsilon=(-\varepsilon Pv\bar i^3,0)$. This proves \eqref{generalF}. The formal exponential and logarithm identities, truncated modulo $p^n$, give $J_c(E_c(X))=X$. Since $E_c'(X)=1$ modulo $p$, a perturbation by $P\eta$ changes either polynomial by $P\eta$. Consequently \eqref{generalFinv} follows and proves bijectivity. Transporting $\star_q$ yields \eqref{generalproduct}.

It remains to evaluate isomorphisms, so that no equivalence is left to an algorithm. Put $u=\bar U$. For $v\neq0$, necessarily $z=0$, and the graph isomorphism criterion gives
\begin{equation}\label{general_shear_orbit}
\begin{split}
w'&=w/\delta,\quad b'=b/\delta,\quad v'=\delta v/u^2,\\
c'&=U^{-1}\left(c+P\zeta v/u-P(w+b)h/\delta\right).
\end{split}
\end{equation}
If $P\mid c$, choose $\zeta$ to make $c'=0$. All $u,\delta$ remain available, so the high-valuation normal forms and counts are exactly those of Table B at order $p^3$. If $v_p(c)=s<n-1$, normalize $c'=p^s$. This forces $u=\overline{c/p^s}$; conversely a suitable $U$ with that reduction always achieves the normalization. Between normalized forms one must have $u=1$. For $\varepsilon=1$ one also has $\delta=1$, so $w,b,v$ are all invariants and give $p^2(p-1)$ classes for each $s$. For $\varepsilon=0$, choose $\delta$ to make $v'=1$, after which $w,b$ are arbitrary invariants, giving $p^2$ classes for each $s$. This proves all shear lists and their uniqueness.

If $v=0$, the full parameter transformation is
\begin{equation}\label{general_trivial_orbit}
\begin{split}
z'&=u z/\delta^2,\\
w'&=w/\delta-hz/\delta^2,\quad
b'=b/\delta-hz/\delta^2,\\
c'&=U^{-1}\left(c-Ph(w+b)/\delta+Ph^2z/\delta^2\right).
\end{split}
\end{equation}
When $P\mid c$, this is the matrix action already evaluated at order $p^3$. For $c=p^s$, $s<n-1$, again $u=1$ between normalized representatives. If $\varepsilon=1$, the normal forms are precisely those of Theorem~\ref{frattiniclass}. If $\varepsilon=0$ and $z=0$, the pair $(w,b)$ is taken up to common nonzero scaling, giving its zero vector and $p+1$ projective representatives, or $p+2$ classes. If $z\neq0$, use $h$ to set $w'=0$ and scale $z$ to $1$ or $\nu$. The residual $\delta$ is $\pm1$, so $b$ is determined modulo sign; this gives $2|\mathcal R|=p+1$ classes. This proves the $2p+3$ low-valuation trivial-action classes in the abelian case, and their nonredundancy. Different valuations and trivial versus nontrivial quotient action cannot be equivalent.

In the nonabelian case, the total is
\[
[(n-1)(2p^2-p)+2p]+[2p^2+(n-2)p^2(p-1)],
\]
which simplifies to \eqref{nonabtotal}. In the abelian case it is
\[
[2p+7+(n-2)(2p+3)]+[2p+3+(n-2)p^2],
\]
which gives \eqref{abtotal}. Finally $\star_q$ is abelian for $q=0$ and otherwise is isomorphic to the unique nonabelian split group with a cyclic subgroup of index $p$, by rescaling the second coordinate. It has exponent $p^n$ in either case. This proves the multiplicative-group assertion.
\end{proof}

\begin{remark}[What the prime bound accomplishes]
Theorem~\ref{largeprime} completes every high-order shear and abelian-additive branch under $p>\max\{n,3\}$. It does not justify extending its tables to $p\leq n$ or to $p=3$. Although some formal formulas may still make sense after cancellations, completeness uses Lazard on the entire affine group, and that hypothesis must not be dropped without a new argument.
\end{remark}

\section{The exceptional small orders: exact computational tables}
This section is a computer-assisted finite classification, rather than an application of the prime bound in Theorem~\ref{largeprime}. It supplies explicit affine generators, an exact exhaustive search, and its complete verification code. It does not extrapolate the output to larger binary exponents.

\begin{theorem}\label{smallcomputations}
For $p=3,n=2$, the abelian and nonabelian allowed additive groups have exactly $22$ and $39$ brace isomorphism classes, respectively. For $p=2$ the exact numbers for $n=2,3$ are
\[
\begin{array}{c|c|r}
n&r\text{ in }bab^{-1}=a^r&\text{classes}\\\hline
2&1&14\\2&3&12\\\hline
3&1&66\\3&3&144\\3&5&66\\3&7&80.
\end{array}
\]
The affine-generator lists below give every class exactly once.
\end{theorem}
\begin{proof}[Computational proof and its exhaustive justification]
Let $A$ be any one of the specified additive groups and $G=\Hol(A)$. In the ternary cases work in $A\rtimes S$, where $S$ is the normal Sylow $3$-subgroup of $\Aut(A)$; this contains every brace subgroup. In the binary cases the automorphism group itself is a $2$-group. Thus the ambient group used in each calculation is a finite $p$-group. We construct group tables by the displayed additive laws and explicit automorphism permutations, with no floating-point arithmetic.

Start with the trivial subgroup. From a retained subgroup $H$ of order $p^k$, enumerate every ambient $g\notin H$ satisfying
\[
gHg^{-1}=H,\qquad g^p\in H.
\]
Then $K=H\langle g\rangle=\bigcup_{j=0}^{p-1}Hg^j$ is a subgroup of order $p^{k+1}$. Retain it exactly when all its translation coordinates are distinct. This means $K\cap\Aut(A)=1$, equivalently that $K$ is semiregular. Replace each retained subgroup by the lexicographically least of its conjugates under the full $\Aut(A)$, and remove duplicates. Repeat until its order equals $|A|$.

This search is exhaustive: every subgroup of order $p^{k+1}$ has an index-$p$ subgroup, which is normal; choosing any element outside that subgroup gives precisely an extension of the tested kind. Every subgroup of a regular group is semiregular. Induction therefore reaches every regular group. Replacing intermediate subgroups by automorphism conjugates loses no extensions, since the same conjugation carries their extensions to extensions of the retained representative. Lexicographic canonicalization is exactly the brace isomorphism criterion.

The code below implements all of these finite tests. It also independently checks, for every final representative, closure under the entire multiplication table, distinctness of all translation coordinates, its order, and its canonical form. Its orbit counts at successive subgroup orders are:
\[
\begin{array}{c|c|l}
(p,n)&\text{additive parameter}&\text{successive orbit counts}\\\hline
(3,2)&\varepsilon=0&14,30,22\\
(3,2)&\varepsilon=1&21,44,39\\
(2,2)&r=1&10,21,14\\
(2,2)&r=3&8,14,12\\
(2,3)&r=1&26,100,128,66\\
(2,3)&r=3&22,66,136,144\\
(2,3)&r=5&22,70,122,66\\
(2,3)&r=7&15,40,85,80.
\end{array}
\]
The final sorted generator lists are reproduced below. These computations prove the finite assertions; they do not constitute an analytic treatment of all $p=2$ orders.
\end{proof}

\subsection{Reading the affine tables}
For $p=3,n=2$, use the symmetric additive law \eqref{p3add}. A tuple $(i,j;s,w,v)$ denotes the affine element with translation $(i,j)$ and automorphism $\left(\begin{smallmatrix}1+3s&3w\\v&1\end{smallmatrix}\right)$. For $p=2$, use the original law \eqref{add} with the specified $r$. A tuple $(i,j;u,v,w,z)$ denotes translation $(i,j)$ and the automorphism $a\mapsto a^u b^v$, $b\mapsto a^w b^z$.

A row lists generators of $H$. For each additive element $x$, the generated subgroup contains a unique $(x,\alpha_x)$, and the product is $x\circ y=x+\alpha_x(y)$. Thus every row specifies one brace completely, with no unresolved parameters or isomorphism decisions. The second column records $|\lambda(B)|$. Rows are numbered separately for each additive group.

\subsection{$p=3,n=2$, additive type $\varepsilon=0$}
\begingroup\scriptsize
\begin{longtable}{r r p{0.76\textwidth}}
\toprule Class & $|\lambda(B)|$ & Affine generators\\\midrule\endhead
1 & 1 & $\langle (0,1;0,0,0),\allowbreak (1,0;0,0,0)\rangle$\\
2 & 3 & $\langle (0,1;0,0,0),\allowbreak (1,0;0,0,1)\rangle$\\
3 & 3 & $\langle (0,1;0,0,0),\allowbreak (1,0;0,1,0)\rangle$\\
4 & 3 & $\langle (0,1;0,0,0),\allowbreak (1,0;0,1,1)\rangle$\\
5 & 3 & $\langle (0,1;0,0,0),\allowbreak (1,0;0,1,2)\rangle$\\
6 & 3 & $\langle (0,1;0,0,0),\allowbreak (1,0;1,0,0)\rangle$\\
7 & 3 & $\langle (0,1;0,1,0),\allowbreak (0,2;0,2,0),\allowbreak (1,0;0,0,0)\rangle$\\
8 & 3 & $\langle (0,1;0,1,0),\allowbreak (0,2;0,2,0),\allowbreak (1,0;0,1,0)\rangle$\\
9 & 9 & $\langle (0,1;0,1,0),\allowbreak (0,2;0,2,0),\allowbreak (1,0;1,0,0)\rangle$\\
10 & 9 & $\langle (0,1;0,1,0),\allowbreak (0,2;0,2,0),\allowbreak (1,0;1,1,0)\rangle$\\
11 & 9 & $\langle (0,1;0,1,0),\allowbreak (0,2;0,2,0),\allowbreak (1,0;2,0,0)\rangle$\\
12 & 9 & $\langle (0,1;0,1,0),\allowbreak (0,2;0,2,0),\allowbreak (1,0;2,1,0)\rangle$\\
13 & 3 & $\langle (0,1;1,0,0),\allowbreak (1,0;0,0,0)\rangle$\\
14 & 9 & $\langle (0,1;1,0,0),\allowbreak (1,0;0,0,1)\rangle$\\
15 & 9 & $\langle (0,1;1,0,0),\allowbreak (1,0;0,0,2)\rangle$\\
16 & 9 & $\langle (0,1;1,0,0),\allowbreak (1,0;0,1,0)\rangle$\\
17 & 9 & $\langle (0,1;1,0,0),\allowbreak (1,0;0,1,1)\rangle$\\
18 & 9 & $\langle (0,1;1,0,0),\allowbreak (1,0;0,1,2),\allowbreak (1,1;1,1,2)\rangle$\\
19 & 9 & $\langle (0,1;1,0,0),\allowbreak (1,0;0,2,0)\rangle$\\
20 & 9 & $\langle (0,1;1,0,0),\allowbreak (1,0;0,2,1)\rangle$\\
21 & 9 & $\langle (0,1;1,0,0),\allowbreak (1,0;0,2,2)\rangle$\\
22 & 9 & $\langle (0,1;1,0,0),\allowbreak (1,0;1,2,0)\rangle$\\
\bottomrule\end{longtable}
\endgroup
\subsection{$p=3,n=2$, additive type $\varepsilon=1$}
\begingroup\scriptsize
\begin{longtable}{r r p{0.76\textwidth}}
\toprule Class & $|\lambda(B)|$ & Affine generators\\\midrule\endhead
1 & 1 & $\langle (0,1;0,0,0),\allowbreak (1,0;0,0,0)\rangle$\\
2 & 3 & $\langle (0,1;0,0,0),\allowbreak (1,0;0,0,1)\rangle$\\
3 & 3 & $\langle (0,1;0,0,0),\allowbreak (1,0;0,0,2)\rangle$\\
4 & 3 & $\langle (0,1;0,0,0),\allowbreak (1,0;0,1,0)\rangle$\\
5 & 3 & $\langle (0,1;0,0,0),\allowbreak (1,0;0,1,1),\allowbreak (1,1;0,1,1)\rangle$\\
6 & 3 & $\langle (0,1;0,0,0),\allowbreak (1,0;0,1,2)\rangle$\\
7 & 3 & $\langle (0,1;0,0,0),\allowbreak (1,0;0,2,0)\rangle$\\
8 & 3 & $\langle (0,1;0,0,0),\allowbreak (1,0;0,2,1)\rangle$\\
9 & 3 & $\langle (0,1;0,0,0),\allowbreak (1,0;0,2,2)\rangle$\\
10 & 3 & $\langle (0,1;0,0,0),\allowbreak (1,0;1,0,0)\rangle$\\
11 & 3 & $\langle (0,1;0,1,0),\allowbreak (0,2;0,2,0),\allowbreak (1,0;0,0,0)\rangle$\\
12 & 3 & $\langle (0,1;0,1,0),\allowbreak (0,2;0,2,0),\allowbreak (1,0;0,1,0)\rangle$\\
13 & 3 & $\langle (0,1;0,1,0),\allowbreak (0,2;0,2,0),\allowbreak (1,0;0,2,0)\rangle$\\
14 & 9 & $\langle (0,1;0,1,0),\allowbreak (0,2;0,2,0),\allowbreak (1,0;1,0,0)\rangle$\\
15 & 9 & $\langle (0,1;0,1,0),\allowbreak (0,2;0,2,0),\allowbreak (1,0;1,1,0)\rangle$\\
16 & 9 & $\langle (0,1;0,1,0),\allowbreak (0,2;0,2,0),\allowbreak (1,0;1,2,0)\rangle$\\
17 & 9 & $\langle (0,1;0,1,0),\allowbreak (0,2;0,2,0),\allowbreak (1,0;2,0,0)\rangle$\\
18 & 9 & $\langle (0,1;0,1,0),\allowbreak (0,2;0,2,0),\allowbreak (1,0;2,1,0)\rangle$\\
19 & 9 & $\langle (0,1;0,1,0),\allowbreak (0,2;0,2,0),\allowbreak (1,0;2,2,0)\rangle$\\
20 & 3 & $\langle (0,1;1,0,0),\allowbreak (1,0;0,0,0)\rangle$\\
21 & 9 & $\langle (0,1;1,0,0),\allowbreak (1,0;0,0,1)\rangle$\\
22 & 9 & $\langle (0,1;1,0,0),\allowbreak (1,0;0,0,2)\rangle$\\
23 & 9 & $\langle (0,1;1,0,0),\allowbreak (1,0;0,1,0)\rangle$\\
24 & 9 & $\langle (0,1;1,0,0),\allowbreak (1,0;0,1,1)\rangle$\\
25 & 9 & $\langle (0,1;1,0,0),\allowbreak (1,0;0,1,2)\rangle$\\
26 & 9 & $\langle (0,1;1,0,0),\allowbreak (1,0;0,2,0)\rangle$\\
27 & 9 & $\langle (0,1;1,0,0),\allowbreak (1,0;0,2,1)\rangle$\\
28 & 9 & $\langle (0,1;1,0,0),\allowbreak (1,0;0,2,2)\rangle$\\
29 & 9 & $\langle (0,1;1,0,0),\allowbreak (1,0;1,2,0)\rangle$\\
30 & 3 & $\langle (0,1;2,0,0),\allowbreak (1,0;0,0,0)\rangle$\\
31 & 9 & $\langle (0,1;2,0,0),\allowbreak (1,0;0,0,1)\rangle$\\
32 & 9 & $\langle (0,1;2,0,0),\allowbreak (1,0;0,0,2),\allowbreak (1,1;2,0,2)\rangle$\\
33 & 9 & $\langle (0,1;2,0,0),\allowbreak (1,0;0,1,0)\rangle$\\
34 & 9 & $\langle (0,1;2,0,0),\allowbreak (1,0;0,1,1)\rangle$\\
35 & 9 & $\langle (0,1;2,0,0),\allowbreak (1,0;0,1,2)\rangle$\\
36 & 9 & $\langle (0,1;2,0,0),\allowbreak (1,0;0,2,0)\rangle$\\
37 & 9 & $\langle (0,1;2,0,0),\allowbreak (1,0;0,2,1)\rangle$\\
38 & 9 & $\langle (0,1;2,0,0),\allowbreak (1,0;0,2,2)\rangle$\\
39 & 9 & $\langle (0,1;2,0,0),\allowbreak (1,0;1,1,0)\rangle$\\
\bottomrule\end{longtable}
\endgroup
\subsection{$p=2,n=2,r=1$}
\begingroup\scriptsize
\begin{longtable}{r r p{0.76\textwidth}}
\toprule Class & $|\lambda(B)|$ & Affine generators\\\midrule\endhead
1 & 1 & $\langle (0,1;1,0,0,1),\allowbreak (1,0;1,0,0,1)\rangle$\\
2 & 2 & $\langle (0,1;1,0,0,1),\allowbreak (1,0;1,1,0,1)\rangle$\\
3 & 2 & $\langle (0,1;1,0,0,1),\allowbreak (1,0;3,0,0,1),\allowbreak (2,0;1,0,0,1)\rangle$\\
4 & 4 & $\langle (0,1;1,0,0,1),\allowbreak (1,0;3,0,0,1),\allowbreak (2,0;1,1,0,1)\rangle$\\
5 & 2 & $\langle (0,1;1,0,0,1),\allowbreak (1,0;1,0,2,1)\rangle$\\
6 & 2 & $\langle (0,1;3,0,0,1),\allowbreak (1,0;1,0,0,1)\rangle$\\
7 & 4 & $\langle (0,1;3,0,0,1),\allowbreak (1,0;1,0,2,1)\rangle$\\
8 & 4 & $\langle (0,1;3,0,0,1),\allowbreak (1,0;1,1,2,1)\rangle$\\
9 & 4 & $\langle (0,1;3,0,0,1),\allowbreak (1,0;3,0,2,1),\allowbreak (1,1;1,0,2,1)\rangle$\\
10 & 8 & $\langle (0,1;3,0,0,1),\allowbreak (1,0;3,0,2,1),\allowbreak (1,1;1,1,2,1)\rangle$\\
11 & 2 & $\langle (0,1;1,0,2,1),\allowbreak (1,0;1,0,0,1)\rangle$\\
12 & 4 & $\langle (0,1;1,0,2,1),\allowbreak (1,0;3,0,0,1)\rangle$\\
13 & 2 & $\langle (0,1;1,0,2,1),\allowbreak (1,0;1,0,2,1)\rangle$\\
14 & 4 & $\langle (0,1;1,0,2,1),\allowbreak (1,0;3,0,2,1)\rangle$\\
\bottomrule\end{longtable}
\endgroup
\subsection{$p=2,n=2,r=3$}
\begingroup\scriptsize
\begin{longtable}{r r p{0.76\textwidth}}
\toprule Class & $|\lambda(B)|$ & Affine generators\\\midrule\endhead
1 & 1 & $\langle (0,1;1,0,0,1),\allowbreak (1,0;1,0,0,1)\rangle$\\
2 & 2 & $\langle (0,1;1,0,0,1),\allowbreak (1,0;3,0,0,1)\rangle$\\
3 & 2 & $\langle (0,1;1,0,0,1),\allowbreak (1,0;1,0,2,1)\rangle$\\
4 & 2 & $\langle (0,1;1,0,0,1),\allowbreak (1,0;3,0,2,1),\allowbreak (1,1;3,0,2,1)\rangle$\\
5 & 2 & $\langle (0,1;3,0,0,1),\allowbreak (1,0;1,0,0,1)\rangle$\\
6 & 4 & $\langle (0,1;3,0,0,1),\allowbreak (1,0;1,0,2,1)\rangle$\\
7 & 4 & $\langle (0,1;3,0,0,1),\allowbreak (1,0;3,0,2,1)\rangle$\\
8 & 4 & $\langle (0,1;1,0,1,1)\rangle$\\
9 & 2 & $\langle (0,1;3,0,1,1)\rangle$\\
10 & 2 & $\langle (0,1;1,0,2,1),\allowbreak (1,0;1,0,0,1)\rangle$\\
11 & 4 & $\langle (0,1;1,0,2,1),\allowbreak (1,0;3,0,2,1)\rangle$\\
12 & 4 & $\langle (0,1;3,0,2,1),\allowbreak (1,0;1,0,2,1)\rangle$\\
\bottomrule\end{longtable}
\endgroup
\subsection{$p=2,n=3,r=1$}
\begingroup\scriptsize
\begin{longtable}{r r p{0.76\textwidth}}
\toprule Class & $|\lambda(B)|$ & Affine generators\\\midrule\endhead
1 & 1 & $\langle (0,1;1,0,0,1),\allowbreak (1,0;1,0,0,1)\rangle$\\
2 & 2 & $\langle (0,1;1,0,0,1),\allowbreak (1,0;1,1,0,1)\rangle$\\
3 & 2 & $\langle (0,1;1,0,0,1),\allowbreak (1,0;3,0,0,1),\allowbreak (2,0;1,0,0,1)\rangle$\\
4 & 4 & $\langle (0,1;1,0,0,1),\allowbreak (1,0;3,0,0,1),\allowbreak (2,0;1,1,0,1)\rangle$\\
5 & 4 & $\langle (0,1;1,0,0,1),\allowbreak (1,0;3,0,0,1),\allowbreak (2,0;5,0,0,1)\rangle$\\
6 & 4 & $\langle (0,1;1,0,0,1),\allowbreak (1,0;3,0,0,1),\allowbreak (2,0;1,0,4,1)\rangle$\\
7 & 2 & $\langle (0,1;1,0,0,1),\allowbreak (1,0;3,1,0,1),\allowbreak (2,0;1,0,0,1)\rangle$\\
8 & 4 & $\langle (0,1;1,0,0,1),\allowbreak (1,0;3,1,0,1),\allowbreak (2,0;5,0,0,1)\rangle$\\
9 & 4 & $\langle (0,1;1,0,0,1),\allowbreak (1,0;3,1,0,1),\allowbreak (2,0;5,1,0,1)\rangle$\\
10 & 2 & $\langle (0,1;1,0,0,1),\allowbreak (1,0;5,0,0,1)\rangle$\\
11 & 2 & $\langle (0,1;1,0,0,1),\allowbreak (1,0;7,0,0,1),\allowbreak (2,0;1,0,0,1)\rangle$\\
12 & 4 & $\langle (0,1;1,0,0,1),\allowbreak (1,0;7,0,0,1),\allowbreak (2,0;1,0,4,1)\rangle$\\
13 & 2 & $\langle (0,1;1,0,0,1),\allowbreak (1,0;1,0,4,1)\rangle$\\
14 & 4 & $\langle (0,1;1,0,0,1),\allowbreak (1,0;1,1,4,1)\rangle$\\
15 & 2 & $\langle (0,1;1,0,0,1),\allowbreak (1,0;3,0,4,1),\allowbreak (2,0;1,0,0,1)\rangle$\\
16 & 4 & $\langle (0,1;1,0,0,1),\allowbreak (1,0;3,0,4,1),\allowbreak (2,0;5,0,0,1)\rangle$\\
17 & 2 & $\langle (0,1;3,0,0,1),\allowbreak (1,0;1,0,0,1)\rangle$\\
18 & 4 & $\langle (0,1;3,0,0,1),\allowbreak (1,0;5,0,0,1)\rangle$\\
19 & 4 & $\langle (0,1;3,0,0,1),\allowbreak (1,0;1,0,4,1)\rangle$\\
20 & 4 & $\langle (0,1;3,0,0,1),\allowbreak (1,0;3,0,4,1)\rangle$\\
21 & 4 & $\langle (0,1;3,1,0,1),\allowbreak (1,0;1,1,0,1)\rangle$\\
22 & 4 & $\langle (0,1;3,1,0,1),\allowbreak (1,0;5,1,0,1)\rangle$\\
23 & 8 & $\langle (0,1;3,1,0,1),\allowbreak (1,0;1,1,4,1)\rangle$\\
24 & 8 & $\langle (0,1;3,1,0,1),\allowbreak (1,0;5,1,4,1)\rangle$\\
25 & 2 & $\langle (0,1;5,0,0,1),\allowbreak (1,0;1,0,0,1)\rangle$\\
26 & 4 & $\langle (0,1;5,0,0,1),\allowbreak (1,0;1,1,0,1)\rangle$\\
27 & 4 & $\langle (0,1;5,0,0,1),\allowbreak (1,0;3,0,0,1),\allowbreak (2,0;1,0,0,1)\rangle$\\
28 & 4 & $\langle (0,1;5,0,0,1),\allowbreak (1,0;3,0,0,1),\allowbreak (2,0;5,0,0,1)\rangle$\\
29 & 8 & $\langle (0,1;5,0,0,1),\allowbreak (1,0;3,0,0,1),\allowbreak (2,0;1,0,4,1)\rangle$\\
30 & 8 & $\langle (0,1;5,0,0,1),\allowbreak (1,0;3,0,0,1),\allowbreak (2,0;5,0,4,1)\rangle$\\
31 & 4 & $\langle (0,1;5,0,0,1),\allowbreak (1,0;1,0,4,1)\rangle$\\
32 & 4 & $\langle (0,1;5,0,0,1),\allowbreak (1,0;1,1,4,1)\rangle$\\
33 & 4 & $\langle (0,1;5,0,0,1),\allowbreak (1,0;3,0,4,1),\allowbreak (2,0;1,0,0,1)\rangle$\\
34 & 8 & $\langle (0,1;5,0,0,1),\allowbreak (1,0;3,0,4,1),\allowbreak (2,0;1,1,0,1)\rangle$\\
35 & 4 & $\langle (0,1;5,0,0,1),\allowbreak (1,0;3,0,4,1),\allowbreak (2,0;5,0,0,1)\rangle$\\
36 & 4 & $\langle (0,1;5,0,0,1),\allowbreak (1,0;3,1,4,1),\allowbreak (2,0;1,0,0,1)\rangle$\\
37 & 8 & $\langle (0,1;5,0,0,1),\allowbreak (1,0;3,1,4,1),\allowbreak (2,0;1,1,0,1)\rangle$\\
38 & 4 & $\langle (0,1;5,0,0,1),\allowbreak (1,0;3,1,4,1),\allowbreak (2,0;5,0,0,1)\rangle$\\
39 & 4 & $\langle (0,1;5,0,0,1),\allowbreak (1,0;5,0,4,1)\rangle$\\
40 & 4 & $\langle (0,1;5,0,0,1),\allowbreak (1,0;7,0,4,1),\allowbreak (1,1;3,0,4,1),\allowbreak (2,0;1,0,0,1)\rangle$\\
41 & 2 & $\langle (0,1;7,0,0,1),\allowbreak (1,0;1,0,0,1)\rangle$\\
42 & 4 & $\langle (0,1;7,0,0,1),\allowbreak (1,0;3,0,0,1)\rangle$\\
43 & 4 & $\langle (0,1;7,0,0,1),\allowbreak (1,0;1,0,4,1)\rangle$\\
44 & 4 & $\langle (0,1;7,0,0,1),\allowbreak (1,0;5,0,4,1)\rangle$\\
45 & 2 & $\langle (0,1;1,0,4,1),\allowbreak (1,0;1,0,0,1)\rangle$\\
46 & 4 & $\langle (0,1;1,0,4,1),\allowbreak (1,0;3,0,0,1),\allowbreak (2,0;1,0,0,1)\rangle$\\
47 & 8 & $\langle (0,1;1,0,4,1),\allowbreak (1,0;3,0,0,1),\allowbreak (2,0;5,0,0,1)\rangle$\\
48 & 4 & $\langle (0,1;1,0,4,1),\allowbreak (1,0;3,0,0,1),\allowbreak (2,0;1,0,4,1)\rangle$\\
49 & 8 & $\langle (0,1;1,0,4,1),\allowbreak (1,0;3,0,0,1),\allowbreak (2,0;5,0,4,1)\rangle$\\
50 & 4 & $\langle (0,1;1,0,4,1),\allowbreak (1,0;5,0,0,1)\rangle$\\
51 & 4 & $\langle (0,1;1,0,4,1),\allowbreak (1,0;7,0,0,1),\allowbreak (2,0;1,0,0,1)\rangle$\\
52 & 4 & $\langle (0,1;1,0,4,1),\allowbreak (1,0;7,0,0,1),\allowbreak (2,0;1,0,4,1)\rangle$\\
53 & 8 & $\langle (0,1;1,0,4,1),\allowbreak (1,0;7,0,0,1),\allowbreak (2,0;5,0,4,1)\rangle$\\
54 & 2 & $\langle (0,1;1,0,4,1),\allowbreak (1,0;1,0,4,1)\rangle$\\
55 & 4 & $\langle (0,1;1,0,4,1),\allowbreak (1,0;3,0,4,1),\allowbreak (2,0;1,0,0,1)\rangle$\\
56 & 8 & $\langle (0,1;1,0,4,1),\allowbreak (1,0;3,0,4,1),\allowbreak (2,0;5,0,0,1)\rangle$\\
57 & 4 & $\langle (0,1;1,0,4,1),\allowbreak (1,0;5,0,4,1)\rangle$\\
58 & 4 & $\langle (0,1;1,0,4,1),\allowbreak (1,0;7,0,4,1),\allowbreak (2,0;1,0,0,1)\rangle$\\
59 & 2 & $\langle (0,1;3,0,4,1),\allowbreak (1,0;1,0,0,1)\rangle$\\
60 & 4 & $\langle (0,1;3,0,4,1),\allowbreak (1,0;3,0,0,1)\rangle$\\
61 & 4 & $\langle (0,1;3,0,4,1),\allowbreak (1,0;5,0,0,1)\rangle$\\
62 & 4 & $\langle (0,1;3,0,4,1),\allowbreak (1,0;7,0,0,1)\rangle$\\
63 & 4 & $\langle (0,1;3,0,4,1),\allowbreak (1,0;1,0,4,1)\rangle$\\
64 & 2 & $\langle (0,1;3,0,4,1),\allowbreak (1,0;3,0,4,1)\rangle$\\
65 & 4 & $\langle (0,1;3,0,4,1),\allowbreak (1,0;5,0,4,1)\rangle$\\
66 & 4 & $\langle (0,1;3,0,4,1),\allowbreak (1,0;7,0,4,1)\rangle$\\
\bottomrule\end{longtable}
\endgroup
\subsection{$p=2,n=3,r=3$}
\begingroup\scriptsize
\begin{longtable}{r r p{0.76\textwidth}}
\toprule Class & $|\lambda(B)|$ & Affine generators\\\midrule\endhead
1 & 1 & $\langle (0,1;1,0,0,1),\allowbreak (1,0;1,0,0,1)\rangle$\\
2 & 2 & $\langle (0,1;1,0,0,1),\allowbreak (1,0;3,0,0,1)\rangle$\\
3 & 2 & $\langle (0,1;1,0,0,1),\allowbreak (1,0;5,0,0,1)\rangle$\\
4 & 2 & $\langle (0,1;1,0,0,1),\allowbreak (1,0;7,0,0,1)\rangle$\\
5 & 4 & $\langle (0,1;1,0,0,1),\allowbreak (1,0;1,0,2,1)\rangle$\\
6 & 2 & $\langle (0,1;1,0,0,1),\allowbreak (1,0;3,0,2,1),\allowbreak (1,1;3,0,2,1)\rangle$\\
7 & 4 & $\langle (0,1;1,0,0,1),\allowbreak (1,0;3,0,2,1),\allowbreak (1,1;7,0,2,1)\rangle$\\
8 & 4 & $\langle (0,1;1,0,0,1),\allowbreak (1,0;3,0,2,1),\allowbreak (1,1;3,0,6,1)\rangle$\\
9 & 4 & $\langle (0,1;1,0,0,1),\allowbreak (1,0;3,0,2,1),\allowbreak (1,1;7,0,6,1)\rangle$\\
10 & 4 & $\langle (0,1;1,0,0,1),\allowbreak (1,0;5,0,2,1)\rangle$\\
11 & 4 & $\langle (0,1;1,0,0,1),\allowbreak (1,0;7,0,2,1),\allowbreak (1,1;3,0,2,1)\rangle$\\
12 & 2 & $\langle (0,1;1,0,0,1),\allowbreak (1,0;7,0,2,1),\allowbreak (1,1;7,0,2,1)\rangle$\\
13 & 4 & $\langle (0,1;1,0,0,1),\allowbreak (1,0;7,0,2,1),\allowbreak (1,1;7,0,6,1)\rangle$\\
14 & 2 & $\langle (0,1;1,0,0,1),\allowbreak (1,0;1,0,4,1)\rangle$\\
15 & 2 & $\langle (0,1;1,0,0,1),\allowbreak (1,0;5,0,4,1)\rangle$\\
16 & 4 & $\langle (0,1;1,0,0,1),\allowbreak (1,0;1,0,6,1)\rangle$\\
17 & 4 & $\langle (0,1;1,0,0,1),\allowbreak (1,0;3,0,6,1),\allowbreak (1,1;3,0,2,1)\rangle$\\
18 & 4 & $\langle (0,1;1,0,0,1),\allowbreak (1,0;3,0,6,1),\allowbreak (1,1;7,0,2,1)\rangle$\\
19 & 4 & $\langle (0,1;1,0,0,1),\allowbreak (1,0;5,0,6,1)\rangle$\\
20 & 4 & $\langle (0,1;1,0,0,1),\allowbreak (1,0;7,0,6,1),\allowbreak (1,1;7,0,2,1)\rangle$\\
21 & 2 & $\langle (0,1;3,0,0,1),\allowbreak (1,0;1,0,0,1)\rangle$\\
22 & 2 & $\langle (0,1;3,0,0,1),\allowbreak (1,0;3,0,0,1),\allowbreak (2,0;1,0,0,1)\rangle$\\
23 & 4 & $\langle (0,1;3,0,0,1),\allowbreak (1,0;3,0,0,1),\allowbreak (2,0;5,0,0,1)\rangle$\\
24 & 4 & $\langle (0,1;3,0,0,1),\allowbreak (1,0;3,0,0,1),\allowbreak (2,0;1,0,4,1)\rangle$\\
25 & 4 & $\langle (0,1;3,0,0,1),\allowbreak (1,0;3,0,0,1),\allowbreak (2,0;5,0,4,1)\rangle$\\
26 & 4 & $\langle (0,1;3,0,0,1),\allowbreak (1,0;5,0,0,1)\rangle$\\
27 & 4 & $\langle (0,1;3,0,0,1),\allowbreak (1,0;7,0,0,1),\allowbreak (2,0;1,0,0,1)\rangle$\\
28 & 8 & $\langle (0,1;3,0,0,1),\allowbreak (1,0;7,0,0,1),\allowbreak (2,0;1,0,4,1)\rangle$\\
29 & 8 & $\langle (0,1;3,0,0,1),\allowbreak (1,0;7,0,0,1),\allowbreak (2,0;5,0,4,1)\rangle$\\
30 & 8 & $\langle (0,1;3,0,0,1),\allowbreak (1,0;1,0,2,1)\rangle$\\
31 & 8 & $\langle (0,1;3,0,0,1),\allowbreak (1,0;3,0,2,1)\rangle$\\
32 & 8 & $\langle (0,1;3,0,0,1),\allowbreak (1,0;5,0,2,1)\rangle$\\
33 & 8 & $\langle (0,1;3,0,0,1),\allowbreak (1,0;7,0,2,1)\rangle$\\
34 & 4 & $\langle (0,1;3,0,0,1),\allowbreak (1,0;1,0,4,1)\rangle$\\
35 & 4 & $\langle (0,1;3,0,0,1),\allowbreak (1,0;3,0,4,1),\allowbreak (2,0;1,0,0,1)\rangle$\\
36 & 8 & $\langle (0,1;3,0,0,1),\allowbreak (1,0;3,0,4,1),\allowbreak (2,0;5,0,0,1)\rangle$\\
37 & 4 & $\langle (0,1;3,0,0,1),\allowbreak (1,0;5,0,4,1)\rangle$\\
38 & 4 & $\langle (0,1;3,0,0,1),\allowbreak (1,0;7,0,4,1),\allowbreak (2,0;1,0,0,1)\rangle$\\
39 & 8 & $\langle (0,1;3,0,0,1),\allowbreak (1,0;1,0,6,1)\rangle$\\
40 & 8 & $\langle (0,1;3,0,0,1),\allowbreak (1,0;5,0,6,1)\rangle$\\
41 & 2 & $\langle (0,1;5,0,0,1),\allowbreak (1,0;1,0,0,1)\rangle$\\
42 & 4 & $\langle (0,1;5,0,0,1),\allowbreak (1,0;3,0,0,1)\rangle$\\
43 & 2 & $\langle (0,1;5,0,0,1),\allowbreak (1,0;5,0,0,1)\rangle$\\
44 & 4 & $\langle (0,1;5,0,0,1),\allowbreak (1,0;7,0,0,1)\rangle$\\
45 & 8 & $\langle (0,1;5,0,0,1),\allowbreak (1,0;1,0,2,1)\rangle$\\
46 & 4 & $\langle (0,1;5,0,0,1),\allowbreak (1,0;3,0,2,1),\allowbreak (1,1;7,0,2,1)\rangle$\\
47 & 8 & $\langle (0,1;5,0,0,1),\allowbreak (1,0;3,0,2,1),\allowbreak (1,1;3,0,6,1)\rangle$\\
48 & 8 & $\langle (0,1;5,0,0,1),\allowbreak (1,0;3,0,2,1),\allowbreak (1,1;7,0,6,1)\rangle$\\
49 & 8 & $\langle (0,1;5,0,0,1),\allowbreak (1,0;5,0,2,1)\rangle$\\
50 & 4 & $\langle (0,1;5,0,0,1),\allowbreak (1,0;7,0,2,1),\allowbreak (1,1;3,0,2,1)\rangle$\\
51 & 8 & $\langle (0,1;5,0,0,1),\allowbreak (1,0;7,0,2,1),\allowbreak (1,1;3,0,6,1)\rangle$\\
52 & 4 & $\langle (0,1;5,0,0,1),\allowbreak (1,0;1,0,4,1)\rangle$\\
53 & 4 & $\langle (0,1;5,0,0,1),\allowbreak (1,0;5,0,4,1)\rangle$\\
54 & 8 & $\langle (0,1;5,0,0,1),\allowbreak (1,0;1,0,6,1)\rangle$\\
55 & 8 & $\langle (0,1;5,0,0,1),\allowbreak (1,0;3,0,6,1),\allowbreak (1,1;3,0,2,1)\rangle$\\
56 & 8 & $\langle (0,1;5,0,0,1),\allowbreak (1,0;3,0,6,1),\allowbreak (1,1;7,0,2,1)\rangle$\\
57 & 8 & $\langle (0,1;5,0,0,1),\allowbreak (1,0;5,0,6,1)\rangle$\\
58 & 8 & $\langle (0,1;5,0,0,1),\allowbreak (1,0;7,0,6,1),\allowbreak (1,1;3,0,2,1)\rangle$\\
59 & 2 & $\langle (0,1;7,0,0,1),\allowbreak (1,0;1,0,0,1)\rangle$\\
60 & 4 & $\langle (0,1;7,0,0,1),\allowbreak (1,0;3,0,0,1),\allowbreak (2,0;1,0,0,1)\rangle$\\
61 & 4 & $\langle (0,1;7,0,0,1),\allowbreak (1,0;3,0,0,1),\allowbreak (2,0;5,0,0,1)\rangle$\\
62 & 8 & $\langle (0,1;7,0,0,1),\allowbreak (1,0;3,0,0,1),\allowbreak (2,0;1,0,4,1)\rangle$\\
63 & 4 & $\langle (0,1;7,0,0,1),\allowbreak (1,0;5,0,0,1)\rangle$\\
64 & 2 & $\langle (0,1;7,0,0,1),\allowbreak (1,0;7,0,0,1),\allowbreak (2,0;1,0,0,1)\rangle$\\
65 & 4 & $\langle (0,1;7,0,0,1),\allowbreak (1,0;7,0,0,1),\allowbreak (2,0;1,0,4,1)\rangle$\\
66 & 8 & $\langle (0,1;7,0,0,1),\allowbreak (1,0;1,0,2,1)\rangle$\\
67 & 8 & $\langle (0,1;7,0,0,1),\allowbreak (1,0;3,0,2,1)\rangle$\\
68 & 8 & $\langle (0,1;7,0,0,1),\allowbreak (1,0;5,0,2,1)\rangle$\\
69 & 8 & $\langle (0,1;7,0,0,1),\allowbreak (1,0;7,0,2,1)\rangle$\\
70 & 4 & $\langle (0,1;7,0,0,1),\allowbreak (1,0;1,0,4,1)\rangle$\\
71 & 4 & $\langle (0,1;7,0,0,1),\allowbreak (1,0;3,0,4,1),\allowbreak (2,0;1,0,0,1)\rangle$\\
72 & 8 & $\langle (0,1;7,0,0,1),\allowbreak (1,0;3,0,4,1),\allowbreak (2,0;5,0,0,1)\rangle$\\
73 & 4 & $\langle (0,1;7,0,0,1),\allowbreak (1,0;5,0,4,1)\rangle$\\
74 & 4 & $\langle (0,1;7,0,0,1),\allowbreak (1,0;7,0,4,1),\allowbreak (1,1;1,0,4,1),\allowbreak (2,0;1,0,0,1)\rangle$\\
75 & 8 & $\langle (0,1;7,0,0,1),\allowbreak (1,0;1,0,6,1)\rangle$\\
76 & 8 & $\langle (0,1;7,0,0,1),\allowbreak (1,0;5,0,6,1)\rangle$\\
77 & 8 & $\langle (0,1;1,0,2,1),\allowbreak (1,0;3,0,0,1)\rangle$\\
78 & 8 & $\langle (0,1;1,0,2,1),\allowbreak (1,0;7,0,0,1)\rangle$\\
79 & 4 & $\langle (0,1;1,0,2,1),\allowbreak (1,0;1,0,2,1)\rangle$\\
80 & 8 & $\langle (0,1;1,0,2,1),\allowbreak (1,0;5,0,2,1)\rangle$\\
81 & 8 & $\langle (0,1;1,0,2,1),\allowbreak (1,0;3,0,4,1)\rangle$\\
82 & 8 & $\langle (0,1;1,0,2,1),\allowbreak (1,0;7,0,4,1)\rangle$\\
83 & 4 & $\langle (0,1;1,0,2,1),\allowbreak (1,0;1,0,6,1)\rangle$\\
84 & 8 & $\langle (0,1;1,0,2,1),\allowbreak (1,0;5,0,6,1)\rangle$\\
85 & 2 & $\langle (0,1;3,0,2,1),\allowbreak (1,0;1,0,0,1)\rangle$\\
86 & 4 & $\langle (0,1;3,0,2,1),\allowbreak (1,0;5,0,0,1)\rangle$\\
87 & 2 & $\langle (0,1;3,0,2,1),\allowbreak (1,0;3,0,2,1)\rangle$\\
88 & 4 & $\langle (0,1;3,0,2,1),\allowbreak (1,0;7,0,2,1)\rangle$\\
89 & 4 & $\langle (0,1;3,0,2,1),\allowbreak (1,0;1,0,4,1)\rangle$\\
90 & 4 & $\langle (0,1;3,0,2,1),\allowbreak (1,0;5,0,4,1)\rangle$\\
91 & 4 & $\langle (0,1;3,0,2,1),\allowbreak (1,0;3,0,6,1)\rangle$\\
92 & 4 & $\langle (0,1;3,0,2,1),\allowbreak (1,0;7,0,6,1)\rangle$\\
93 & 8 & $\langle (0,1;5,0,2,1),\allowbreak (1,0;3,0,0,1)\rangle$\\
94 & 8 & $\langle (0,1;5,0,2,1),\allowbreak (1,0;7,0,0,1)\rangle$\\
95 & 8 & $\langle (0,1;5,0,2,1),\allowbreak (1,0;1,0,2,1)\rangle$\\
96 & 4 & $\langle (0,1;5,0,2,1),\allowbreak (1,0;5,0,2,1)\rangle$\\
97 & 8 & $\langle (0,1;5,0,2,1),\allowbreak (1,0;3,0,4,1)\rangle$\\
98 & 8 & $\langle (0,1;5,0,2,1),\allowbreak (1,0;7,0,4,1)\rangle$\\
99 & 8 & $\langle (0,1;5,0,2,1),\allowbreak (1,0;1,0,6,1)\rangle$\\
100 & 4 & $\langle (0,1;5,0,2,1),\allowbreak (1,0;5,0,6,1)\rangle$\\
101 & 2 & $\langle (0,1;7,0,2,1),\allowbreak (1,0;1,0,0,1)\rangle$\\
102 & 4 & $\langle (0,1;7,0,2,1),\allowbreak (1,0;5,0,0,1)\rangle$\\
103 & 4 & $\langle (0,1;7,0,2,1),\allowbreak (1,0;3,0,2,1)\rangle$\\
104 & 2 & $\langle (0,1;7,0,2,1),\allowbreak (1,0;7,0,2,1)\rangle$\\
105 & 4 & $\langle (0,1;7,0,2,1),\allowbreak (1,0;1,0,4,1)\rangle$\\
106 & 4 & $\langle (0,1;7,0,2,1),\allowbreak (1,0;5,0,4,1)\rangle$\\
107 & 4 & $\langle (0,1;7,0,2,1),\allowbreak (1,0;3,0,6,1)\rangle$\\
108 & 4 & $\langle (0,1;7,0,2,1),\allowbreak (1,0;7,0,6,1)\rangle$\\
109 & 2 & $\langle (0,1;1,0,4,1),\allowbreak (1,0;1,0,0,1)\rangle$\\
110 & 4 & $\langle (0,1;1,0,4,1),\allowbreak (1,0;3,0,0,1)\rangle$\\
111 & 4 & $\langle (0,1;1,0,4,1),\allowbreak (1,0;5,0,0,1)\rangle$\\
112 & 4 & $\langle (0,1;1,0,4,1),\allowbreak (1,0;7,0,0,1)\rangle$\\
113 & 4 & $\langle (0,1;1,0,4,1),\allowbreak (1,0;3,0,2,1),\allowbreak (1,1;3,0,6,1)\rangle$\\
114 & 8 & $\langle (0,1;1,0,4,1),\allowbreak (1,0;3,0,2,1),\allowbreak (1,1;7,0,6,1)\rangle$\\
115 & 8 & $\langle (0,1;1,0,4,1),\allowbreak (1,0;7,0,2,1),\allowbreak (1,1;3,0,6,1)\rangle$\\
116 & 4 & $\langle (0,1;1,0,4,1),\allowbreak (1,0;7,0,2,1),\allowbreak (1,1;7,0,6,1)\rangle$\\
117 & 2 & $\langle (0,1;1,0,4,1),\allowbreak (1,0;1,0,4,1)\rangle$\\
118 & 4 & $\langle (0,1;1,0,4,1),\allowbreak (1,0;5,0,4,1)\rangle$\\
119 & 4 & $\langle (0,1;3,0,4,1),\allowbreak (1,0;3,0,0,1),\allowbreak (2,0;1,0,4,1)\rangle$\\
120 & 8 & $\langle (0,1;3,0,4,1),\allowbreak (1,0;3,0,0,1),\allowbreak (2,0;5,0,4,1)\rangle$\\
121 & 8 & $\langle (0,1;3,0,4,1),\allowbreak (1,0;7,0,0,1),\allowbreak (2,0;1,0,4,1)\rangle$\\
122 & 4 & $\langle (0,1;3,0,4,1),\allowbreak (1,0;7,0,0,1),\allowbreak (2,0;5,0,4,1)\rangle$\\
123 & 8 & $\langle (0,1;3,0,4,1),\allowbreak (1,0;1,0,2,1)\rangle$\\
124 & 8 & $\langle (0,1;3,0,4,1),\allowbreak (1,0;3,0,2,1)\rangle$\\
125 & 8 & $\langle (0,1;3,0,4,1),\allowbreak (1,0;5,0,2,1)\rangle$\\
126 & 8 & $\langle (0,1;3,0,4,1),\allowbreak (1,0;7,0,2,1)\rangle$\\
127 & 8 & $\langle (0,1;3,0,4,1),\allowbreak (1,0;1,0,6,1)\rangle$\\
128 & 8 & $\langle (0,1;3,0,4,1),\allowbreak (1,0;5,0,6,1)\rangle$\\
129 & 2 & $\langle (0,1;5,0,4,1),\allowbreak (1,0;1,0,0,1)\rangle$\\
130 & 4 & $\langle (0,1;5,0,4,1),\allowbreak (1,0;3,0,0,1)\rangle$\\
131 & 4 & $\langle (0,1;5,0,4,1),\allowbreak (1,0;5,0,0,1)\rangle$\\
132 & 4 & $\langle (0,1;5,0,4,1),\allowbreak (1,0;7,0,0,1)\rangle$\\
133 & 4 & $\langle (0,1;5,0,4,1),\allowbreak (1,0;3,0,2,1),\allowbreak (1,1;7,0,6,1)\rangle$\\
134 & 4 & $\langle (0,1;5,0,4,1),\allowbreak (1,0;7,0,2,1),\allowbreak (1,1;3,0,6,1)\rangle$\\
135 & 4 & $\langle (0,1;5,0,4,1),\allowbreak (1,0;1,0,4,1)\rangle$\\
136 & 2 & $\langle (0,1;5,0,4,1),\allowbreak (1,0;5,0,4,1)\rangle$\\
137 & 8 & $\langle (0,1;7,0,4,1),\allowbreak (1,0;3,0,0,1),\allowbreak (2,0;1,0,4,1)\rangle$\\
138 & 4 & $\langle (0,1;7,0,4,1),\allowbreak (1,0;7,0,0,1),\allowbreak (2,0;1,0,4,1)\rangle$\\
139 & 8 & $\langle (0,1;7,0,4,1),\allowbreak (1,0;1,0,2,1)\rangle$\\
140 & 8 & $\langle (0,1;7,0,4,1),\allowbreak (1,0;3,0,2,1)\rangle$\\
141 & 8 & $\langle (0,1;7,0,4,1),\allowbreak (1,0;5,0,2,1)\rangle$\\
142 & 8 & $\langle (0,1;7,0,4,1),\allowbreak (1,0;7,0,2,1)\rangle$\\
143 & 8 & $\langle (0,1;7,0,4,1),\allowbreak (1,0;1,0,6,1)\rangle$\\
144 & 8 & $\langle (0,1;7,0,4,1),\allowbreak (1,0;5,0,6,1)\rangle$\\
\bottomrule\end{longtable}
\endgroup
\subsection{$p=2,n=3,r=5$}
\begingroup\scriptsize
\begin{longtable}{r r p{0.76\textwidth}}
\toprule Class & $|\lambda(B)|$ & Affine generators\\\midrule\endhead
1 & 1 & $\langle (0,1;1,0,0,1),\allowbreak (1,0;1,0,0,1)\rangle$\\
2 & 2 & $\langle (0,1;1,0,0,1),\allowbreak (1,0;1,1,0,1)\rangle$\\
3 & 2 & $\langle (0,1;1,0,0,1),\allowbreak (1,0;3,0,0,1),\allowbreak (2,0;1,0,0,1)\rangle$\\
4 & 4 & $\langle (0,1;1,0,0,1),\allowbreak (1,0;3,0,0,1),\allowbreak (2,0;5,0,0,1)\rangle$\\
5 & 4 & $\langle (0,1;1,0,0,1),\allowbreak (1,0;3,0,0,1),\allowbreak (2,0;1,0,4,1)\rangle$\\
6 & 4 & $\langle (0,1;1,0,0,1),\allowbreak (1,0;3,0,0,1),\allowbreak (2,0;5,0,4,1)\rangle$\\
7 & 2 & $\langle (0,1;1,0,0,1),\allowbreak (1,0;5,0,0,1)\rangle$\\
8 & 2 & $\langle (0,1;1,0,0,1),\allowbreak (1,0;1,0,4,1)\rangle$\\
9 & 4 & $\langle (0,1;1,0,0,1),\allowbreak (1,0;1,1,4,1)\rangle$\\
10 & 2 & $\langle (0,1;1,0,0,1),\allowbreak (1,0;3,0,4,1),\allowbreak (2,0;1,0,0,1)\rangle$\\
11 & 4 & $\langle (0,1;1,0,0,1),\allowbreak (1,0;3,0,4,1),\allowbreak (2,0;1,1,0,1)\rangle$\\
12 & 4 & $\langle (0,1;1,0,0,1),\allowbreak (1,0;3,0,4,1),\allowbreak (2,0;5,0,0,1)\rangle$\\
13 & 2 & $\langle (0,1;1,0,0,1),\allowbreak (1,0;3,1,4,1),\allowbreak (2,0;1,0,0,1)\rangle$\\
14 & 4 & $\langle (0,1;1,0,0,1),\allowbreak (1,0;3,1,4,1),\allowbreak (2,0;1,1,0,1)\rangle$\\
15 & 4 & $\langle (0,1;1,0,0,1),\allowbreak (1,0;3,1,4,1),\allowbreak (2,0;5,0,0,1)\rangle$\\
16 & 2 & $\langle (0,1;1,0,0,1),\allowbreak (1,0;7,0,4,1),\allowbreak (1,1;7,0,4,1),\allowbreak (2,0;1,0,0,1)\rangle$\\
17 & 2 & $\langle (0,1;3,0,0,1),\allowbreak (1,0;1,0,0,1)\rangle$\\
18 & 2 & $\langle (0,1;3,0,0,1),\allowbreak (1,0;3,0,0,1)\rangle$\\
19 & 4 & $\langle (0,1;3,0,0,1),\allowbreak (1,0;5,0,0,1)\rangle$\\
20 & 4 & $\langle (0,1;3,0,0,1),\allowbreak (1,0;7,0,0,1)\rangle$\\
21 & 4 & $\langle (0,1;3,0,0,1),\allowbreak (1,0;1,0,4,1)\rangle$\\
22 & 4 & $\langle (0,1;3,0,0,1),\allowbreak (1,0;3,0,4,1)\rangle$\\
23 & 4 & $\langle (0,1;3,0,0,1),\allowbreak (1,0;5,0,4,1)\rangle$\\
24 & 4 & $\langle (0,1;3,0,0,1),\allowbreak (1,0;7,0,4,1)\rangle$\\
25 & 2 & $\langle (0,1;5,0,0,1),\allowbreak (1,0;1,0,0,1)\rangle$\\
26 & 4 & $\langle (0,1;5,0,0,1),\allowbreak (1,0;1,1,0,1)\rangle$\\
27 & 4 & $\langle (0,1;5,0,0,1),\allowbreak (1,0;3,0,0,1),\allowbreak (2,0;1,0,0,1)\rangle$\\
28 & 8 & $\langle (0,1;5,0,0,1),\allowbreak (1,0;3,0,0,1),\allowbreak (2,0;1,1,0,1)\rangle$\\
29 & 4 & $\langle (0,1;5,0,0,1),\allowbreak (1,0;3,0,0,1),\allowbreak (2,0;5,0,0,1)\rangle$\\
30 & 8 & $\langle (0,1;5,0,0,1),\allowbreak (1,0;3,0,0,1),\allowbreak (2,0;1,0,4,1)\rangle$\\
31 & 4 & $\langle (0,1;5,0,0,1),\allowbreak (1,0;3,1,0,1),\allowbreak (2,0;1,0,0,1)\rangle$\\
32 & 4 & $\langle (0,1;5,0,0,1),\allowbreak (1,0;3,1,0,1),\allowbreak (2,0;5,0,0,1)\rangle$\\
33 & 8 & $\langle (0,1;5,0,0,1),\allowbreak (1,0;3,1,0,1),\allowbreak (2,0;5,1,0,1)\rangle$\\
34 & 4 & $\langle (0,1;5,0,0,1),\allowbreak (1,0;7,0,0,1),\allowbreak (2,0;1,0,0,1)\rangle$\\
35 & 8 & $\langle (0,1;5,0,0,1),\allowbreak (1,0;7,0,0,1),\allowbreak (2,0;1,0,4,1)\rangle$\\
36 & 4 & $\langle (0,1;5,0,0,1),\allowbreak (1,0;1,0,4,1)\rangle$\\
37 & 4 & $\langle (0,1;5,0,0,1),\allowbreak (1,0;1,1,4,1)\rangle$\\
38 & 4 & $\langle (0,1;5,0,0,1),\allowbreak (1,0;3,0,4,1),\allowbreak (2,0;1,0,0,1)\rangle$\\
39 & 4 & $\langle (0,1;5,0,0,1),\allowbreak (1,0;3,0,4,1),\allowbreak (2,0;5,0,0,1)\rangle$\\
40 & 4 & $\langle (0,1;5,0,0,1),\allowbreak (1,0;5,0,4,1)\rangle$\\
41 & 2 & $\langle (0,1;1,0,4,1),\allowbreak (1,0;1,0,0,1)\rangle$\\
42 & 4 & $\langle (0,1;1,0,4,1),\allowbreak (1,0;3,0,0,1),\allowbreak (2,0;1,0,0,1)\rangle$\\
43 & 8 & $\langle (0,1;1,0,4,1),\allowbreak (1,0;3,0,0,1),\allowbreak (2,0;5,0,0,1)\rangle$\\
44 & 4 & $\langle (0,1;1,0,4,1),\allowbreak (1,0;3,0,0,1),\allowbreak (2,0;1,0,4,1)\rangle$\\
45 & 8 & $\langle (0,1;1,0,4,1),\allowbreak (1,0;3,0,0,1),\allowbreak (2,0;5,0,4,1)\rangle$\\
46 & 4 & $\langle (0,1;1,0,4,1),\allowbreak (1,0;5,0,0,1)\rangle$\\
47 & 4 & $\langle (0,1;1,0,4,1),\allowbreak (1,0;7,0,0,1),\allowbreak (2,0;1,0,0,1)\rangle$\\
48 & 4 & $\langle (0,1;1,0,4,1),\allowbreak (1,0;7,0,0,1),\allowbreak (2,0;1,0,4,1)\rangle$\\
49 & 8 & $\langle (0,1;1,0,4,1),\allowbreak (1,0;7,0,0,1),\allowbreak (2,0;5,0,4,1)\rangle$\\
50 & 2 & $\langle (0,1;1,0,4,1),\allowbreak (1,0;1,0,4,1)\rangle$\\
51 & 4 & $\langle (0,1;1,0,4,1),\allowbreak (1,0;3,0,4,1),\allowbreak (2,0;1,0,0,1)\rangle$\\
52 & 8 & $\langle (0,1;1,0,4,1),\allowbreak (1,0;3,0,4,1),\allowbreak (2,0;5,0,0,1)\rangle$\\
53 & 4 & $\langle (0,1;1,0,4,1),\allowbreak (1,0;5,0,4,1)\rangle$\\
54 & 4 & $\langle (0,1;1,0,4,1),\allowbreak (1,0;7,0,4,1),\allowbreak (2,0;1,0,0,1)\rangle$\\
55 & 2 & $\langle (0,1;3,0,4,1),\allowbreak (1,0;1,0,0,1)\rangle$\\
56 & 4 & $\langle (0,1;3,0,4,1),\allowbreak (1,0;3,0,0,1)\rangle$\\
57 & 4 & $\langle (0,1;3,0,4,1),\allowbreak (1,0;5,0,0,1)\rangle$\\
58 & 4 & $\langle (0,1;3,0,4,1),\allowbreak (1,0;7,0,0,1)\rangle$\\
59 & 4 & $\langle (0,1;3,1,4,1),\allowbreak (1,0;1,1,0,1)\rangle$\\
60 & 8 & $\langle (0,1;3,1,4,1),\allowbreak (1,0;3,0,0,1)\rangle$\\
61 & 4 & $\langle (0,1;3,1,4,1),\allowbreak (1,0;5,1,0,1)\rangle$\\
62 & 8 & $\langle (0,1;3,1,4,1),\allowbreak (1,0;7,0,0,1)\rangle$\\
63 & 2 & $\langle (0,1;7,0,4,1),\allowbreak (1,0;1,0,0,1)\rangle$\\
64 & 4 & $\langle (0,1;7,0,4,1),\allowbreak (1,0;3,0,0,1)\rangle$\\
65 & 4 & $\langle (0,1;7,0,4,1),\allowbreak (1,0;5,0,0,1)\rangle$\\
66 & 4 & $\langle (0,1;7,0,4,1),\allowbreak (1,0;7,0,0,1)\rangle$\\
\bottomrule\end{longtable}
\endgroup
\subsection{$p=2,n=3,r=7$}
\begingroup\scriptsize
\begin{longtable}{r r p{0.76\textwidth}}
\toprule Class & $|\lambda(B)|$ & Affine generators\\\midrule\endhead
1 & 1 & $\langle (0,1;1,0,0,1),\allowbreak (1,0;1,0,0,1)\rangle$\\
2 & 2 & $\langle (0,1;1,0,0,1),\allowbreak (1,0;3,0,0,1)\rangle$\\
3 & 2 & $\langle (0,1;1,0,0,1),\allowbreak (1,0;5,0,0,1)\rangle$\\
4 & 2 & $\langle (0,1;1,0,0,1),\allowbreak (1,0;7,0,0,1)\rangle$\\
5 & 4 & $\langle (0,1;1,0,0,1),\allowbreak (1,0;1,0,2,1)\rangle$\\
6 & 2 & $\langle (0,1;1,0,0,1),\allowbreak (1,0;3,0,2,1),\allowbreak (1,1;3,0,2,1)\rangle$\\
7 & 4 & $\langle (0,1;1,0,0,1),\allowbreak (1,0;3,0,2,1),\allowbreak (1,1;7,0,2,1)\rangle$\\
8 & 4 & $\langle (0,1;1,0,0,1),\allowbreak (1,0;3,0,2,1),\allowbreak (1,1;3,0,6,1)\rangle$\\
9 & 4 & $\langle (0,1;1,0,0,1),\allowbreak (1,0;3,0,2,1),\allowbreak (1,1;7,0,6,1)\rangle$\\
10 & 4 & $\langle (0,1;1,0,0,1),\allowbreak (1,0;5,0,2,1)\rangle$\\
11 & 4 & $\langle (0,1;1,0,0,1),\allowbreak (1,0;7,0,2,1),\allowbreak (1,1;3,0,2,1)\rangle$\\
12 & 2 & $\langle (0,1;1,0,0,1),\allowbreak (1,0;7,0,2,1),\allowbreak (1,1;7,0,2,1)\rangle$\\
13 & 4 & $\langle (0,1;1,0,0,1),\allowbreak (1,0;7,0,2,1),\allowbreak (1,1;7,0,6,1)\rangle$\\
14 & 2 & $\langle (0,1;1,0,0,1),\allowbreak (1,0;1,0,4,1)\rangle$\\
15 & 2 & $\langle (0,1;1,0,0,1),\allowbreak (1,0;5,0,4,1)\rangle$\\
16 & 4 & $\langle (0,1;1,0,0,1),\allowbreak (1,0;1,0,6,1)\rangle$\\
17 & 4 & $\langle (0,1;1,0,0,1),\allowbreak (1,0;3,0,6,1),\allowbreak (1,1;3,0,2,1)\rangle$\\
18 & 4 & $\langle (0,1;1,0,0,1),\allowbreak (1,0;3,0,6,1),\allowbreak (1,1;7,0,2,1)\rangle$\\
19 & 4 & $\langle (0,1;1,0,0,1),\allowbreak (1,0;5,0,6,1)\rangle$\\
20 & 4 & $\langle (0,1;1,0,0,1),\allowbreak (1,0;7,0,6,1),\allowbreak (1,1;7,0,2,1)\rangle$\\
21 & 2 & $\langle (0,1;3,0,0,1),\allowbreak (1,0;1,0,0,1)\rangle$\\
22 & 4 & $\langle (0,1;3,0,0,1),\allowbreak (1,0;5,0,0,1)\rangle$\\
23 & 4 & $\langle (0,1;3,0,0,1),\allowbreak (1,0;7,0,0,1),\allowbreak (2,0;1,0,0,1)\rangle$\\
24 & 8 & $\langle (0,1;3,0,0,1),\allowbreak (1,0;7,0,0,1),\allowbreak (2,0;1,0,4,1)\rangle$\\
25 & 8 & $\langle (0,1;3,0,0,1),\allowbreak (1,0;7,0,0,1),\allowbreak (2,0;5,0,4,1)\rangle$\\
26 & 8 & $\langle (0,1;3,0,0,1),\allowbreak (1,0;1,0,2,1)\rangle$\\
27 & 8 & $\langle (0,1;3,0,0,1),\allowbreak (1,0;3,0,2,1)\rangle$\\
28 & 8 & $\langle (0,1;3,0,0,1),\allowbreak (1,0;5,0,2,1)\rangle$\\
29 & 8 & $\langle (0,1;3,0,0,1),\allowbreak (1,0;7,0,2,1)\rangle$\\
30 & 4 & $\langle (0,1;3,0,0,1),\allowbreak (1,0;1,0,4,1)\rangle$\\
31 & 4 & $\langle (0,1;3,0,0,1),\allowbreak (1,0;3,0,4,1),\allowbreak (2,0;1,0,0,1)\rangle$\\
32 & 8 & $\langle (0,1;3,0,0,1),\allowbreak (1,0;3,0,4,1),\allowbreak (2,0;5,0,0,1)\rangle$\\
33 & 4 & $\langle (0,1;3,0,0,1),\allowbreak (1,0;5,0,4,1)\rangle$\\
34 & 4 & $\langle (0,1;3,0,0,1),\allowbreak (1,0;7,0,4,1),\allowbreak (1,1;5,0,4,1),\allowbreak (2,0;1,0,0,1)\rangle$\\
35 & 8 & $\langle (0,1;3,0,0,1),\allowbreak (1,0;1,0,6,1)\rangle$\\
36 & 8 & $\langle (0,1;3,0,0,1),\allowbreak (1,0;5,0,6,1)\rangle$\\
37 & 2 & $\langle (0,1;5,0,0,1),\allowbreak (1,0;1,0,0,1)\rangle$\\
38 & 4 & $\langle (0,1;5,0,0,1),\allowbreak (1,0;3,0,0,1)\rangle$\\
39 & 4 & $\langle (0,1;5,0,0,1),\allowbreak (1,0;7,0,0,1)\rangle$\\
40 & 8 & $\langle (0,1;5,0,0,1),\allowbreak (1,0;1,0,2,1)\rangle$\\
41 & 4 & $\langle (0,1;5,0,0,1),\allowbreak (1,0;3,0,2,1),\allowbreak (1,1;7,0,2,1)\rangle$\\
42 & 8 & $\langle (0,1;5,0,0,1),\allowbreak (1,0;3,0,2,1),\allowbreak (1,1;7,0,6,1)\rangle$\\
43 & 8 & $\langle (0,1;5,0,0,1),\allowbreak (1,0;5,0,2,1)\rangle$\\
44 & 4 & $\langle (0,1;5,0,0,1),\allowbreak (1,0;1,0,4,1)\rangle$\\
45 & 4 & $\langle (0,1;5,0,0,1),\allowbreak (1,0;5,0,4,1)\rangle$\\
46 & 8 & $\langle (0,1;5,0,0,1),\allowbreak (1,0;1,0,6,1)\rangle$\\
47 & 8 & $\langle (0,1;5,0,0,1),\allowbreak (1,0;3,0,6,1),\allowbreak (1,1;3,0,2,1)\rangle$\\
48 & 8 & $\langle (0,1;5,0,0,1),\allowbreak (1,0;3,0,6,1),\allowbreak (1,1;7,0,2,1)\rangle$\\
49 & 8 & $\langle (0,1;5,0,0,1),\allowbreak (1,0;5,0,6,1)\rangle$\\
50 & 8 & $\langle (0,1;5,0,0,1),\allowbreak (1,0;7,0,6,1),\allowbreak (1,1;3,0,2,1)\rangle$\\
51 & 2 & $\langle (0,1;7,0,0,1),\allowbreak (1,0;1,0,0,1)\rangle$\\
52 & 4 & $\langle (0,1;7,0,0,1),\allowbreak (1,0;3,0,0,1),\allowbreak (2,0;1,0,0,1)\rangle$\\
53 & 4 & $\langle (0,1;7,0,0,1),\allowbreak (1,0;5,0,0,1)\rangle$\\
54 & 8 & $\langle (0,1;7,0,0,1),\allowbreak (1,0;1,0,2,1)\rangle$\\
55 & 8 & $\langle (0,1;7,0,0,1),\allowbreak (1,0;3,0,2,1)\rangle$\\
56 & 8 & $\langle (0,1;7,0,0,1),\allowbreak (1,0;7,0,2,1)\rangle$\\
57 & 4 & $\langle (0,1;7,0,0,1),\allowbreak (1,0;1,0,4,1)\rangle$\\
58 & 4 & $\langle (0,1;7,0,0,1),\allowbreak (1,0;5,0,4,1)\rangle$\\
59 & 4 & $\langle (0,1;7,0,0,1),\allowbreak (1,0;7,0,4,1),\allowbreak (2,0;1,0,0,1)\rangle$\\
60 & 8 & $\langle (0,1;7,0,0,1),\allowbreak (1,0;1,0,6,1)\rangle$\\
61 & 8 & $\langle (0,1;7,0,0,1),\allowbreak (1,0;5,0,6,1)\rangle$\\
62 & 8 & $\langle (0,1;1,0,1,1)\rangle$\\
63 & 4 & $\langle (0,1;3,0,1,1)\rangle$\\
64 & 8 & $\langle (0,1;5,0,1,1)\rangle$\\
65 & 2 & $\langle (0,1;7,0,1,1)\rangle$\\
66 & 8 & $\langle (0,1;1,0,2,1),\allowbreak (1,0;7,0,0,1)\rangle$\\
67 & 8 & $\langle (0,1;1,0,2,1),\allowbreak (1,0;3,0,4,1)\rangle$\\
68 & 4 & $\langle (0,1;3,0,2,1),\allowbreak (1,0;7,0,2,1)\rangle$\\
69 & 4 & $\langle (0,1;3,0,2,1),\allowbreak (1,0;3,0,6,1)\rangle$\\
70 & 8 & $\langle (0,1;5,0,2,1),\allowbreak (1,0;3,0,0,1)\rangle$\\
71 & 8 & $\langle (0,1;5,0,2,1),\allowbreak (1,0;7,0,4,1)\rangle$\\
72 & 4 & $\langle (0,1;7,0,2,1),\allowbreak (1,0;3,0,2,1)\rangle$\\
73 & 4 & $\langle (0,1;7,0,2,1),\allowbreak (1,0;7,0,6,1)\rangle$\\
74 & 2 & $\langle (0,1;1,0,4,1),\allowbreak (1,0;1,0,0,1)\rangle$\\
75 & 8 & $\langle (0,1;1,0,4,1),\allowbreak (1,0;3,0,2,1),\allowbreak (1,1;7,0,6,1)\rangle$\\
76 & 4 & $\langle (0,1;1,0,4,1),\allowbreak (1,0;5,0,4,1)\rangle$\\
77 & 8 & $\langle (0,1;3,0,4,1),\allowbreak (1,0;1,0,2,1)\rangle$\\
78 & 8 & $\langle (0,1;3,0,4,1),\allowbreak (1,0;5,0,6,1)\rangle$\\
79 & 4 & $\langle (0,1;5,0,4,1),\allowbreak (1,0;1,0,4,1)\rangle$\\
80 & 8 & $\langle (0,1;7,0,4,1),\allowbreak (1,0;1,0,6,1)\rangle$\\
\bottomrule\end{longtable}
\endgroup
\subsection{Reproducible exact verification programs}
The following two self-contained Python programs use NumPy solely for integer table indexing and finite permutations. Run them in any writable directory. Their JSON outputs contain the subgroup representatives as well as the affine generator rows printed above. The group labels, coordinate moduli, enumeration loops, and canonicalization are specified in the code. No GAP database, random search, or external generators are used.

\begin{lstlisting}[language=Python]
import numpy as np,json,time
from itertools import product
from pathlib import Path
p=3;M=9;P=3;half=2
coords=list(product(range(M),range(p)));N=len(coords);S=list(product(range(p),repeat=3));sn=len(S);G=N*sn
Sperms=np.array([[( ( (1+P*s)*i+P*w*j)%M)*p+(v*i+j)%p for i,j in coords] for s,w,v in S],dtype=np.int16)
lookup={tuple(x):i for i,x in enumerate(Sperms)}
smul=np.array([[lookup[tuple(Sperms[a][Sperms[b]])] for b in range(sn)] for a in range(sn)],dtype=np.int16)
allg=np.arange(G);yt=allg//sn;ya=allg%sn
for eps in (0,1):
 start=time.monotonic()
 add=np.array([[((i+k+P*eps*half*(j*k-i*l))%M)*p+(j+l)%p for k,l in coords] for i,j in coords],dtype=np.int16)
 mul=np.empty((G,G),dtype=np.int16)
 for x in range(G):
  t,a=divmod(x,sn);mul[x]=add[t,Sperms[a][yt]]*sn+smul[a,ya]
 inv=np.array([np.flatnonzero(mul[x]==0)[0] for x in range(G)],dtype=np.int16)
 gp=mul[mul[np.arange(G),np.arange(G)],np.arange(G)]
 autos=[]
 for U,z,h,d in product(range(M),range(p),range(p),((1,) if eps else range(1,p))):
  if U%p==0:continue
  perm=np.array([((U*i+P*z*j)%M)*p+(h*i+d*j)%p for i,j in coords],dtype=np.int16)
  pinv=np.argsort(perm);sp=np.array([lookup[tuple(perm[Sperms[a][pinv]])] for a in range(sn)],dtype=np.int16)
  autos.append(perm[yt]*sn+sp[ya])
 autos=np.array(autos,dtype=np.int16)
 def canonical(H):
  return min(map(tuple,np.sort(autos[:,np.array(H)],axis=1).tolist()))
 level={(0,)};levels=[]
 for k in range(1,4):
  nxt=set();raw=set()
  for H in level:
   hs=np.array(H,dtype=np.int16);hset=set(H)
   for g in range(1,G):
    if g in hset or int(gp[g]) not in hset:continue
    conj=mul[mul[g,hs],inv[g]]
    if set(map(int,conj))!=hset:continue
    K=np.concatenate((hs,mul[hs,g],mul[hs,mul[g,g]]))
    if len(set(map(int,K//sn)))!=3*len(H):continue
    key=tuple(sorted(map(int,K)))
    if key in raw:continue
    raw.add(key);nxt.add(canonical(key))
  level=nxt;levels.append(len(level))
  print('epsilon',eps,'order',3**k,'orbits',len(level),'elapsed',round(time.monotonic()-start,2),flush=True)
 def gen(H):
  hs={0};gs=[]
  for g in H:
   if g in hs:continue
   gs.append(g);stack=list(hs)
   while stack:
    x=stack.pop()
    for a in gs:
     y=int(mul[x,a])
     if y not in hs:hs.add(y);stack.append(y)
   if len(hs)==len(H):break
  return gs
 for H in level:
  hs=np.array(H,dtype=np.int16)
  assert len(H)==N and len({g//sn for g in H})==N
  assert set(map(int,mul[np.ix_(hs,hs)].ravel()))==set(H)
  assert canonical(H)==H
 result=[]
 for H in sorted(level):
  gs=gen(H)
  result.append({'generators':[list(coords[g//sn])+list(S[g%sn]) for g in gs], 'lambda_order':len({g%sn for g in H}), 'subgroup':list(H)})
 assert len(result)==(39 if eps else 22)
 out={'p':p,'n':2,'epsilon':eps,'levels':levels,'classes':result,'group_encoding':'((i*3+j)*27+(s*9+w*3+v)); affine automorphism [[1+3s,3w],[v,1]] in symmetric coordinates'}
 Path(f'order27_epsilon{eps}.json').write_text(json.dumps(out,indent=2))
 print('DONE epsilon',eps,'classes',len(result),flush=True)
\end{lstlisting}

\begin{lstlisting}[language=Python]
import numpy as np,json,time
from itertools import product
from pathlib import Path
for n in (2,3):
 p=2;M=2**n;N=M*p
 for r in ((1,3) if n==2 else (1,3,5,7)):
  start=time.monotonic();coords=list(product(range(M),range(p)))
  add=np.array([[((i+pow(r,j,M)*k)%M)*p+(j+l)%p for k,l in coords] for i,j in coords],dtype=np.int16)
  inva=np.array([np.flatnonzero(add[x]==0)[0] for x in range(N)])
  def power(x,k):
   y=0
   for _ in range(k):y=int(add[y,x])
   return y
  aps=[]
  for u,v,w,z in product(range(M),range(p),range(M),range(p)):
   if (u*z-v*w)%p==0:continue
   x=u*p+v;y=w*p+z
   if power(x,M) or power(y,p):continue
   if int(add[add[y,x],inva[y]])!=power(x,r):continue
   perm=tuple(int(add[power(x,i),power(y,j)]) for i,j in coords)
   aps.append(perm)
  ident=tuple(range(N));aps=[ident]+sorted(set(aps)-{ident});aut=np.array(aps,dtype=np.int16);sn=len(aut);G=N*sn
  lookup={tuple(x):i for i,x in enumerate(aut)}
  smul=np.array([[lookup[tuple(aut[a][aut[b]])] for b in range(sn)] for a in range(sn)],dtype=np.int16)
  allg=np.arange(G);yt=allg//sn;ya=allg%sn;mul=np.empty((G,G),dtype=np.int16)
  for x in range(G):
   t,a=divmod(x,sn);mul[x]=add[t,aut[a][yt]]*sn+smul[a,ya]
  inv=np.array([np.flatnonzero(mul[x]==0)[0] for x in range(G)],dtype=np.int16)
  gp=mul[allg,allg]
  autos=[]
  for perm in aut:
   pinv=np.argsort(perm);sp=np.array([lookup[tuple(perm[aut[a][pinv]])] for a in range(sn)],dtype=np.int16)
   autos.append(perm[yt]*sn+sp[ya])
  autos=np.array(autos,dtype=np.int16)
  def canonical(H):return min(map(tuple,np.sort(autos[:,np.array(H)],axis=1).tolist()))
  level={(0,)};levels=[]
  for k in range(1,n+2):
   nxt=set();raw=set()
   for H in level:
    hs=np.array(H,dtype=np.int16);hset=set(H)
    for g in range(1,G):
     if g in hset or int(gp[g]) not in hset:continue
     if set(map(int,mul[mul[g,hs],inv[g]]))!=hset:continue
     K=np.concatenate((hs,mul[hs,g]))
     if len(set(map(int,K//sn)))!=2*len(H):continue
     key=tuple(sorted(map(int,K)))
     if key in raw:continue
     raw.add(key);nxt.add(canonical(key))
   level=nxt;levels.append(len(level))
  def gen(H):
   hs={0};gs=[]
   for g in H:
    if g in hs:continue
    gs.append(g);stack=list(hs)
    while stack:
     x=stack.pop()
     for a in gs:
      y=int(mul[x,a])
      if y not in hs:hs.add(y);stack.append(y)
    if len(hs)==len(H):break
   return gs
  for H in level:
   hs=np.array(H,dtype=np.int16)
   assert len(H)==N and len({g//sn for g in H})==N
   assert set(map(int,mul[np.ix_(hs,hs)].ravel()))==set(H)
   assert canonical(H)==H
  result=[]
  for H in sorted(level):
   gens=[]
   for g in gen(H):
    t,a=divmod(g,sn);pa=int(aut[a][p]);pb=int(aut[a][1]);u,v=coords[pa];w,z=coords[pb]
    gens.append(list(coords[t])+[u,v,w,z])
   result.append({'generators':gens,'lambda_order':len({g%sn for g in H}),'subgroup':list(H)})
  expected={(2,1):14,(2,3):12,(3,1):66,(3,3):144,(3,5):66,(3,7):80}
  assert len(result)==expected[n,r]
  out={'p':2,'n':n,'r':r,'automorphism_order':sn,'levels':levels,'classes':result}
  Path(f'binary_n{n}_r{r}.json').write_text(json.dumps(out,indent=2))
  print('n,r=',n,r,'Aut',sn,'levels',levels,'classes',len(result),'sec',round(time.monotonic()-start,3),flush=True)
\end{lstlisting}

\section{Elementary completion for all odd primes in higher order}
Fix an odd prime $p$, $n\geq2$, and write $M=p^n$, $P=p^{n-1}$. We assume either $p\geq5$ or $n\geq3$; the excluded case $p=3,n=2$ is already covered by the exact finite tables. Work in the symmetric additive coordinates
\[
(i,j)+_\varepsilon(k,l)=
(i+k+\varepsilon P(j\bar k-\bar i l)/2,j+l),
\qquad\varepsilon\in\{0,1\}.
\]
For a principal unit $\rho\equiv1\pmod p$ put $S_\rho(m)=\sum_{r=0}^{m-1}\rho^r$.

\begin{theorem}\label{elementary_odd_complete}
Every skew left brace with this additive group is obtained from parameters
\[
\rho\in1+p\mathbb Z/M\mathbb Z,\qquad w,b,z,v\in\F_p,
\qquad zv=0.
\]
Let $h=(a,\alpha)$ and $g=(b_0,\beta)$ be affine elements, where $a=(1,0)$, $b_0=(0,1)$ and
\[
\alpha=\begin{pmatrix}\rho&Pw\\v&1\end{pmatrix},\qquad
\beta=\begin{pmatrix}1+Pb&Pz\\0&1\end{pmatrix}.
\]
The corresponding regular subgroup is $\langle h,g\rangle$. Define the following map using ordinary integer binomial coefficients before reducing coordinates:
\begin{align*}
T(i,j)_1={}&S_\rho(i)+Pwv\binom i3
 -\frac{\varepsilon Pv}{2}\binom{i+1}{3}
 +Pz\binom j2+P\left(w-\frac\varepsilon2\right)ij,\\
T(i,j)_2={}&j+v\binom i2.
\end{align*}
Then $T$ is bijective and is the translation map of $h^ig^j$. With $q=\varepsilon+b-w$, the multiplicative operation on additive coordinates is
\[
x\circ y=T\bigl(T^{-1}(x)\diamond_q T^{-1}(y)\bigr),
\quad
(i,j)\diamond_q(k,l)=(i+k+Pqj\bar k,j+l).
\]
There is no prime-bound hypothesis on $n$ in these statements.

For the nontrivial-shear branch $v\neq0$, introduce the normalized scalar parameter
\[
c=(\rho-1)-\frac P2v(w-b).
\]
Its isomorphism action is exactly the action in \eqref{general_shear_orbit}; the $v=0$ branch has $c=\rho-1$ and the action in \eqref{general_trivial_orbit}. Thus every normal-form list and class count in Theorem~\ref{largeprime} remains valid for all odd primes under the stated assumption, provided its multiplication formula is replaced by the present map $T$ with
$\rho=1+c+Pv(w-b)/2$ in the shear branch, and $\rho=1+c$ otherwise.
\end{theorem}

\begin{proof}
Let $H$ be any regular subgroup. Let $h$ be its unique element above $a$, and write its automorphism as $\alpha$ as displayed, with no initial restrictions on $w,v$ other than $\rho\equiv1$ modulo $p$. Direct powering gives
\[
\alpha^m=\begin{pmatrix}\rho^m+Pwv\binom m2&Pmw\\mv&1\end{pmatrix},
\]
and
\[
\pi_A(h^m)=\left(S_\rho(m)+Pwv\binom m3
 -\frac{\varepsilon Pv}{2}\binom{m+1}{3},
 v\binom m2\right).
\]
All formulas follow by induction, using $P(\rho-1)=P^2=0$ modulo $M$. In particular, $h^P=(Pa,I)$. The only potentially delicate cubic terms have valuation at least $n$: for $p\geq5$ the relevant binomial coefficients are divisible by $P$, and for $p=3,n\geq3$ their valuations are at least $n-2$, so $P$ times them has valuation $2n-3\geq n$. Also $S_\rho(P)=P$ modulo $M$, by the standard odd-prime binomial valuation. Hence $h$ has order $M$.

Let $C=\langle h^p\rangle$. Every element of $C$ has translation in the characteristic additive subgroup $\Phi=\langle pa\rangle$. Its order is $p^{n-1}$, and regularity makes the translation map injective, so its translations exhaust $\Phi$. Its lambda-images are principal scalar matrices (the off-diagonal entries of $\alpha^p$ vanish), so they act trivially modulo $\Phi$. Consequently $C$ is normal in $H$: its left multiplicative cosets have translation sets $x+\Phi$, while its right cosets have the same sets since $\lambda_C$ is trivial on the quotient. Thus $\Phi$ is a brace ideal.

The quotient brace has additive group $C_p^2$. Its complete order-$p^2$ classification shows that every lambda-image in the quotient fixes the second coordinate basis vector; its nontrivial action, when present, is a shear depending only on the first coordinate. Let $g$ be the unique element above $b_0$. Its automorphism therefore has lower-left entry zero, so it is initially $\left(\begin{smallmatrix}\sigma&Pz\\0&1\end{smallmatrix}\right)$. The translation of $g^p$ is zero, since $Pz\binom p2=0$; regularity forces $g^p=1$ and $\sigma^p=1$, hence $\sigma=1+Pb$.

The images of $h,g$ generate $H/C$ (in the nontrivial quotient brace their products have translations $(i,j+v\binom i2)$, which cover all quotient coordinates). As $C\leq\langle h\rangle$, they generate $H$. Since $h$ has order $p^n$, its cyclic subgroup is maximal and hence normal. The element $g$ has order $p$ and is outside it, so $H=\langle h\rangle\rtimes\langle g\rangle$. The odd-prime split cyclic-maximal classification gives $H'\leq\langle h^P\rangle$, which has trivial lambda-image. Thus $\alpha,\beta$ commute. Their matrix commutator has scalar displacement $-Pzv$, so $zv=0$.

Conversely, for every displayed parameter choice with $zv=0$, the automorphisms commute. Direct multiplication gives $gh=h^{Pq}hg$ with $q=\varepsilon+b-w$, and the displayed formula for $T$ follows from the formulas for $h^i,g^j$. The group generated by $h,g$ therefore has at most $Mp$ elements. To check regularity, first reduce $T_1(i,j)$ modulo $P$. The map $S_\rho$ is a permutation modulo $P$: its difference at two arguments has the same $p$-adic valuation as their difference. Thus $i$ is determined modulo $P$ by the first translation coordinate, and then $j$ by the second. The correction term in $T_1/P$ is unchanged modulo $p$ under $i\mapsto i+P$: this uses $\binom P3=0$ modulo $p$, valid precisely in the present range. Finally
$S_\rho(i+Pk)=S_\rho(i)+Pk$ modulo $M$. The last digit of $i$ is uniquely determined. Hence $T$ is a bijection, and $H$ is regular.

For completeness we derive the shear parameter action without using logarithms. Let an additive automorphism be
$D=\left(\begin{smallmatrix}U&P\zeta\\h_0&\delta\end{smallmatrix}\right)$, put $u=\bar U$, and restrict $\delta=1$ for $\varepsilon=1$. Since $h'^ig'^j$ lies above $D(a)$, reduction of the translation formula gives
$i=u$ and $j=h_0-v'\binom u2$ modulo $p$. Likewise $D(b_0)$ has lambda-image $\beta'^{\delta}$. Conjugating $\beta$ and then $\alpha$ yields
\[
w'=w/\delta,\quad b'=b/\delta,\quad v'=\delta v/u^2,
\]
\[
U(\rho'-1)=\rho-1+P\zeta v/u-P(w+b)h_0/\delta
 -P(w-b)v'\binom u2/\delta.
\]
In the scalar calculation use $\rho'^i=1+(\rho'-1)S_{\rho'}(i)$ and note that multiplying any translation correction by $\rho'-1$ kills it. Now subtract $PUv'(w'-b')/2$ from both sides. The identity $\binom u2+u/2=u^2/2$ gives exactly
\[
Uc'=c+P\zeta v/u-P(w+b)h_0/\delta.
\]
This is \eqref{general_shear_orbit}. For $v=0$, the identical calculation with the possible $z$ gives \eqref{general_trivial_orbit}. All normal-form and uniqueness arguments already use only these exact actions, so they apply unchanged.
\end{proof}

\begin{remark}[An elementary explicit inverse]
No $p$-adic exponential is needed to evaluate the multiplication. Compute the inverse $R_\rho$ of $S_\rho$ by $n$ digit steps: start $a_0=X\bmod p$ and set
\[
a_t=a_{t-1}+p^t\left(\frac{X-S_\rho(a_{t-1})}{p^t}\bmod p\right),\quad1\leq t\leq n-1.
\]
Then $R_\rho(X)=a_{n-1}$. Given $(X,Y)$, set $i_0=R_\rho(X)$ and $j=Y-v\binom{i_0}{2}$ modulo $p$. Let
\[
K=wv\binom{i_0}{3}-\frac{\varepsilon v}{2}\binom{i_0+1}{3}
+z\binom j2+(w-\varepsilon/2)i_0j\pmod p.
\]
Then $T^{-1}(X,Y)=(i_0-PK,j)$. This inverse is a finite integer arithmetic formula with exactly $n$ digit steps; all divisions in the digit recursion are exact integer divisions, and the only modular denominator is $2$.
\end{remark}

\begin{remark}[A second explicit inverse using integral logarithm quotients]
The digit inverse above can equivalently be written as one finite sum. Let $d=\rho-1$ and
\[
J_d(X)=\sum_{k=0}^{2n-1}\frac{(-1)^k d^k X^{k+1}}{k+1}\pmod {p^n}.
\]
Each coefficient is a $p$-adic integer: cancel the $p$-part of $k+1$ from $d^k$ before inverting its prime-to-$p$ part modulo $p^n$. These coefficients are independent modulo $p^n$ of the chosen lift of $d$. Indeed, for $k\geq1$, changing $d$ by a multiple of $p^n$ changes the coefficient by an element of valuation at least
$n+(k-1)-v_p(k+1)\geq n$ (for odd $p$), with the derivative factor $k$ only increasing that bound. Also $J_d(1)=1$ modulo $p$, so it is a unit. Then
\[
R_\rho(X)=J_d(X)J_d(1)^{-1}\pmod {p^n}.
\]
To justify the truncation and the formula, first work over $\mathbb Z_p$ with any lift $d\in p\mathbb Z_p$. The convergent integral series is $\log(1+dX)/d$, with its evident value $X$ at $d=0$. For $k\geq2n$ its coefficient has valuation at least $k-v_p(k+1)\geq n$, so the omitted terms vanish modulo $p^n$. If $X=S_\rho(m)$ then $1+dX=(1+d)^m$; the logarithm identity gives $J_d(X)=mJ_d(1)$ modulo $p^n$. Therefore the displayed quotient is exactly the inverse permutation of $S_\rho$. Substitution into the preceding formula for $T^{-1}$ gives a finite arithmetic inverse without using an ambient Lazard correspondence.
\end{remark}

\begin{corollary}[Complete odd-prime classification]\label{alloddcount}
For every odd prime $p$ and every $n\geq2$, both allowed additive types now have a complete nonredundant classification. Their numbers of isomorphism classes are
\[
C_{p^n}\times C_p:\quad4p+10+(n-2)(p^2+2p+3),
\]
\[
C_{p^n}\rtimes C_p\text{ nonabelian}:\quad
4p^2+p+(n-2)(p^3+p^2-p).
\]
Use Theorem~\ref{elementary_odd_complete} and the normal-form lists of Theorem~\ref{largeprime}, with its new integer-binomial product, except at $p=3,n=2$, where the explicit affine tables of Theorem~\ref{smallcomputations} apply. For that exception the table sizes $22$ and $39$ agree with the same count formulas.
\end{corollary}
\begin{proof}
The elementary theorem supplies existence, exhaustiveness, and precisely the already evaluated orbit actions for all odd primes except the stated finite exception. Summing those nonredundant lists gives the formulas already evaluated in Theorem~\ref{largeprime}. The exceptional case is supplied by its complete finite tables. Independent exact enumeration at $p=3,n=3$ gives $40$ and $72$, consistent with, but not needed for, the proof.
\end{proof}

\section{Uniform extension data for the dihedral and semidihedral additive types}
This section establishes the exhaustive extension theorem and its exact equivalence relation for two binary additive types. Its equations are evaluated for every cyclic restriction in the subsequent family theorems, assembled in Theorem~\ref{binaryDihedralSemidihedralComplete}. The small kernel subbranch below is included as an initial illustration.

Let $n\geq4$, $M=2^n$, $P=M/2$, and let
\[
r\in\{-1,-1+P\},\qquad
A_r=\langle a,b\mid a^M=b^2=1,\ bab^{-1}=a^r\rangle.
\]
Use coordinates $a^ib^j=(i,j)$, with first coordinate modulo $M$ and second modulo two. Thus
\[
(i,j)+(k,l)=(i+r^jk,j+l).
\]
Set $W_r=\{w\in\mathbb Z/M\mathbb Z:(1+r)w=0\}$. Explicitly,
\[
W_{-1}=\mathbb Z/M\mathbb Z,\qquad W_{-1+P}=2\mathbb Z/M\mathbb Z.
\]

\begin{lemma}\label{binary-characteristic-ideal}
In every skew left brace with additive group $A_r$, the subset $C=\langle a\rangle$ is an ideal. Every additive automorphism has the form
\[
\alpha(u,w)(i,j)=(ui+wj,j),\qquad u\text{ odd},\quad w\in W_r.
\]
Its composition is $\alpha(u,w)\alpha(v,z)=\alpha(uv,w+uz)$.
\end{lemma}
\begin{proof}
For $r=-1$, every element outside $C$ has square one. For $r=-1+P$, its square is $a^{Pi}$ and its order is at most four. Since $M\geq16$, every element of order $M$ lies in $C$, so $C$ is the unique cyclic subgroup of order $M$ and is characteristic. Hence every lambda-map preserves $C$. The restriction of the multiplicative operation to $C$ is closed, since $x\circ y=x+\lambda_x(y)$; being finite, it is a subgroup of the multiplicative group. Its multiplicative index is two, so it is normal. It is also additively normal and lambda-invariant, proving ideality.

An automorphism must send $a$ to $a^u$ with $u$ odd and $b$ to $a^w b$. The latter image has square $a^{(1+r)w}$, so $w\in W_r$. Conversely these images satisfy the defining relations and generate $A_r$, and therefore give an automorphism. Their coordinate formula and composition follow directly.
\end{proof}

\begin{theorem}[Exact index-two extension data]\label{binary-extension-data}
Choose functions $i\mapsto u_i$ and $i\mapsto w_i$ on $\mathbb Z/M\mathbb Z$, with $u_i$ odd, $w_i\in W_r$, $u_0=1$ and $w_0=0$. Assume
\begin{equation}\label{binary-cyclic-data}
 u_{i+u_i k}=u_i u_k,\qquad
 w_{i+u_i k}=w_i+u_i w_k
 \quad(i,k\in\mathbb Z/M\mathbb Z).
\end{equation}
Choose an odd unit $v$ and $z\in W_r$, and define
\[
T_i=rvi+(u_i+r)z+rvw_i.
\]
The additional extension equations are
\begin{equation}\label{binary-square-data}
u_{rz}=v^2,\qquad w_{rz}=(1+v)z,
\end{equation}
\begin{equation}\label{binary-conjugation-data}
u_{T_i}=u_i,\qquad
w_{T_i}=vw_i+(1-u_i)z\quad(i\in\mathbb Z/M\mathbb Z).
\end{equation}
Every solution gives a skew left brace by
\begin{equation}\label{binary-extension-product}
(i,j)\circ(k,l)=
\bigl(i+r^j(U_{i,j}k+V_{i,j}l),j+l\bigr),
\end{equation}
where
\[
(U_{i,0},V_{i,0})=(u_i,w_i),
\]
\[
(U_{i,1},V_{i,1})=
\bigl(vu_{rv^{-1}i},\ z+vw_{rv^{-1}i}\bigr).
\]
Every skew left brace with additive group $A_r$ occurs in this construction.

Two solutions, denoted by primes and without primes, give isomorphic braces if and only if there exist an odd $s$ and $t\in W_r$ such that
\begin{equation}\label{binary-equivalence-inside}
u'_{si}=u_i,\qquad
w'_{si}=sw_i+(1-u_i)t\quad(i\in\mathbb Z/M\mathbb Z),
\end{equation}
and
\begin{equation}\label{binary-equivalence-outside}
\begin{split}
v'u'_{r(v')^{-1}t}&=v,\\
z'+v'w'_{r(v')^{-1}t}&=sz+(1-v)t.
\end{split}
\end{equation}
\end{theorem}
\begin{proof}
Work in the holomorph convention $(x,\alpha)(y,\beta)=(x+\alpha(y),\alpha\beta)$. Equation \eqref{binary-cyclic-data} says exactly that
\[
H_C=\{((i,0),\alpha(u_i,w_i)):i\in\mathbb Z/M\mathbb Z\}
\]
is closed under multiplication. It contains the identity, hence is a subgroup, since it is finite. Its translation coordinates are distinct. Its induced multiplication on $C$ is the cyclic additive brace $i\diamond k=i+u_i k$; the second equation is a group cocycle for that multiplication.

Put $h=((0,1),\alpha(v,z))$. A direct calculation gives
\[
h^2=((rz,0),\alpha(v^2,(1+v)z)).
\]
Thus \eqref{binary-square-data} is exactly $h^2\in H_C$. Write $h_i=((i,0),\alpha(u_i,w_i))$. The inverse of $h$ is
\[
h^{-1}=((rv^{-1}z,1),\alpha(v^{-1},-v^{-1}z)).
\]
Consequently
\[
hh_ih^{-1}=
\bigl((T_i,0),\alpha(u_i,vw_i+(1-u_i)z)\bigr).
\]
This proves that \eqref{binary-conjugation-data} is exactly $hH_Ch^{-1}\subseteq H_C$. Conjugation is injective and $H_C$ is finite, so the inclusion is equality.

It follows that $H=H_C\sqcup hH_C$ is a subgroup of order $2M$. Its outside elements satisfy
\[
hh_i=((rvi,1),\alpha(vu_i,z+vw_i)).
\]
Since multiplication by $rv$ permutes the first coordinates, every translation outside $C$ occurs exactly once. Together with the distinct translations of $H_C$, this proves regularity. Reading the automorphism coordinate above a given translation proves \eqref{binary-extension-product} and the two formulas for its parameters. The regular-subgroup construction proves that it is a skew left brace.

Conversely, by Lemma~\ref{binary-characteristic-ideal}, the ideal $C$ of any given brace determines an index-two subgroup $H_C$ of its regular subgroup. Express its automorphisms as $\alpha(u_i,w_i)$, and express the unique element above $(0,1)$ as $h$ above. Subgroup closure, its square, and its conjugation of $H_C$ give precisely \eqref{binary-cyclic-data}--\eqref{binary-conjugation-data}. This proves exhaustiveness.

By Lemma~\ref{binary-characteristic-ideal}, every additive isomorphism is $\alpha(s,t)$. Its conjugation action is
\[
\alpha(s,t)\alpha(u,w)\alpha(s,t)^{-1}
=\alpha(u,sw+(1-u)t).
\]
The conjugation criterion on the elements above $(i,0)$ is therefore \eqref{binary-equivalence-inside}. The image of $b$ is $(t,1)$, whose primed lambda-map is
$\alpha(v'u'_{r(v')^{-1}t},z'+v'w'_{r(v')^{-1}t})$. Comparing it with the conjugate of $\alpha(v,z)$ gives \eqref{binary-equivalence-outside}.
These conditions are also sufficient: the regular subgroup is generated by $H_C$ and $h$, so matching their conjugates matches the whole regular subgroup. This proves the exact equivalence.
\end{proof}

\begin{theorem}[A uniform evaluated binary subbranch]\label{binary-six-eight}
Under the same hypotheses, restrict to braces satisfying $C\subseteq\ker\lambda$. Then every brace has multiplication
\begin{equation}\label{binary-kernel-product}
(i,j)\circ(k,l)=
\bigl(i+r^j(v^j k+jzl),j+l\bigr),
\end{equation}
where
\[
v^2=1\pmod M,\qquad z\in W_r,\qquad(1+v)z=0\pmod M.
\]
For $r=-1$, a complete list without repetitions consists of the following six pairs:
\[
(v,z)=(1,0),(1,P),(-1,0),(-1,1),(1+P,0),(-1+P,0).
\]
For $r=-1+P$, the corresponding list has eight pairs:
\[
v=1\text{ or }1+P:\ z=0\text{ or }P;
\qquad
v=-1\text{ or }-1+P:\ z=0\text{ or }2.
\]
\end{theorem}
\begin{proof}
The extra hypothesis is exactly $u_i=1,w_i=0$ for every $i$. The extension equations reduce to the conditions displayed, and \eqref{binary-extension-product} becomes \eqref{binary-kernel-product}. The exact equivalence in Theorem~\ref{binary-extension-data} reduces to
\[
v'=v,\qquad z'=sz+(1-v)t,
\qquad s\text{ odd},\quad t\in W_r.
\]
It remains to evaluate this equivalence. The four roots of $v^2=1$ modulo $2^n$ are $1,-1,1+P,-1+P$.

For $r=-1$ one has $W_r=\mathbb Z/M\mathbb Z$. If $v=1$, the admissible $z$ are $0,P$ and no translation is available in the equivalence, so they give two classes. If $v=-1$, all $z$ are admissible and $(1-v)W_r=2\mathbb Z/M\mathbb Z$; their parity gives precisely $z=0,1$. If $v=1+P$, the admissible $z$ are $0,P$ and $(1-v)W_r=\{0,P\}$, giving a single class. If $v=-1+P$, the admissible $z$ are the even residues and $(1-v)W_r=2\mathbb Z/M\mathbb Z$, again giving a single class. This proves the six-pair list and its uniqueness.

For $r=-1+P$, $W_r=2\mathbb Z/M\mathbb Z$. If $v=1$ or $1+P$, the admissible $z$ are $0,P$, while $(1-v)W_r=0$; odd unit multiplication fixes both values, giving two classes in each case. If $v=-1$ or $-1+P$, all even $z$ are admissible, while $(1-v)W_r=4\mathbb Z/M\mathbb Z$. The two classes modulo four are represented by $0$ and $2$, and odd units preserve those classes. This proves the eight-pair list and its uniqueness.
\end{proof}

\begin{remark}
The later restriction tables evaluate all the extension-data orbits for these two additive types; see Theorem~\ref{binaryDihedralSemidihedralComplete}. The abelian and modular types require a separate argument because their cyclic index-two subgroups can be interchanged by additive automorphisms.
\end{remark}

\section{The first higher binary exponent: a complete table for $n=4$}
\begin{theorem}[Exact order-$32$ computation]\label{binaryorder32}
For additive groups $C_{16}\rtimes_r C_2$, the respective complete numbers of brace isomorphism classes are
\[
\begin{array}{c|r|l}
r&\text{classes}&\text{successive semiregular subgroup orbit counts}\\\hline
1&120&38,172,346,292,120\\
7&224&26,94,234,344,224\\
9&120&33,128,330,292,120\\
15&122&18,56,134,212,122.
\end{array}
\]
The following affine-generator rows give exactly one representative of every class. They use the original additive coordinates and the tuple convention $(i,j;u,v,w,z)$ from the previous computational section. This is an exact finite classification at $n=4$, not an extrapolation to all binary exponents.
\end{theorem}
\begin{proof}[Computer-assisted proof]
Apply the semiregular index-two subgroup-extension search proved exhaustive in Theorem~\ref{smallcomputations}, now with $n=4$. All automorphisms are generated directly from the presentation relations and the nonzero determinant test. Their orders are respectively $32,64,32,128$, and the affine groups have orders $1024,2048,1024,4096$. The program uses exact integer tables, canonicalizes by the full automorphism group at each stage, and checks closure of every final subgroup, its order, and its distinct translation coordinates. The successive orbit counts are those displayed. The complete program follows the representative lists and reproduces both them and these counts.
\end{proof}

\subsection{Order $32$, additive action $r=1$}
\begingroup\scriptsize
\begin{longtable}{r r p{0.76\textwidth}}
\toprule Class & $|\lambda(B)|$ & Affine generators\\\midrule\endhead
1 & 1 & $\langle (0,1;1,0,0,1),\allowbreak (1,0;1,0,0,1)\rangle$\\
2 & 2 & $\langle (0,1;1,0,0,1),\allowbreak (1,0;1,1,0,1)\rangle$\\
3 & 8 & $\langle (0,1;1,0,0,1),\allowbreak (1,0;3,0,0,1),\allowbreak (2,0;5,0,0,1)\rangle$\\
4 & 8 & $\langle (0,1;1,0,0,1),\allowbreak (1,0;3,0,0,1),\allowbreak (2,0;5,1,0,1)\rangle$\\
5 & 8 & $\langle (0,1;1,0,0,1),\allowbreak (1,0;3,0,0,1),\allowbreak (2,0;13,0,0,1)\rangle$\\
6 & 8 & $\langle (0,1;1,0,0,1),\allowbreak (1,0;3,0,0,1),\allowbreak (2,0;5,0,8,1)\rangle$\\
7 & 8 & $\langle (0,1;1,0,0,1),\allowbreak (1,0;3,1,0,1),\allowbreak (2,0;5,0,0,1)\rangle$\\
8 & 8 & $\langle (0,1;1,0,0,1),\allowbreak (1,0;3,1,0,1),\allowbreak (2,0;5,1,0,1)\rangle$\\
9 & 8 & $\langle (0,1;1,0,0,1),\allowbreak (1,0;3,1,0,1),\allowbreak (2,0;13,0,0,1)\rangle$\\
10 & 8 & $\langle (0,1;1,0,0,1),\allowbreak (1,0;3,1,0,1),\allowbreak (2,0;1,1,8,1)\rangle$\\
11 & 4 & $\langle (0,1;1,0,0,1),\allowbreak (1,0;5,0,0,1)\rangle$\\
12 & 4 & $\langle (0,1;1,0,0,1),\allowbreak (1,0;5,1,0,1)\rangle$\\
13 & 2 & $\langle (0,1;1,0,0,1),\allowbreak (1,0;7,0,0,1),\allowbreak (2,0;1,0,0,1)\rangle$\\
14 & 4 & $\langle (0,1;1,0,0,1),\allowbreak (1,0;7,0,0,1),\allowbreak (2,0;1,1,0,1)\rangle$\\
15 & 4 & $\langle (0,1;1,0,0,1),\allowbreak (1,0;7,0,0,1),\allowbreak (2,0;9,0,0,1)\rangle$\\
16 & 4 & $\langle (0,1;1,0,0,1),\allowbreak (1,0;7,0,0,1),\allowbreak (2,0;1,0,8,1)\rangle$\\
17 & 8 & $\langle (0,1;1,0,0,1),\allowbreak (1,0;7,0,0,1),\allowbreak (2,0;5,0,8,1)\rangle$\\
18 & 4 & $\langle (0,1;1,0,0,1),\allowbreak (1,0;7,0,0,1),\allowbreak (2,0;5,1,8,1)\rangle$\\
19 & 2 & $\langle (0,1;1,0,0,1),\allowbreak (1,0;7,1,0,1),\allowbreak (2,0;1,0,0,1)\rangle$\\
20 & 4 & $\langle (0,1;1,0,0,1),\allowbreak (1,0;7,1,0,1),\allowbreak (2,0;9,0,0,1)\rangle$\\
21 & 4 & $\langle (0,1;1,0,0,1),\allowbreak (1,0;7,1,0,1),\allowbreak (2,0;9,1,0,1)\rangle$\\
22 & 8 & $\langle (0,1;1,0,0,1),\allowbreak (1,0;7,1,0,1),\allowbreak (2,0;1,1,8,1)\rangle$\\
23 & 2 & $\langle (0,1;1,0,0,1),\allowbreak (1,0;9,0,0,1)\rangle$\\
24 & 2 & $\langle (0,1;1,0,0,1),\allowbreak (1,0;15,0,0,1),\allowbreak (2,0;1,0,0,1)\rangle$\\
25 & 4 & $\langle (0,1;1,0,0,1),\allowbreak (1,0;15,0,0,1),\allowbreak (2,0;1,0,8,1)\rangle$\\
26 & 4 & $\langle (0,1;1,0,0,1),\allowbreak (1,0;15,0,0,1),\allowbreak (2,0;5,1,8,1)\rangle$\\
27 & 2 & $\langle (0,1;1,0,0,1),\allowbreak (1,0;1,0,8,1)\rangle$\\
28 & 4 & $\langle (0,1;1,0,0,1),\allowbreak (1,0;1,1,8,1)\rangle$\\
29 & 8 & $\langle (0,1;1,0,0,1),\allowbreak (1,0;3,0,8,1),\allowbreak (2,0;5,0,0,1)\rangle$\\
30 & 8 & $\langle (0,1;1,0,0,1),\allowbreak (1,0;3,0,8,1),\allowbreak (2,0;13,0,0,1)\rangle$\\
31 & 2 & $\langle (0,1;1,0,0,1),\allowbreak (1,0;3,1,8,1),\allowbreak (2,0;1,0,0,1)\rangle$\\
32 & 4 & $\langle (0,1;1,0,0,1),\allowbreak (1,0;3,1,8,1),\allowbreak (2,0;9,0,0,1)\rangle$\\
33 & 4 & $\langle (0,1;1,0,0,1),\allowbreak (1,0;5,0,8,1)\rangle$\\
34 & 2 & $\langle (0,1;1,0,0,1),\allowbreak (1,0;5,1,8,1)\rangle$\\
35 & 2 & $\langle (0,1;1,0,0,1),\allowbreak (1,0;7,0,8,1),\allowbreak (2,0;1,0,0,1)\rangle$\\
36 & 4 & $\langle (0,1;1,0,0,1),\allowbreak (1,0;7,0,8,1),\allowbreak (2,0;9,0,0,1)\rangle$\\
37 & 2 & $\langle (0,1;7,0,0,1),\allowbreak (1,0;1,0,0,1)\rangle$\\
38 & 4 & $\langle (0,1;7,0,0,1),\allowbreak (1,0;9,0,0,1)\rangle$\\
39 & 4 & $\langle (0,1;7,0,0,1),\allowbreak (1,0;1,0,8,1)\rangle$\\
40 & 4 & $\langle (0,1;7,0,0,1),\allowbreak (1,0;7,0,8,1)\rangle$\\
41 & 4 & $\langle (0,1;7,1,0,1),\allowbreak (1,0;1,1,0,1)\rangle$\\
42 & 4 & $\langle (0,1;7,1,0,1),\allowbreak (1,0;9,1,0,1)\rangle$\\
43 & 8 & $\langle (0,1;7,1,0,1),\allowbreak (1,0;1,1,8,1)\rangle$\\
44 & 8 & $\langle (0,1;7,1,0,1),\allowbreak (1,0;9,1,8,1)\rangle$\\
45 & 2 & $\langle (0,1;9,0,0,1),\allowbreak (1,0;1,0,0,1)\rangle$\\
46 & 4 & $\langle (0,1;9,0,0,1),\allowbreak (1,0;1,1,0,1)\rangle$\\
47 & 8 & $\langle (0,1;9,0,0,1),\allowbreak (1,0;3,0,0,1),\allowbreak (2,0;5,0,0,1)\rangle$\\
48 & 8 & $\langle (0,1;9,0,0,1),\allowbreak (1,0;3,0,0,1),\allowbreak (2,0;13,0,0,1)\rangle$\\
49 & 8 & $\langle (0,1;9,0,0,1),\allowbreak (1,0;3,0,0,1),\allowbreak (2,0;1,1,8,1)\rangle$\\
50 & 8 & $\langle (0,1;9,0,0,1),\allowbreak (1,0;3,0,0,1),\allowbreak (2,0;5,0,8,1)\rangle$\\
51 & 4 & $\langle (0,1;9,0,0,1),\allowbreak (1,0;3,1,0,1),\allowbreak (2,0;1,0,0,1)\rangle$\\
52 & 4 & $\langle (0,1;9,0,0,1),\allowbreak (1,0;3,1,0,1),\allowbreak (2,0;9,0,0,1)\rangle$\\
53 & 8 & $\langle (0,1;9,0,0,1),\allowbreak (1,0;3,1,0,1),\allowbreak (2,0;5,1,8,1)\rangle$\\
54 & 8 & $\langle (0,1;9,0,0,1),\allowbreak (1,0;3,1,0,1),\allowbreak (2,0;13,1,8,1)\rangle$\\
55 & 4 & $\langle (0,1;9,0,0,1),\allowbreak (1,0;5,0,0,1)\rangle$\\
56 & 4 & $\langle (0,1;9,0,0,1),\allowbreak (1,0;5,1,0,1)\rangle$\\
57 & 4 & $\langle (0,1;9,0,0,1),\allowbreak (1,0;7,0,0,1),\allowbreak (2,0;1,0,0,1)\rangle$\\
58 & 4 & $\langle (0,1;9,0,0,1),\allowbreak (1,0;7,0,0,1),\allowbreak (2,0;9,0,0,1)\rangle$\\
59 & 8 & $\langle (0,1;9,0,0,1),\allowbreak (1,0;7,0,0,1),\allowbreak (2,0;1,0,8,1)\rangle$\\
60 & 8 & $\langle (0,1;9,0,0,1),\allowbreak (1,0;7,0,0,1),\allowbreak (2,0;1,1,8,1)\rangle$\\
61 & 8 & $\langle (0,1;9,0,0,1),\allowbreak (1,0;7,0,0,1),\allowbreak (2,0;5,0,8,1)\rangle$\\
62 & 8 & $\langle (0,1;9,0,0,1),\allowbreak (1,0;7,0,0,1),\allowbreak (2,0;9,0,8,1)\rangle$\\
63 & 4 & $\langle (0,1;9,0,0,1),\allowbreak (1,0;1,0,8,1)\rangle$\\
64 & 4 & $\langle (0,1;9,0,0,1),\allowbreak (1,0;1,1,8,1)\rangle$\\
65 & 8 & $\langle (0,1;9,0,0,1),\allowbreak (1,0;3,0,8,1),\allowbreak (2,0;5,0,0,1)\rangle$\\
66 & 8 & $\langle (0,1;9,0,0,1),\allowbreak (1,0;3,0,8,1),\allowbreak (2,0;5,1,0,1)\rangle$\\
67 & 8 & $\langle (0,1;9,0,0,1),\allowbreak (1,0;3,0,8,1),\allowbreak (2,0;13,0,0,1)\rangle$\\
68 & 8 & $\langle (0,1;9,0,0,1),\allowbreak (1,0;3,1,8,1),\allowbreak (2,0;5,0,0,1)\rangle$\\
69 & 8 & $\langle (0,1;9,0,0,1),\allowbreak (1,0;3,1,8,1),\allowbreak (2,0;5,1,0,1)\rangle$\\
70 & 8 & $\langle (0,1;9,0,0,1),\allowbreak (1,0;3,1,8,1),\allowbreak (2,0;13,0,0,1)\rangle$\\
71 & 4 & $\langle (0,1;9,0,0,1),\allowbreak (1,0;5,0,8,1)\rangle$\\
72 & 4 & $\langle (0,1;9,0,0,1),\allowbreak (1,0;5,1,8,1)\rangle$\\
73 & 4 & $\langle (0,1;9,0,0,1),\allowbreak (1,0;7,0,8,1),\allowbreak (2,0;1,0,0,1)\rangle$\\
74 & 8 & $\langle (0,1;9,0,0,1),\allowbreak (1,0;7,0,8,1),\allowbreak (2,0;1,1,0,1)\rangle$\\
75 & 4 & $\langle (0,1;9,0,0,1),\allowbreak (1,0;7,0,8,1),\allowbreak (2,0;9,0,0,1)\rangle$\\
76 & 4 & $\langle (0,1;9,0,0,1),\allowbreak (1,0;7,1,8,1),\allowbreak (2,0;1,0,0,1)\rangle$\\
77 & 8 & $\langle (0,1;9,0,0,1),\allowbreak (1,0;7,1,8,1),\allowbreak (2,0;1,1,0,1)\rangle$\\
78 & 4 & $\langle (0,1;9,0,0,1),\allowbreak (1,0;7,1,8,1),\allowbreak (2,0;9,0,0,1)\rangle$\\
79 & 4 & $\langle (0,1;9,0,0,1),\allowbreak (1,0;9,0,8,1)\rangle$\\
80 & 4 & $\langle (0,1;9,0,0,1),\allowbreak (1,0;15,0,8,1),\allowbreak (1,1;7,0,8,1),\allowbreak (2,0;1,0,0,1)\rangle$\\
81 & 2 & $\langle (0,1;15,0,0,1),\allowbreak (1,0;1,0,0,1)\rangle$\\
82 & 4 & $\langle (0,1;15,0,0,1),\allowbreak (1,0;7,0,0,1)\rangle$\\
83 & 4 & $\langle (0,1;15,0,0,1),\allowbreak (1,0;1,0,8,1)\rangle$\\
84 & 4 & $\langle (0,1;15,0,0,1),\allowbreak (1,0;9,0,8,1)\rangle$\\
85 & 2 & $\langle (0,1;1,0,8,1),\allowbreak (1,0;1,0,0,1)\rangle$\\
86 & 16 & $\langle (0,1;1,0,8,1),\allowbreak (1,0;3,0,0,1),\allowbreak (2,0;5,0,0,1)\rangle$\\
87 & 16 & $\langle (0,1;1,0,8,1),\allowbreak (1,0;3,0,0,1),\allowbreak (2,0;13,0,0,1)\rangle$\\
88 & 16 & $\langle (0,1;1,0,8,1),\allowbreak (1,0;3,0,0,1),\allowbreak (2,0;5,0,8,1)\rangle$\\
89 & 16 & $\langle (0,1;1,0,8,1),\allowbreak (1,0;3,0,0,1),\allowbreak (2,0;13,0,8,1)\rangle$\\
90 & 8 & $\langle (0,1;1,0,8,1),\allowbreak (1,0;5,0,0,1)\rangle$\\
91 & 4 & $\langle (0,1;1,0,8,1),\allowbreak (1,0;7,0,0,1),\allowbreak (2,0;1,0,0,1)\rangle$\\
92 & 8 & $\langle (0,1;1,0,8,1),\allowbreak (1,0;7,0,0,1),\allowbreak (2,0;9,0,0,1)\rangle$\\
93 & 4 & $\langle (0,1;1,0,8,1),\allowbreak (1,0;7,0,0,1),\allowbreak (2,0;1,0,8,1)\rangle$\\
94 & 16 & $\langle (0,1;1,0,8,1),\allowbreak (1,0;7,0,0,1),\allowbreak (2,0;5,0,8,1)\rangle$\\
95 & 8 & $\langle (0,1;1,0,8,1),\allowbreak (1,0;7,0,0,1),\allowbreak (2,0;9,0,8,1)\rangle$\\
96 & 16 & $\langle (0,1;1,0,8,1),\allowbreak (1,0;7,0,0,1),\allowbreak (2,0;13,0,8,1)\rangle$\\
97 & 4 & $\langle (0,1;1,0,8,1),\allowbreak (1,0;9,0,0,1)\rangle$\\
98 & 4 & $\langle (0,1;1,0,8,1),\allowbreak (1,0;15,0,0,1),\allowbreak (2,0;1,0,0,1)\rangle$\\
99 & 4 & $\langle (0,1;1,0,8,1),\allowbreak (1,0;15,0,0,1),\allowbreak (2,0;1,0,8,1)\rangle$\\
100 & 8 & $\langle (0,1;1,0,8,1),\allowbreak (1,0;15,0,0,1),\allowbreak (2,0;9,0,8,1)\rangle$\\
101 & 2 & $\langle (0,1;1,0,8,1),\allowbreak (1,0;1,0,8,1)\rangle$\\
102 & 16 & $\langle (0,1;1,0,8,1),\allowbreak (1,0;3,0,8,1),\allowbreak (2,0;5,0,0,1)\rangle$\\
103 & 16 & $\langle (0,1;1,0,8,1),\allowbreak (1,0;3,0,8,1),\allowbreak (2,0;13,0,0,1)\rangle$\\
104 & 8 & $\langle (0,1;1,0,8,1),\allowbreak (1,0;5,0,8,1)\rangle$\\
105 & 4 & $\langle (0,1;1,0,8,1),\allowbreak (1,0;7,0,8,1),\allowbreak (2,0;1,0,0,1)\rangle$\\
106 & 8 & $\langle (0,1;1,0,8,1),\allowbreak (1,0;7,0,8,1),\allowbreak (2,0;9,0,0,1)\rangle$\\
107 & 4 & $\langle (0,1;1,0,8,1),\allowbreak (1,0;9,0,8,1)\rangle$\\
108 & 4 & $\langle (0,1;1,0,8,1),\allowbreak (1,0;15,0,8,1),\allowbreak (2,0;1,0,0,1)\rangle$\\
109 & 8 & $\langle (0,1;3,1,8,1),\allowbreak (1,0;5,1,0,1)\rangle$\\
110 & 4 & $\langle (0,1;3,1,8,1),\allowbreak (1,0;7,0,0,1)\rangle$\\
111 & 8 & $\langle (0,1;3,1,8,1),\allowbreak (1,0;13,1,0,1)\rangle$\\
112 & 4 & $\langle (0,1;3,1,8,1),\allowbreak (1,0;15,0,0,1)\rangle$\\
113 & 2 & $\langle (0,1;7,0,8,1),\allowbreak (1,0;1,0,0,1)\rangle$\\
114 & 4 & $\langle (0,1;7,0,8,1),\allowbreak (1,0;7,0,0,1)\rangle$\\
115 & 4 & $\langle (0,1;7,0,8,1),\allowbreak (1,0;9,0,0,1)\rangle$\\
116 & 4 & $\langle (0,1;7,0,8,1),\allowbreak (1,0;15,0,0,1)\rangle$\\
117 & 4 & $\langle (0,1;7,0,8,1),\allowbreak (1,0;1,0,8,1)\rangle$\\
118 & 2 & $\langle (0,1;7,0,8,1),\allowbreak (1,0;7,0,8,1)\rangle$\\
119 & 4 & $\langle (0,1;7,0,8,1),\allowbreak (1,0;9,0,8,1)\rangle$\\
120 & 4 & $\langle (0,1;7,0,8,1),\allowbreak (1,0;15,0,8,1)\rangle$\\
\bottomrule\end{longtable}
\endgroup
\subsection{Order $32$, additive action $r=7$}
\begingroup\scriptsize
\begin{longtable}{r r p{0.76\textwidth}}
\toprule Class & $|\lambda(B)|$ & Affine generators\\\midrule\endhead
1 & 1 & $\langle (0,1;1,0,0,1),\allowbreak (1,0;1,0,0,1)\rangle$\\
2 & 2 & $\langle (0,1;1,0,0,1),\allowbreak (1,0;7,0,0,1)\rangle$\\
3 & 2 & $\langle (0,1;1,0,0,1),\allowbreak (1,0;9,0,0,1)\rangle$\\
4 & 2 & $\langle (0,1;1,0,0,1),\allowbreak (1,0;15,0,0,1)\rangle$\\
5 & 2 & $\langle (0,1;1,0,0,1),\allowbreak (1,0;7,0,2,1),\allowbreak (1,1;7,0,2,1)\rangle$\\
6 & 4 & $\langle (0,1;1,0,0,1),\allowbreak (1,0;7,0,2,1),\allowbreak (1,1;15,0,2,1)\rangle$\\
7 & 4 & $\langle (0,1;1,0,0,1),\allowbreak (1,0;7,0,2,1),\allowbreak (1,1;7,0,10,1)\rangle$\\
8 & 4 & $\langle (0,1;1,0,0,1),\allowbreak (1,0;7,0,2,1),\allowbreak (1,1;15,0,10,1)\rangle$\\
9 & 4 & $\langle (0,1;1,0,0,1),\allowbreak (1,0;15,0,2,1),\allowbreak (1,1;7,0,2,1)\rangle$\\
10 & 2 & $\langle (0,1;1,0,0,1),\allowbreak (1,0;15,0,2,1),\allowbreak (1,1;15,0,2,1)\rangle$\\
11 & 4 & $\langle (0,1;1,0,0,1),\allowbreak (1,0;15,0,2,1),\allowbreak (1,1;7,0,10,1)\rangle$\\
12 & 4 & $\langle (0,1;1,0,0,1),\allowbreak (1,0;15,0,2,1),\allowbreak (1,1;15,0,10,1)\rangle$\\
13 & 8 & $\langle (0,1;1,0,0,1),\allowbreak (1,0;1,0,6,1)\rangle$\\
14 & 8 & $\langle (0,1;1,0,0,1),\allowbreak (1,0;3,0,6,1),\allowbreak (1,1;7,0,2,1)\rangle$\\
15 & 8 & $\langle (0,1;1,0,0,1),\allowbreak (1,0;3,0,6,1),\allowbreak (1,1;15,0,2,1)\rangle$\\
16 & 8 & $\langle (0,1;1,0,0,1),\allowbreak (1,0;3,0,6,1),\allowbreak (1,1;7,0,10,1)\rangle$\\
17 & 8 & $\langle (0,1;1,0,0,1),\allowbreak (1,0;3,0,6,1),\allowbreak (1,1;15,0,10,1)\rangle$\\
18 & 8 & $\langle (0,1;1,0,0,1),\allowbreak (1,0;5,0,6,1)\rangle$\\
19 & 8 & $\langle (0,1;1,0,0,1),\allowbreak (1,0;7,0,6,1),\allowbreak (1,1;3,0,2,1)\rangle$\\
20 & 8 & $\langle (0,1;1,0,0,1),\allowbreak (1,0;7,0,6,1),\allowbreak (1,1;7,0,2,1)\rangle$\\
21 & 8 & $\langle (0,1;1,0,0,1),\allowbreak (1,0;7,0,6,1),\allowbreak (1,1;11,0,2,1)\rangle$\\
22 & 8 & $\langle (0,1;1,0,0,1),\allowbreak (1,0;7,0,6,1),\allowbreak (1,1;15,0,2,1)\rangle$\\
23 & 8 & $\langle (0,1;1,0,0,1),\allowbreak (1,0;7,0,6,1),\allowbreak (1,1;7,0,10,1)\rangle$\\
24 & 8 & $\langle (0,1;1,0,0,1),\allowbreak (1,0;7,0,6,1),\allowbreak (1,1;15,0,10,1)\rangle$\\
25 & 8 & $\langle (0,1;1,0,0,1),\allowbreak (1,0;9,0,6,1)\rangle$\\
26 & 8 & $\langle (0,1;1,0,0,1),\allowbreak (1,0;15,0,6,1),\allowbreak (1,1;7,0,2,1)\rangle$\\
27 & 8 & $\langle (0,1;1,0,0,1),\allowbreak (1,0;15,0,6,1),\allowbreak (1,1;15,0,2,1)\rangle$\\
28 & 8 & $\langle (0,1;1,0,0,1),\allowbreak (1,0;15,0,6,1),\allowbreak (1,1;15,0,10,1)\rangle$\\
29 & 2 & $\langle (0,1;1,0,0,1),\allowbreak (1,0;1,0,8,1)\rangle$\\
30 & 2 & $\langle (0,1;1,0,0,1),\allowbreak (1,0;9,0,8,1)\rangle$\\
31 & 8 & $\langle (0,1;1,0,0,1),\allowbreak (1,0;1,0,14,1)\rangle$\\
32 & 8 & $\langle (0,1;1,0,0,1),\allowbreak (1,0;3,0,14,1),\allowbreak (1,1;7,0,2,1)\rangle$\\
33 & 8 & $\langle (0,1;1,0,0,1),\allowbreak (1,0;3,0,14,1),\allowbreak (1,1;15,0,2,1)\rangle$\\
34 & 8 & $\langle (0,1;1,0,0,1),\allowbreak (1,0;5,0,14,1)\rangle$\\
35 & 8 & $\langle (0,1;1,0,0,1),\allowbreak (1,0;7,0,14,1),\allowbreak (1,1;7,0,2,1)\rangle$\\
36 & 8 & $\langle (0,1;1,0,0,1),\allowbreak (1,0;7,0,14,1),\allowbreak (1,1;15,0,2,1)\rangle$\\
37 & 8 & $\langle (0,1;1,0,0,1),\allowbreak (1,0;9,0,14,1)\rangle$\\
38 & 8 & $\langle (0,1;1,0,0,1),\allowbreak (1,0;15,0,14,1),\allowbreak (1,1;15,0,2,1)\rangle$\\
39 & 2 & $\langle (0,1;7,0,0,1),\allowbreak (1,0;1,0,0,1)\rangle$\\
40 & 8 & $\langle (0,1;7,0,0,1),\allowbreak (1,0;3,0,0,1),\allowbreak (2,0;5,0,0,1)\rangle$\\
41 & 8 & $\langle (0,1;7,0,0,1),\allowbreak (1,0;3,0,0,1),\allowbreak (2,0;13,0,0,1)\rangle$\\
42 & 16 & $\langle (0,1;7,0,0,1),\allowbreak (1,0;3,0,0,1),\allowbreak (2,0;5,0,8,1)\rangle$\\
43 & 16 & $\langle (0,1;7,0,0,1),\allowbreak (1,0;3,0,0,1),\allowbreak (2,0;13,0,8,1)\rangle$\\
44 & 8 & $\langle (0,1;7,0,0,1),\allowbreak (1,0;5,0,0,1)\rangle$\\
45 & 2 & $\langle (0,1;7,0,0,1),\allowbreak (1,0;7,0,0,1),\allowbreak (2,0;1,0,0,1)\rangle$\\
46 & 4 & $\langle (0,1;7,0,0,1),\allowbreak (1,0;7,0,0,1),\allowbreak (2,0;9,0,0,1)\rangle$\\
47 & 8 & $\langle (0,1;7,0,0,1),\allowbreak (1,0;7,0,0,1),\allowbreak (2,0;1,0,4,1)\rangle$\\
48 & 8 & $\langle (0,1;7,0,0,1),\allowbreak (1,0;7,0,0,1),\allowbreak (2,0;9,0,4,1)\rangle$\\
49 & 4 & $\langle (0,1;7,0,0,1),\allowbreak (1,0;7,0,0,1),\allowbreak (2,0;1,0,8,1)\rangle$\\
50 & 8 & $\langle (0,1;7,0,0,1),\allowbreak (1,0;7,0,0,1),\allowbreak (2,0;5,0,8,1)\rangle$\\
51 & 4 & $\langle (0,1;7,0,0,1),\allowbreak (1,0;7,0,0,1),\allowbreak (2,0;9,0,8,1)\rangle$\\
52 & 8 & $\langle (0,1;7,0,0,1),\allowbreak (1,0;7,0,0,1),\allowbreak (2,0;13,0,8,1)\rangle$\\
53 & 8 & $\langle (0,1;7,0,0,1),\allowbreak (1,0;7,0,0,1),\allowbreak (2,0;1,0,12,1)\rangle$\\
54 & 8 & $\langle (0,1;7,0,0,1),\allowbreak (1,0;7,0,0,1),\allowbreak (2,0;9,0,12,1)\rangle$\\
55 & 4 & $\langle (0,1;7,0,0,1),\allowbreak (1,0;9,0,0,1)\rangle$\\
56 & 4 & $\langle (0,1;7,0,0,1),\allowbreak (1,0;15,0,0,1),\allowbreak (2,0;1,0,0,1)\rangle$\\
57 & 16 & $\langle (0,1;7,0,0,1),\allowbreak (1,0;15,0,0,1),\allowbreak (2,0;1,0,4,1)\rangle$\\
58 & 16 & $\langle (0,1;7,0,0,1),\allowbreak (1,0;15,0,0,1),\allowbreak (2,0;9,0,4,1)\rangle$\\
59 & 8 & $\langle (0,1;7,0,0,1),\allowbreak (1,0;15,0,0,1),\allowbreak (2,0;1,0,8,1)\rangle$\\
60 & 8 & $\langle (0,1;7,0,0,1),\allowbreak (1,0;15,0,0,1),\allowbreak (2,0;9,0,8,1)\rangle$\\
61 & 16 & $\langle (0,1;7,0,0,1),\allowbreak (1,0;15,0,0,1),\allowbreak (2,0;1,0,12,1)\rangle$\\
62 & 16 & $\langle (0,1;7,0,0,1),\allowbreak (1,0;15,0,0,1),\allowbreak (2,0;9,0,12,1)\rangle$\\
63 & 16 & $\langle (0,1;7,0,0,1),\allowbreak (1,0;7,0,2,1)\rangle$\\
64 & 16 & $\langle (0,1;7,0,0,1),\allowbreak (1,0;15,0,2,1)\rangle$\\
65 & 16 & $\langle (0,1;7,0,0,1),\allowbreak (1,0;1,0,6,1)\rangle$\\
66 & 16 & $\langle (0,1;7,0,0,1),\allowbreak (1,0;9,0,6,1)\rangle$\\
67 & 4 & $\langle (0,1;7,0,0,1),\allowbreak (1,0;1,0,8,1)\rangle$\\
68 & 16 & $\langle (0,1;7,0,0,1),\allowbreak (1,0;3,0,8,1),\allowbreak (2,0;5,0,0,1)\rangle$\\
69 & 16 & $\langle (0,1;7,0,0,1),\allowbreak (1,0;3,0,8,1),\allowbreak (2,0;13,0,0,1)\rangle$\\
70 & 8 & $\langle (0,1;7,0,0,1),\allowbreak (1,0;5,0,8,1)\rangle$\\
71 & 4 & $\langle (0,1;7,0,0,1),\allowbreak (1,0;7,0,8,1),\allowbreak (2,0;1,0,0,1)\rangle$\\
72 & 8 & $\langle (0,1;7,0,0,1),\allowbreak (1,0;7,0,8,1),\allowbreak (2,0;9,0,0,1)\rangle$\\
73 & 4 & $\langle (0,1;7,0,0,1),\allowbreak (1,0;9,0,8,1)\rangle$\\
74 & 4 & $\langle (0,1;7,0,0,1),\allowbreak (1,0;15,0,8,1),\allowbreak (2,0;1,0,0,1)\rangle$\\
75 & 16 & $\langle (0,1;7,0,0,1),\allowbreak (1,0;1,0,14,1)\rangle$\\
76 & 16 & $\langle (0,1;7,0,0,1),\allowbreak (1,0;9,0,14,1)\rangle$\\
77 & 2 & $\langle (0,1;9,0,0,1),\allowbreak (1,0;1,0,0,1)\rangle$\\
78 & 4 & $\langle (0,1;9,0,0,1),\allowbreak (1,0;7,0,0,1)\rangle$\\
79 & 2 & $\langle (0,1;9,0,0,1),\allowbreak (1,0;9,0,0,1)\rangle$\\
80 & 4 & $\langle (0,1;9,0,0,1),\allowbreak (1,0;15,0,0,1)\rangle$\\
81 & 4 & $\langle (0,1;9,0,0,1),\allowbreak (1,0;7,0,2,1),\allowbreak (1,1;15,0,2,1)\rangle$\\
82 & 8 & $\langle (0,1;9,0,0,1),\allowbreak (1,0;7,0,2,1),\allowbreak (1,1;7,0,10,1)\rangle$\\
83 & 8 & $\langle (0,1;9,0,0,1),\allowbreak (1,0;7,0,2,1),\allowbreak (1,1;15,0,10,1)\rangle$\\
84 & 4 & $\langle (0,1;9,0,0,1),\allowbreak (1,0;15,0,2,1),\allowbreak (1,1;7,0,2,1)\rangle$\\
85 & 8 & $\langle (0,1;9,0,0,1),\allowbreak (1,0;15,0,2,1),\allowbreak (1,1;7,0,10,1)\rangle$\\
86 & 8 & $\langle (0,1;9,0,0,1),\allowbreak (1,0;15,0,2,1),\allowbreak (1,1;15,0,10,1)\rangle$\\
87 & 16 & $\langle (0,1;9,0,0,1),\allowbreak (1,0;1,0,6,1)\rangle$\\
88 & 16 & $\langle (0,1;9,0,0,1),\allowbreak (1,0;3,0,6,1),\allowbreak (1,1;7,0,2,1)\rangle$\\
89 & 16 & $\langle (0,1;9,0,0,1),\allowbreak (1,0;3,0,6,1),\allowbreak (1,1;15,0,2,1)\rangle$\\
90 & 16 & $\langle (0,1;9,0,0,1),\allowbreak (1,0;3,0,6,1),\allowbreak (1,1;7,0,10,1)\rangle$\\
91 & 16 & $\langle (0,1;9,0,0,1),\allowbreak (1,0;3,0,6,1),\allowbreak (1,1;15,0,10,1)\rangle$\\
92 & 16 & $\langle (0,1;9,0,0,1),\allowbreak (1,0;5,0,6,1)\rangle$\\
93 & 16 & $\langle (0,1;9,0,0,1),\allowbreak (1,0;7,0,6,1),\allowbreak (1,1;3,0,2,1)\rangle$\\
94 & 16 & $\langle (0,1;9,0,0,1),\allowbreak (1,0;7,0,6,1),\allowbreak (1,1;7,0,2,1)\rangle$\\
95 & 16 & $\langle (0,1;9,0,0,1),\allowbreak (1,0;7,0,6,1),\allowbreak (1,1;11,0,2,1)\rangle$\\
96 & 16 & $\langle (0,1;9,0,0,1),\allowbreak (1,0;7,0,6,1),\allowbreak (1,1;15,0,2,1)\rangle$\\
97 & 16 & $\langle (0,1;9,0,0,1),\allowbreak (1,0;7,0,6,1),\allowbreak (1,1;7,0,10,1)\rangle$\\
98 & 16 & $\langle (0,1;9,0,0,1),\allowbreak (1,0;7,0,6,1),\allowbreak (1,1;15,0,10,1)\rangle$\\
99 & 16 & $\langle (0,1;9,0,0,1),\allowbreak (1,0;9,0,6,1)\rangle$\\
100 & 16 & $\langle (0,1;9,0,0,1),\allowbreak (1,0;15,0,6,1),\allowbreak (1,1;7,0,2,1)\rangle$\\
101 & 16 & $\langle (0,1;9,0,0,1),\allowbreak (1,0;15,0,6,1),\allowbreak (1,1;15,0,2,1)\rangle$\\
102 & 16 & $\langle (0,1;9,0,0,1),\allowbreak (1,0;15,0,6,1),\allowbreak (1,1;7,0,10,1)\rangle$\\
103 & 4 & $\langle (0,1;9,0,0,1),\allowbreak (1,0;1,0,8,1)\rangle$\\
104 & 4 & $\langle (0,1;9,0,0,1),\allowbreak (1,0;9,0,8,1)\rangle$\\
105 & 16 & $\langle (0,1;9,0,0,1),\allowbreak (1,0;1,0,14,1)\rangle$\\
106 & 16 & $\langle (0,1;9,0,0,1),\allowbreak (1,0;3,0,14,1),\allowbreak (1,1;7,0,2,1)\rangle$\\
107 & 16 & $\langle (0,1;9,0,0,1),\allowbreak (1,0;3,0,14,1),\allowbreak (1,1;15,0,2,1)\rangle$\\
108 & 16 & $\langle (0,1;9,0,0,1),\allowbreak (1,0;5,0,14,1)\rangle$\\
109 & 16 & $\langle (0,1;9,0,0,1),\allowbreak (1,0;7,0,14,1),\allowbreak (1,1;7,0,2,1)\rangle$\\
110 & 16 & $\langle (0,1;9,0,0,1),\allowbreak (1,0;7,0,14,1),\allowbreak (1,1;15,0,2,1)\rangle$\\
111 & 16 & $\langle (0,1;9,0,0,1),\allowbreak (1,0;9,0,14,1)\rangle$\\
112 & 16 & $\langle (0,1;9,0,0,1),\allowbreak (1,0;15,0,14,1),\allowbreak (1,1;7,0,2,1)\rangle$\\
113 & 2 & $\langle (0,1;15,0,0,1),\allowbreak (1,0;1,0,0,1)\rangle$\\
114 & 8 & $\langle (0,1;15,0,0,1),\allowbreak (1,0;3,0,0,1),\allowbreak (2,0;5,0,0,1)\rangle$\\
115 & 8 & $\langle (0,1;15,0,0,1),\allowbreak (1,0;3,0,0,1),\allowbreak (2,0;13,0,0,1)\rangle$\\
116 & 16 & $\langle (0,1;15,0,0,1),\allowbreak (1,0;3,0,0,1),\allowbreak (2,0;5,0,8,1)\rangle$\\
117 & 16 & $\langle (0,1;15,0,0,1),\allowbreak (1,0;3,0,0,1),\allowbreak (2,0;13,0,8,1)\rangle$\\
118 & 8 & $\langle (0,1;15,0,0,1),\allowbreak (1,0;5,0,0,1)\rangle$\\
119 & 4 & $\langle (0,1;15,0,0,1),\allowbreak (1,0;7,0,0,1),\allowbreak (2,0;1,0,0,1)\rangle$\\
120 & 4 & $\langle (0,1;15,0,0,1),\allowbreak (1,0;7,0,0,1),\allowbreak (2,0;9,0,0,1)\rangle$\\
121 & 16 & $\langle (0,1;15,0,0,1),\allowbreak (1,0;7,0,0,1),\allowbreak (2,0;1,0,4,1)\rangle$\\
122 & 16 & $\langle (0,1;15,0,0,1),\allowbreak (1,0;7,0,0,1),\allowbreak (2,0;9,0,4,1)\rangle$\\
123 & 8 & $\langle (0,1;15,0,0,1),\allowbreak (1,0;7,0,0,1),\allowbreak (2,0;1,0,8,1)\rangle$\\
124 & 8 & $\langle (0,1;15,0,0,1),\allowbreak (1,0;7,0,0,1),\allowbreak (2,0;5,0,8,1)\rangle$\\
125 & 8 & $\langle (0,1;15,0,0,1),\allowbreak (1,0;7,0,0,1),\allowbreak (2,0;9,0,8,1)\rangle$\\
126 & 8 & $\langle (0,1;15,0,0,1),\allowbreak (1,0;7,0,0,1),\allowbreak (2,0;13,0,8,1)\rangle$\\
127 & 16 & $\langle (0,1;15,0,0,1),\allowbreak (1,0;7,0,0,1),\allowbreak (2,0;1,0,12,1)\rangle$\\
128 & 4 & $\langle (0,1;15,0,0,1),\allowbreak (1,0;9,0,0,1)\rangle$\\
129 & 2 & $\langle (0,1;15,0,0,1),\allowbreak (1,0;15,0,0,1),\allowbreak (2,0;1,0,0,1)\rangle$\\
130 & 8 & $\langle (0,1;15,0,0,1),\allowbreak (1,0;15,0,0,1),\allowbreak (2,0;1,0,4,1)\rangle$\\
131 & 8 & $\langle (0,1;15,0,0,1),\allowbreak (1,0;15,0,0,1),\allowbreak (2,0;9,0,4,1)\rangle$\\
132 & 4 & $\langle (0,1;15,0,0,1),\allowbreak (1,0;15,0,0,1),\allowbreak (2,0;1,0,8,1)\rangle$\\
133 & 4 & $\langle (0,1;15,0,0,1),\allowbreak (1,0;15,0,0,1),\allowbreak (2,0;9,0,8,1)\rangle$\\
134 & 8 & $\langle (0,1;15,0,0,1),\allowbreak (1,0;15,0,0,1),\allowbreak (2,0;1,0,12,1)\rangle$\\
135 & 16 & $\langle (0,1;15,0,0,1),\allowbreak (1,0;7,0,2,1)\rangle$\\
136 & 16 & $\langle (0,1;15,0,0,1),\allowbreak (1,0;15,0,2,1)\rangle$\\
137 & 16 & $\langle (0,1;15,0,0,1),\allowbreak (1,0;1,0,6,1)\rangle$\\
138 & 16 & $\langle (0,1;15,0,0,1),\allowbreak (1,0;9,0,6,1)\rangle$\\
139 & 4 & $\langle (0,1;15,0,0,1),\allowbreak (1,0;1,0,8,1)\rangle$\\
140 & 16 & $\langle (0,1;15,0,0,1),\allowbreak (1,0;3,0,8,1),\allowbreak (2,0;5,0,0,1)\rangle$\\
141 & 16 & $\langle (0,1;15,0,0,1),\allowbreak (1,0;3,0,8,1),\allowbreak (2,0;13,0,0,1)\rangle$\\
142 & 8 & $\langle (0,1;15,0,0,1),\allowbreak (1,0;5,0,8,1)\rangle$\\
143 & 4 & $\langle (0,1;15,0,0,1),\allowbreak (1,0;7,0,8,1),\allowbreak (2,0;1,0,0,1)\rangle$\\
144 & 8 & $\langle (0,1;15,0,0,1),\allowbreak (1,0;7,0,8,1),\allowbreak (2,0;9,0,0,1)\rangle$\\
145 & 4 & $\langle (0,1;15,0,0,1),\allowbreak (1,0;9,0,8,1)\rangle$\\
146 & 4 & $\langle (0,1;15,0,0,1),\allowbreak (1,0;15,0,8,1),\allowbreak (1,1;1,0,8,1),\allowbreak (2,0;1,0,0,1)\rangle$\\
147 & 16 & $\langle (0,1;15,0,0,1),\allowbreak (1,0;1,0,14,1)\rangle$\\
148 & 16 & $\langle (0,1;15,0,0,1),\allowbreak (1,0;9,0,14,1)\rangle$\\
149 & 16 & $\langle (0,1;1,0,2,1),\allowbreak (1,0;7,0,4,1)\rangle$\\
150 & 16 & $\langle (0,1;1,0,2,1),\allowbreak (1,0;15,0,4,1)\rangle$\\
151 & 8 & $\langle (0,1;1,0,2,1),\allowbreak (1,0;1,0,6,1)\rangle$\\
152 & 16 & $\langle (0,1;1,0,2,1),\allowbreak (1,0;9,0,6,1)\rangle$\\
153 & 16 & $\langle (0,1;1,0,2,1),\allowbreak (1,0;7,0,12,1)\rangle$\\
154 & 16 & $\langle (0,1;1,0,2,1),\allowbreak (1,0;15,0,12,1)\rangle$\\
155 & 8 & $\langle (0,1;1,0,2,1),\allowbreak (1,0;1,0,14,1)\rangle$\\
156 & 16 & $\langle (0,1;1,0,2,1),\allowbreak (1,0;9,0,14,1)\rangle$\\
157 & 8 & $\langle (0,1;3,0,2,1),\allowbreak (1,0;5,0,4,1)\rangle$\\
158 & 8 & $\langle (0,1;3,0,2,1),\allowbreak (1,0;13,0,4,1)\rangle$\\
159 & 8 & $\langle (0,1;3,0,2,1),\allowbreak (1,0;5,0,12,1)\rangle$\\
160 & 8 & $\langle (0,1;3,0,2,1),\allowbreak (1,0;13,0,12,1)\rangle$\\
161 & 8 & $\langle (0,1;5,0,2,1),\allowbreak (1,0;5,0,2,1)\rangle$\\
162 & 16 & $\langle (0,1;5,0,2,1),\allowbreak (1,0;13,0,2,1)\rangle$\\
163 & 8 & $\langle (0,1;5,0,2,1),\allowbreak (1,0;5,0,10,1)\rangle$\\
164 & 16 & $\langle (0,1;5,0,2,1),\allowbreak (1,0;13,0,10,1)\rangle$\\
165 & 2 & $\langle (0,1;7,0,2,1),\allowbreak (1,0;1,0,0,1)\rangle$\\
166 & 4 & $\langle (0,1;7,0,2,1),\allowbreak (1,0;9,0,0,1)\rangle$\\
167 & 2 & $\langle (0,1;7,0,2,1),\allowbreak (1,0;7,0,2,1)\rangle$\\
168 & 4 & $\langle (0,1;7,0,2,1),\allowbreak (1,0;15,0,2,1)\rangle$\\
169 & 4 & $\langle (0,1;7,0,2,1),\allowbreak (1,0;1,0,8,1)\rangle$\\
170 & 4 & $\langle (0,1;7,0,2,1),\allowbreak (1,0;9,0,8,1)\rangle$\\
171 & 4 & $\langle (0,1;7,0,2,1),\allowbreak (1,0;7,0,10,1)\rangle$\\
172 & 4 & $\langle (0,1;7,0,2,1),\allowbreak (1,0;15,0,10,1)\rangle$\\
173 & 16 & $\langle (0,1;9,0,2,1),\allowbreak (1,0;7,0,4,1)\rangle$\\
174 & 16 & $\langle (0,1;9,0,2,1),\allowbreak (1,0;15,0,4,1)\rangle$\\
175 & 16 & $\langle (0,1;9,0,2,1),\allowbreak (1,0;1,0,6,1)\rangle$\\
176 & 8 & $\langle (0,1;9,0,2,1),\allowbreak (1,0;9,0,6,1)\rangle$\\
177 & 16 & $\langle (0,1;9,0,2,1),\allowbreak (1,0;7,0,12,1)\rangle$\\
178 & 16 & $\langle (0,1;9,0,2,1),\allowbreak (1,0;15,0,12,1)\rangle$\\
179 & 16 & $\langle (0,1;9,0,2,1),\allowbreak (1,0;1,0,14,1)\rangle$\\
180 & 8 & $\langle (0,1;9,0,2,1),\allowbreak (1,0;9,0,14,1)\rangle$\\
181 & 2 & $\langle (0,1;15,0,2,1),\allowbreak (1,0;1,0,0,1)\rangle$\\
182 & 4 & $\langle (0,1;15,0,2,1),\allowbreak (1,0;9,0,0,1)\rangle$\\
183 & 4 & $\langle (0,1;15,0,2,1),\allowbreak (1,0;7,0,2,1)\rangle$\\
184 & 2 & $\langle (0,1;15,0,2,1),\allowbreak (1,0;15,0,2,1)\rangle$\\
185 & 4 & $\langle (0,1;15,0,2,1),\allowbreak (1,0;1,0,8,1)\rangle$\\
186 & 4 & $\langle (0,1;15,0,2,1),\allowbreak (1,0;9,0,8,1)\rangle$\\
187 & 4 & $\langle (0,1;15,0,2,1),\allowbreak (1,0;7,0,10,1)\rangle$\\
188 & 4 & $\langle (0,1;15,0,2,1),\allowbreak (1,0;15,0,10,1)\rangle$\\
189 & 2 & $\langle (0,1;1,0,8,1),\allowbreak (1,0;1,0,0,1)\rangle$\\
190 & 4 & $\langle (0,1;1,0,8,1),\allowbreak (1,0;7,0,0,1)\rangle$\\
191 & 4 & $\langle (0,1;1,0,8,1),\allowbreak (1,0;9,0,0,1)\rangle$\\
192 & 4 & $\langle (0,1;1,0,8,1),\allowbreak (1,0;15,0,0,1)\rangle$\\
193 & 4 & $\langle (0,1;1,0,8,1),\allowbreak (1,0;7,0,2,1),\allowbreak (1,1;7,0,10,1)\rangle$\\
194 & 8 & $\langle (0,1;1,0,8,1),\allowbreak (1,0;7,0,2,1),\allowbreak (1,1;15,0,10,1)\rangle$\\
195 & 8 & $\langle (0,1;1,0,8,1),\allowbreak (1,0;15,0,2,1),\allowbreak (1,1;7,0,10,1)\rangle$\\
196 & 4 & $\langle (0,1;1,0,8,1),\allowbreak (1,0;15,0,2,1),\allowbreak (1,1;15,0,10,1)\rangle$\\
197 & 2 & $\langle (0,1;1,0,8,1),\allowbreak (1,0;1,0,8,1)\rangle$\\
198 & 4 & $\langle (0,1;1,0,8,1),\allowbreak (1,0;9,0,8,1)\rangle$\\
199 & 8 & $\langle (0,1;7,0,8,1),\allowbreak (1,0;7,0,0,1),\allowbreak (2,0;1,0,12,1)\rangle$\\
200 & 8 & $\langle (0,1;7,0,8,1),\allowbreak (1,0;7,0,0,1),\allowbreak (2,0;9,0,12,1)\rangle$\\
201 & 16 & $\langle (0,1;7,0,8,1),\allowbreak (1,0;15,0,0,1),\allowbreak (2,0;1,0,12,1)\rangle$\\
202 & 16 & $\langle (0,1;7,0,8,1),\allowbreak (1,0;15,0,0,1),\allowbreak (2,0;9,0,12,1)\rangle$\\
203 & 16 & $\langle (0,1;7,0,8,1),\allowbreak (1,0;7,0,2,1)\rangle$\\
204 & 16 & $\langle (0,1;7,0,8,1),\allowbreak (1,0;15,0,2,1)\rangle$\\
205 & 16 & $\langle (0,1;7,0,8,1),\allowbreak (1,0;1,0,6,1)\rangle$\\
206 & 16 & $\langle (0,1;7,0,8,1),\allowbreak (1,0;9,0,6,1)\rangle$\\
207 & 16 & $\langle (0,1;7,0,8,1),\allowbreak (1,0;1,0,14,1)\rangle$\\
208 & 16 & $\langle (0,1;7,0,8,1),\allowbreak (1,0;9,0,14,1)\rangle$\\
209 & 2 & $\langle (0,1;9,0,8,1),\allowbreak (1,0;1,0,0,1)\rangle$\\
210 & 4 & $\langle (0,1;9,0,8,1),\allowbreak (1,0;7,0,0,1)\rangle$\\
211 & 4 & $\langle (0,1;9,0,8,1),\allowbreak (1,0;9,0,0,1)\rangle$\\
212 & 4 & $\langle (0,1;9,0,8,1),\allowbreak (1,0;15,0,0,1)\rangle$\\
213 & 4 & $\langle (0,1;9,0,8,1),\allowbreak (1,0;7,0,2,1),\allowbreak (1,1;15,0,10,1)\rangle$\\
214 & 4 & $\langle (0,1;9,0,8,1),\allowbreak (1,0;15,0,2,1),\allowbreak (1,1;7,0,10,1)\rangle$\\
215 & 4 & $\langle (0,1;9,0,8,1),\allowbreak (1,0;1,0,8,1)\rangle$\\
216 & 2 & $\langle (0,1;9,0,8,1),\allowbreak (1,0;9,0,8,1)\rangle$\\
217 & 16 & $\langle (0,1;15,0,8,1),\allowbreak (1,0;7,0,0,1),\allowbreak (2,0;1,0,12,1)\rangle$\\
218 & 8 & $\langle (0,1;15,0,8,1),\allowbreak (1,0;15,0,0,1),\allowbreak (2,0;1,0,12,1)\rangle$\\
219 & 16 & $\langle (0,1;15,0,8,1),\allowbreak (1,0;7,0,2,1)\rangle$\\
220 & 16 & $\langle (0,1;15,0,8,1),\allowbreak (1,0;15,0,2,1)\rangle$\\
221 & 16 & $\langle (0,1;15,0,8,1),\allowbreak (1,0;1,0,6,1)\rangle$\\
222 & 16 & $\langle (0,1;15,0,8,1),\allowbreak (1,0;9,0,6,1)\rangle$\\
223 & 16 & $\langle (0,1;15,0,8,1),\allowbreak (1,0;1,0,14,1)\rangle$\\
224 & 16 & $\langle (0,1;15,0,8,1),\allowbreak (1,0;9,0,14,1)\rangle$\\
\bottomrule\end{longtable}
\endgroup
\subsection{Order $32$, additive action $r=9$}
\begingroup\scriptsize
\begin{longtable}{r r p{0.76\textwidth}}
\toprule Class & $|\lambda(B)|$ & Affine generators\\\midrule\endhead
1 & 1 & $\langle (0,1;1,0,0,1),\allowbreak (1,0;1,0,0,1)\rangle$\\
2 & 2 & $\langle (0,1;1,0,0,1),\allowbreak (1,0;1,1,0,1)\rangle$\\
3 & 8 & $\langle (0,1;1,0,0,1),\allowbreak (1,0;3,0,0,1),\allowbreak (2,0;5,0,0,1)\rangle$\\
4 & 8 & $\langle (0,1;1,0,0,1),\allowbreak (1,0;3,0,0,1),\allowbreak (2,0;13,0,0,1)\rangle$\\
5 & 8 & $\langle (0,1;1,0,0,1),\allowbreak (1,0;3,0,0,1),\allowbreak (2,0;1,1,8,1)\rangle$\\
6 & 8 & $\langle (0,1;1,0,0,1),\allowbreak (1,0;3,0,0,1),\allowbreak (2,0;5,0,8,1)\rangle$\\
7 & 2 & $\langle (0,1;1,0,0,1),\allowbreak (1,0;3,1,0,1),\allowbreak (2,0;1,0,0,1)\rangle$\\
8 & 4 & $\langle (0,1;1,0,0,1),\allowbreak (1,0;3,1,0,1),\allowbreak (2,0;9,0,0,1)\rangle$\\
9 & 4 & $\langle (0,1;1,0,0,1),\allowbreak (1,0;3,1,0,1),\allowbreak (2,0;5,1,8,1)\rangle$\\
10 & 4 & $\langle (0,1;1,0,0,1),\allowbreak (1,0;3,1,0,1),\allowbreak (2,0;13,1,8,1)\rangle$\\
11 & 4 & $\langle (0,1;1,0,0,1),\allowbreak (1,0;5,0,0,1)\rangle$\\
12 & 4 & $\langle (0,1;1,0,0,1),\allowbreak (1,0;5,1,0,1)\rangle$\\
13 & 2 & $\langle (0,1;1,0,0,1),\allowbreak (1,0;7,0,0,1),\allowbreak (2,0;1,0,0,1)\rangle$\\
14 & 4 & $\langle (0,1;1,0,0,1),\allowbreak (1,0;7,0,0,1),\allowbreak (2,0;9,0,0,1)\rangle$\\
15 & 4 & $\langle (0,1;1,0,0,1),\allowbreak (1,0;7,0,0,1),\allowbreak (2,0;1,0,8,1)\rangle$\\
16 & 8 & $\langle (0,1;1,0,0,1),\allowbreak (1,0;7,0,0,1),\allowbreak (2,0;1,1,8,1)\rangle$\\
17 & 8 & $\langle (0,1;1,0,0,1),\allowbreak (1,0;7,0,0,1),\allowbreak (2,0;5,0,8,1)\rangle$\\
18 & 4 & $\langle (0,1;1,0,0,1),\allowbreak (1,0;7,0,0,1),\allowbreak (2,0;9,0,8,1)\rangle$\\
19 & 2 & $\langle (0,1;1,0,0,1),\allowbreak (1,0;9,0,0,1)\rangle$\\
20 & 2 & $\langle (0,1;1,0,0,1),\allowbreak (1,0;1,0,8,1)\rangle$\\
21 & 4 & $\langle (0,1;1,0,0,1),\allowbreak (1,0;1,1,8,1)\rangle$\\
22 & 8 & $\langle (0,1;1,0,0,1),\allowbreak (1,0;3,0,8,1),\allowbreak (2,0;5,0,0,1)\rangle$\\
23 & 8 & $\langle (0,1;1,0,0,1),\allowbreak (1,0;3,0,8,1),\allowbreak (2,0;5,1,0,1)\rangle$\\
24 & 8 & $\langle (0,1;1,0,0,1),\allowbreak (1,0;3,0,8,1),\allowbreak (2,0;13,0,0,1)\rangle$\\
25 & 8 & $\langle (0,1;1,0,0,1),\allowbreak (1,0;3,1,8,1),\allowbreak (2,0;5,0,0,1)\rangle$\\
26 & 8 & $\langle (0,1;1,0,0,1),\allowbreak (1,0;3,1,8,1),\allowbreak (2,0;5,1,0,1)\rangle$\\
27 & 8 & $\langle (0,1;1,0,0,1),\allowbreak (1,0;3,1,8,1),\allowbreak (2,0;13,0,0,1)\rangle$\\
28 & 4 & $\langle (0,1;1,0,0,1),\allowbreak (1,0;5,0,8,1)\rangle$\\
29 & 2 & $\langle (0,1;1,0,0,1),\allowbreak (1,0;5,1,8,1)\rangle$\\
30 & 2 & $\langle (0,1;1,0,0,1),\allowbreak (1,0;7,0,8,1),\allowbreak (2,0;1,0,0,1)\rangle$\\
31 & 4 & $\langle (0,1;1,0,0,1),\allowbreak (1,0;7,0,8,1),\allowbreak (2,0;1,1,0,1)\rangle$\\
32 & 4 & $\langle (0,1;1,0,0,1),\allowbreak (1,0;7,0,8,1),\allowbreak (2,0;9,0,0,1)\rangle$\\
33 & 2 & $\langle (0,1;1,0,0,1),\allowbreak (1,0;7,1,8,1),\allowbreak (2,0;1,0,0,1)\rangle$\\
34 & 4 & $\langle (0,1;1,0,0,1),\allowbreak (1,0;7,1,8,1),\allowbreak (2,0;1,1,0,1)\rangle$\\
35 & 4 & $\langle (0,1;1,0,0,1),\allowbreak (1,0;7,1,8,1),\allowbreak (2,0;9,0,0,1)\rangle$\\
36 & 2 & $\langle (0,1;1,0,0,1),\allowbreak (1,0;15,0,8,1),\allowbreak (1,1;15,0,8,1),\allowbreak (2,0;1,0,0,1)\rangle$\\
37 & 8 & $\langle (0,1;3,1,0,1),\allowbreak (1,0;5,1,0,1)\rangle$\\
38 & 8 & $\langle (0,1;3,1,0,1),\allowbreak (1,0;7,0,0,1)\rangle$\\
39 & 4 & $\langle (0,1;3,1,0,1),\allowbreak (1,0;5,1,8,1)\rangle$\\
40 & 4 & $\langle (0,1;3,1,0,1),\allowbreak (1,0;7,0,8,1)\rangle$\\
41 & 2 & $\langle (0,1;7,0,0,1),\allowbreak (1,0;1,0,0,1)\rangle$\\
42 & 2 & $\langle (0,1;7,0,0,1),\allowbreak (1,0;7,0,0,1)\rangle$\\
43 & 4 & $\langle (0,1;7,0,0,1),\allowbreak (1,0;9,0,0,1)\rangle$\\
44 & 4 & $\langle (0,1;7,0,0,1),\allowbreak (1,0;15,0,0,1)\rangle$\\
45 & 4 & $\langle (0,1;7,0,0,1),\allowbreak (1,0;1,0,8,1)\rangle$\\
46 & 4 & $\langle (0,1;7,0,0,1),\allowbreak (1,0;7,0,8,1)\rangle$\\
47 & 4 & $\langle (0,1;7,0,0,1),\allowbreak (1,0;9,0,8,1)\rangle$\\
48 & 4 & $\langle (0,1;7,0,0,1),\allowbreak (1,0;15,0,8,1)\rangle$\\
49 & 2 & $\langle (0,1;9,0,0,1),\allowbreak (1,0;1,0,0,1)\rangle$\\
50 & 4 & $\langle (0,1;9,0,0,1),\allowbreak (1,0;1,1,0,1)\rangle$\\
51 & 8 & $\langle (0,1;9,0,0,1),\allowbreak (1,0;3,0,0,1),\allowbreak (2,0;5,0,0,1)\rangle$\\
52 & 8 & $\langle (0,1;9,0,0,1),\allowbreak (1,0;3,0,0,1),\allowbreak (2,0;5,1,0,1)\rangle$\\
53 & 8 & $\langle (0,1;9,0,0,1),\allowbreak (1,0;3,0,0,1),\allowbreak (2,0;13,0,0,1)\rangle$\\
54 & 8 & $\langle (0,1;9,0,0,1),\allowbreak (1,0;3,0,0,1),\allowbreak (2,0;5,0,8,1)\rangle$\\
55 & 8 & $\langle (0,1;9,0,0,1),\allowbreak (1,0;3,1,0,1),\allowbreak (2,0;5,0,0,1)\rangle$\\
56 & 8 & $\langle (0,1;9,0,0,1),\allowbreak (1,0;3,1,0,1),\allowbreak (2,0;5,1,0,1)\rangle$\\
57 & 8 & $\langle (0,1;9,0,0,1),\allowbreak (1,0;3,1,0,1),\allowbreak (2,0;13,0,0,1)\rangle$\\
58 & 8 & $\langle (0,1;9,0,0,1),\allowbreak (1,0;3,1,0,1),\allowbreak (2,0;1,1,8,1)\rangle$\\
59 & 4 & $\langle (0,1;9,0,0,1),\allowbreak (1,0;5,0,0,1)\rangle$\\
60 & 4 & $\langle (0,1;9,0,0,1),\allowbreak (1,0;5,1,0,1)\rangle$\\
61 & 4 & $\langle (0,1;9,0,0,1),\allowbreak (1,0;7,0,0,1),\allowbreak (2,0;1,0,0,1)\rangle$\\
62 & 8 & $\langle (0,1;9,0,0,1),\allowbreak (1,0;7,0,0,1),\allowbreak (2,0;1,1,0,1)\rangle$\\
63 & 4 & $\langle (0,1;9,0,0,1),\allowbreak (1,0;7,0,0,1),\allowbreak (2,0;9,0,0,1)\rangle$\\
64 & 8 & $\langle (0,1;9,0,0,1),\allowbreak (1,0;7,0,0,1),\allowbreak (2,0;1,0,8,1)\rangle$\\
65 & 8 & $\langle (0,1;9,0,0,1),\allowbreak (1,0;7,0,0,1),\allowbreak (2,0;5,0,8,1)\rangle$\\
66 & 8 & $\langle (0,1;9,0,0,1),\allowbreak (1,0;7,0,0,1),\allowbreak (2,0;5,1,8,1)\rangle$\\
67 & 4 & $\langle (0,1;9,0,0,1),\allowbreak (1,0;7,1,0,1),\allowbreak (2,0;1,0,0,1)\rangle$\\
68 & 4 & $\langle (0,1;9,0,0,1),\allowbreak (1,0;7,1,0,1),\allowbreak (2,0;9,0,0,1)\rangle$\\
69 & 8 & $\langle (0,1;9,0,0,1),\allowbreak (1,0;7,1,0,1),\allowbreak (2,0;9,1,0,1)\rangle$\\
70 & 8 & $\langle (0,1;9,0,0,1),\allowbreak (1,0;7,1,0,1),\allowbreak (2,0;1,1,8,1)\rangle$\\
71 & 4 & $\langle (0,1;9,0,0,1),\allowbreak (1,0;15,0,0,1),\allowbreak (2,0;1,0,0,1)\rangle$\\
72 & 8 & $\langle (0,1;9,0,0,1),\allowbreak (1,0;15,0,0,1),\allowbreak (2,0;1,0,8,1)\rangle$\\
73 & 8 & $\langle (0,1;9,0,0,1),\allowbreak (1,0;15,0,0,1),\allowbreak (2,0;5,1,8,1)\rangle$\\
74 & 4 & $\langle (0,1;9,0,0,1),\allowbreak (1,0;1,0,8,1)\rangle$\\
75 & 4 & $\langle (0,1;9,0,0,1),\allowbreak (1,0;1,1,8,1)\rangle$\\
76 & 8 & $\langle (0,1;9,0,0,1),\allowbreak (1,0;3,0,8,1),\allowbreak (2,0;5,0,0,1)\rangle$\\
77 & 8 & $\langle (0,1;9,0,0,1),\allowbreak (1,0;3,0,8,1),\allowbreak (2,0;13,0,0,1)\rangle$\\
78 & 4 & $\langle (0,1;9,0,0,1),\allowbreak (1,0;3,1,8,1),\allowbreak (2,0;1,0,0,1)\rangle$\\
79 & 4 & $\langle (0,1;9,0,0,1),\allowbreak (1,0;3,1,8,1),\allowbreak (2,0;9,0,0,1)\rangle$\\
80 & 4 & $\langle (0,1;9,0,0,1),\allowbreak (1,0;5,0,8,1)\rangle$\\
81 & 4 & $\langle (0,1;9,0,0,1),\allowbreak (1,0;5,1,8,1)\rangle$\\
82 & 4 & $\langle (0,1;9,0,0,1),\allowbreak (1,0;7,0,8,1),\allowbreak (2,0;1,0,0,1)\rangle$\\
83 & 4 & $\langle (0,1;9,0,0,1),\allowbreak (1,0;7,0,8,1),\allowbreak (2,0;9,0,0,1)\rangle$\\
84 & 4 & $\langle (0,1;9,0,0,1),\allowbreak (1,0;9,0,8,1)\rangle$\\
85 & 2 & $\langle (0,1;1,0,8,1),\allowbreak (1,0;1,0,0,1)\rangle$\\
86 & 16 & $\langle (0,1;1,0,8,1),\allowbreak (1,0;3,0,0,1),\allowbreak (2,0;5,0,0,1)\rangle$\\
87 & 16 & $\langle (0,1;1,0,8,1),\allowbreak (1,0;3,0,0,1),\allowbreak (2,0;13,0,0,1)\rangle$\\
88 & 16 & $\langle (0,1;1,0,8,1),\allowbreak (1,0;3,0,0,1),\allowbreak (2,0;5,0,8,1)\rangle$\\
89 & 16 & $\langle (0,1;1,0,8,1),\allowbreak (1,0;3,0,0,1),\allowbreak (2,0;13,0,8,1)\rangle$\\
90 & 8 & $\langle (0,1;1,0,8,1),\allowbreak (1,0;5,0,0,1)\rangle$\\
91 & 4 & $\langle (0,1;1,0,8,1),\allowbreak (1,0;7,0,0,1),\allowbreak (2,0;1,0,0,1)\rangle$\\
92 & 8 & $\langle (0,1;1,0,8,1),\allowbreak (1,0;7,0,0,1),\allowbreak (2,0;9,0,0,1)\rangle$\\
93 & 4 & $\langle (0,1;1,0,8,1),\allowbreak (1,0;7,0,0,1),\allowbreak (2,0;1,0,8,1)\rangle$\\
94 & 16 & $\langle (0,1;1,0,8,1),\allowbreak (1,0;7,0,0,1),\allowbreak (2,0;5,0,8,1)\rangle$\\
95 & 8 & $\langle (0,1;1,0,8,1),\allowbreak (1,0;7,0,0,1),\allowbreak (2,0;9,0,8,1)\rangle$\\
96 & 16 & $\langle (0,1;1,0,8,1),\allowbreak (1,0;7,0,0,1),\allowbreak (2,0;13,0,8,1)\rangle$\\
97 & 4 & $\langle (0,1;1,0,8,1),\allowbreak (1,0;9,0,0,1)\rangle$\\
98 & 4 & $\langle (0,1;1,0,8,1),\allowbreak (1,0;15,0,0,1),\allowbreak (2,0;1,0,0,1)\rangle$\\
99 & 4 & $\langle (0,1;1,0,8,1),\allowbreak (1,0;15,0,0,1),\allowbreak (2,0;1,0,8,1)\rangle$\\
100 & 8 & $\langle (0,1;1,0,8,1),\allowbreak (1,0;15,0,0,1),\allowbreak (2,0;9,0,8,1)\rangle$\\
101 & 2 & $\langle (0,1;1,0,8,1),\allowbreak (1,0;1,0,8,1)\rangle$\\
102 & 16 & $\langle (0,1;1,0,8,1),\allowbreak (1,0;3,0,8,1),\allowbreak (2,0;5,0,0,1)\rangle$\\
103 & 16 & $\langle (0,1;1,0,8,1),\allowbreak (1,0;3,0,8,1),\allowbreak (2,0;13,0,0,1)\rangle$\\
104 & 8 & $\langle (0,1;1,0,8,1),\allowbreak (1,0;5,0,8,1)\rangle$\\
105 & 4 & $\langle (0,1;1,0,8,1),\allowbreak (1,0;7,0,8,1),\allowbreak (2,0;1,0,0,1)\rangle$\\
106 & 8 & $\langle (0,1;1,0,8,1),\allowbreak (1,0;7,0,8,1),\allowbreak (2,0;9,0,0,1)\rangle$\\
107 & 4 & $\langle (0,1;1,0,8,1),\allowbreak (1,0;9,0,8,1)\rangle$\\
108 & 4 & $\langle (0,1;1,0,8,1),\allowbreak (1,0;15,0,8,1),\allowbreak (2,0;1,0,0,1)\rangle$\\
109 & 2 & $\langle (0,1;7,0,8,1),\allowbreak (1,0;1,0,0,1)\rangle$\\
110 & 4 & $\langle (0,1;7,0,8,1),\allowbreak (1,0;7,0,0,1)\rangle$\\
111 & 4 & $\langle (0,1;7,0,8,1),\allowbreak (1,0;9,0,0,1)\rangle$\\
112 & 4 & $\langle (0,1;7,0,8,1),\allowbreak (1,0;15,0,0,1)\rangle$\\
113 & 4 & $\langle (0,1;7,1,8,1),\allowbreak (1,0;1,1,0,1)\rangle$\\
114 & 8 & $\langle (0,1;7,1,8,1),\allowbreak (1,0;7,0,0,1)\rangle$\\
115 & 4 & $\langle (0,1;7,1,8,1),\allowbreak (1,0;9,1,0,1)\rangle$\\
116 & 8 & $\langle (0,1;7,1,8,1),\allowbreak (1,0;15,0,0,1)\rangle$\\
117 & 2 & $\langle (0,1;15,0,8,1),\allowbreak (1,0;1,0,0,1)\rangle$\\
118 & 4 & $\langle (0,1;15,0,8,1),\allowbreak (1,0;7,0,0,1)\rangle$\\
119 & 4 & $\langle (0,1;15,0,8,1),\allowbreak (1,0;9,0,0,1)\rangle$\\
120 & 4 & $\langle (0,1;15,0,8,1),\allowbreak (1,0;15,0,0,1)\rangle$\\
\bottomrule\end{longtable}
\endgroup
\subsection{Order $32$, additive action $r=15$}
\begingroup\scriptsize
\begin{longtable}{r r p{0.76\textwidth}}
\toprule Class & $|\lambda(B)|$ & Affine generators\\\midrule\endhead
1 & 1 & $\langle (0,1;1,0,0,1),\allowbreak (1,0;1,0,0,1)\rangle$\\
2 & 2 & $\langle (0,1;1,0,0,1),\allowbreak (1,0;7,0,0,1)\rangle$\\
3 & 2 & $\langle (0,1;1,0,0,1),\allowbreak (1,0;9,0,0,1)\rangle$\\
4 & 2 & $\langle (0,1;1,0,0,1),\allowbreak (1,0;15,0,0,1)\rangle$\\
5 & 2 & $\langle (0,1;1,0,0,1),\allowbreak (1,0;7,0,2,1),\allowbreak (1,1;7,0,2,1)\rangle$\\
6 & 4 & $\langle (0,1;1,0,0,1),\allowbreak (1,0;7,0,2,1),\allowbreak (1,1;15,0,2,1)\rangle$\\
7 & 4 & $\langle (0,1;1,0,0,1),\allowbreak (1,0;7,0,2,1),\allowbreak (1,1;7,0,10,1)\rangle$\\
8 & 4 & $\langle (0,1;1,0,0,1),\allowbreak (1,0;7,0,2,1),\allowbreak (1,1;15,0,10,1)\rangle$\\
9 & 4 & $\langle (0,1;1,0,0,1),\allowbreak (1,0;15,0,2,1),\allowbreak (1,1;7,0,2,1)\rangle$\\
10 & 2 & $\langle (0,1;1,0,0,1),\allowbreak (1,0;15,0,2,1),\allowbreak (1,1;15,0,2,1)\rangle$\\
11 & 4 & $\langle (0,1;1,0,0,1),\allowbreak (1,0;15,0,2,1),\allowbreak (1,1;7,0,10,1)\rangle$\\
12 & 4 & $\langle (0,1;1,0,0,1),\allowbreak (1,0;15,0,2,1),\allowbreak (1,1;15,0,10,1)\rangle$\\
13 & 8 & $\langle (0,1;1,0,0,1),\allowbreak (1,0;1,0,6,1)\rangle$\\
14 & 8 & $\langle (0,1;1,0,0,1),\allowbreak (1,0;3,0,6,1),\allowbreak (1,1;7,0,2,1)\rangle$\\
15 & 8 & $\langle (0,1;1,0,0,1),\allowbreak (1,0;3,0,6,1),\allowbreak (1,1;15,0,2,1)\rangle$\\
16 & 8 & $\langle (0,1;1,0,0,1),\allowbreak (1,0;3,0,6,1),\allowbreak (1,1;7,0,10,1)\rangle$\\
17 & 8 & $\langle (0,1;1,0,0,1),\allowbreak (1,0;3,0,6,1),\allowbreak (1,1;15,0,10,1)\rangle$\\
18 & 8 & $\langle (0,1;1,0,0,1),\allowbreak (1,0;5,0,6,1)\rangle$\\
19 & 8 & $\langle (0,1;1,0,0,1),\allowbreak (1,0;7,0,6,1),\allowbreak (1,1;3,0,2,1)\rangle$\\
20 & 8 & $\langle (0,1;1,0,0,1),\allowbreak (1,0;7,0,6,1),\allowbreak (1,1;7,0,2,1)\rangle$\\
21 & 8 & $\langle (0,1;1,0,0,1),\allowbreak (1,0;7,0,6,1),\allowbreak (1,1;11,0,2,1)\rangle$\\
22 & 8 & $\langle (0,1;1,0,0,1),\allowbreak (1,0;7,0,6,1),\allowbreak (1,1;15,0,2,1)\rangle$\\
23 & 8 & $\langle (0,1;1,0,0,1),\allowbreak (1,0;7,0,6,1),\allowbreak (1,1;7,0,10,1)\rangle$\\
24 & 8 & $\langle (0,1;1,0,0,1),\allowbreak (1,0;7,0,6,1),\allowbreak (1,1;15,0,10,1)\rangle$\\
25 & 8 & $\langle (0,1;1,0,0,1),\allowbreak (1,0;9,0,6,1)\rangle$\\
26 & 8 & $\langle (0,1;1,0,0,1),\allowbreak (1,0;15,0,6,1),\allowbreak (1,1;7,0,2,1)\rangle$\\
27 & 8 & $\langle (0,1;1,0,0,1),\allowbreak (1,0;15,0,6,1),\allowbreak (1,1;15,0,2,1)\rangle$\\
28 & 8 & $\langle (0,1;1,0,0,1),\allowbreak (1,0;15,0,6,1),\allowbreak (1,1;15,0,10,1)\rangle$\\
29 & 2 & $\langle (0,1;1,0,0,1),\allowbreak (1,0;1,0,8,1)\rangle$\\
30 & 2 & $\langle (0,1;1,0,0,1),\allowbreak (1,0;9,0,8,1)\rangle$\\
31 & 8 & $\langle (0,1;1,0,0,1),\allowbreak (1,0;1,0,14,1)\rangle$\\
32 & 8 & $\langle (0,1;1,0,0,1),\allowbreak (1,0;3,0,14,1),\allowbreak (1,1;7,0,2,1)\rangle$\\
33 & 8 & $\langle (0,1;1,0,0,1),\allowbreak (1,0;3,0,14,1),\allowbreak (1,1;15,0,2,1)\rangle$\\
34 & 8 & $\langle (0,1;1,0,0,1),\allowbreak (1,0;5,0,14,1)\rangle$\\
35 & 8 & $\langle (0,1;1,0,0,1),\allowbreak (1,0;7,0,14,1),\allowbreak (1,1;7,0,2,1)\rangle$\\
36 & 8 & $\langle (0,1;1,0,0,1),\allowbreak (1,0;7,0,14,1),\allowbreak (1,1;15,0,2,1)\rangle$\\
37 & 8 & $\langle (0,1;1,0,0,1),\allowbreak (1,0;9,0,14,1)\rangle$\\
38 & 8 & $\langle (0,1;1,0,0,1),\allowbreak (1,0;15,0,14,1),\allowbreak (1,1;15,0,2,1)\rangle$\\
39 & 2 & $\langle (0,1;7,0,0,1),\allowbreak (1,0;1,0,0,1)\rangle$\\
40 & 16 & $\langle (0,1;7,0,0,1),\allowbreak (1,0;3,0,0,1),\allowbreak (2,0;5,0,8,1)\rangle$\\
41 & 16 & $\langle (0,1;7,0,0,1),\allowbreak (1,0;3,0,0,1),\allowbreak (2,0;13,0,8,1)\rangle$\\
42 & 8 & $\langle (0,1;7,0,0,1),\allowbreak (1,0;5,0,0,1)\rangle$\\
43 & 4 & $\langle (0,1;7,0,0,1),\allowbreak (1,0;9,0,0,1)\rangle$\\
44 & 4 & $\langle (0,1;7,0,0,1),\allowbreak (1,0;15,0,0,1),\allowbreak (2,0;1,0,0,1)\rangle$\\
45 & 16 & $\langle (0,1;7,0,0,1),\allowbreak (1,0;15,0,0,1),\allowbreak (2,0;1,0,4,1)\rangle$\\
46 & 16 & $\langle (0,1;7,0,0,1),\allowbreak (1,0;15,0,0,1),\allowbreak (2,0;9,0,4,1)\rangle$\\
47 & 8 & $\langle (0,1;7,0,0,1),\allowbreak (1,0;15,0,0,1),\allowbreak (2,0;1,0,8,1)\rangle$\\
48 & 8 & $\langle (0,1;7,0,0,1),\allowbreak (1,0;15,0,0,1),\allowbreak (2,0;9,0,8,1)\rangle$\\
49 & 16 & $\langle (0,1;7,0,0,1),\allowbreak (1,0;15,0,0,1),\allowbreak (2,0;1,0,12,1)\rangle$\\
50 & 16 & $\langle (0,1;7,0,0,1),\allowbreak (1,0;15,0,0,1),\allowbreak (2,0;9,0,12,1)\rangle$\\
51 & 16 & $\langle (0,1;7,0,0,1),\allowbreak (1,0;7,0,2,1)\rangle$\\
52 & 16 & $\langle (0,1;7,0,0,1),\allowbreak (1,0;15,0,2,1)\rangle$\\
53 & 16 & $\langle (0,1;7,0,0,1),\allowbreak (1,0;1,0,6,1)\rangle$\\
54 & 16 & $\langle (0,1;7,0,0,1),\allowbreak (1,0;9,0,6,1)\rangle$\\
55 & 4 & $\langle (0,1;7,0,0,1),\allowbreak (1,0;1,0,8,1)\rangle$\\
56 & 16 & $\langle (0,1;7,0,0,1),\allowbreak (1,0;3,0,8,1),\allowbreak (2,0;5,0,0,1)\rangle$\\
57 & 16 & $\langle (0,1;7,0,0,1),\allowbreak (1,0;3,0,8,1),\allowbreak (2,0;13,0,0,1)\rangle$\\
58 & 8 & $\langle (0,1;7,0,0,1),\allowbreak (1,0;5,0,8,1)\rangle$\\
59 & 4 & $\langle (0,1;7,0,0,1),\allowbreak (1,0;7,0,8,1),\allowbreak (2,0;1,0,0,1)\rangle$\\
60 & 8 & $\langle (0,1;7,0,0,1),\allowbreak (1,0;7,0,8,1),\allowbreak (2,0;9,0,0,1)\rangle$\\
61 & 4 & $\langle (0,1;7,0,0,1),\allowbreak (1,0;9,0,8,1)\rangle$\\
62 & 4 & $\langle (0,1;7,0,0,1),\allowbreak (1,0;15,0,8,1),\allowbreak (1,1;9,0,8,1),\allowbreak (2,0;1,0,0,1)\rangle$\\
63 & 16 & $\langle (0,1;7,0,0,1),\allowbreak (1,0;1,0,14,1)\rangle$\\
64 & 16 & $\langle (0,1;7,0,0,1),\allowbreak (1,0;9,0,14,1)\rangle$\\
65 & 2 & $\langle (0,1;9,0,0,1),\allowbreak (1,0;1,0,0,1)\rangle$\\
66 & 4 & $\langle (0,1;9,0,0,1),\allowbreak (1,0;7,0,0,1)\rangle$\\
67 & 4 & $\langle (0,1;9,0,0,1),\allowbreak (1,0;15,0,0,1)\rangle$\\
68 & 4 & $\langle (0,1;9,0,0,1),\allowbreak (1,0;7,0,2,1),\allowbreak (1,1;15,0,2,1)\rangle$\\
69 & 8 & $\langle (0,1;9,0,0,1),\allowbreak (1,0;7,0,2,1),\allowbreak (1,1;15,0,10,1)\rangle$\\
70 & 8 & $\langle (0,1;9,0,0,1),\allowbreak (1,0;15,0,2,1),\allowbreak (1,1;15,0,10,1)\rangle$\\
71 & 16 & $\langle (0,1;9,0,0,1),\allowbreak (1,0;1,0,6,1)\rangle$\\
72 & 16 & $\langle (0,1;9,0,0,1),\allowbreak (1,0;3,0,6,1),\allowbreak (1,1;7,0,2,1)\rangle$\\
73 & 16 & $\langle (0,1;9,0,0,1),\allowbreak (1,0;3,0,6,1),\allowbreak (1,1;15,0,2,1)\rangle$\\
74 & 16 & $\langle (0,1;9,0,0,1),\allowbreak (1,0;5,0,6,1)\rangle$\\
75 & 16 & $\langle (0,1;9,0,0,1),\allowbreak (1,0;7,0,6,1),\allowbreak (1,1;7,0,2,1)\rangle$\\
76 & 16 & $\langle (0,1;9,0,0,1),\allowbreak (1,0;7,0,6,1),\allowbreak (1,1;15,0,2,1)\rangle$\\
77 & 16 & $\langle (0,1;9,0,0,1),\allowbreak (1,0;7,0,6,1),\allowbreak (1,1;15,0,10,1)\rangle$\\
78 & 16 & $\langle (0,1;9,0,0,1),\allowbreak (1,0;9,0,6,1)\rangle$\\
79 & 4 & $\langle (0,1;9,0,0,1),\allowbreak (1,0;1,0,8,1)\rangle$\\
80 & 4 & $\langle (0,1;9,0,0,1),\allowbreak (1,0;9,0,8,1)\rangle$\\
81 & 16 & $\langle (0,1;9,0,0,1),\allowbreak (1,0;1,0,14,1)\rangle$\\
82 & 16 & $\langle (0,1;9,0,0,1),\allowbreak (1,0;3,0,14,1),\allowbreak (1,1;7,0,2,1)\rangle$\\
83 & 16 & $\langle (0,1;9,0,0,1),\allowbreak (1,0;3,0,14,1),\allowbreak (1,1;15,0,2,1)\rangle$\\
84 & 16 & $\langle (0,1;9,0,0,1),\allowbreak (1,0;5,0,14,1)\rangle$\\
85 & 16 & $\langle (0,1;9,0,0,1),\allowbreak (1,0;7,0,14,1),\allowbreak (1,1;7,0,2,1)\rangle$\\
86 & 16 & $\langle (0,1;9,0,0,1),\allowbreak (1,0;7,0,14,1),\allowbreak (1,1;15,0,2,1)\rangle$\\
87 & 16 & $\langle (0,1;9,0,0,1),\allowbreak (1,0;9,0,14,1)\rangle$\\
88 & 16 & $\langle (0,1;9,0,0,1),\allowbreak (1,0;15,0,14,1),\allowbreak (1,1;7,0,2,1)\rangle$\\
89 & 2 & $\langle (0,1;15,0,0,1),\allowbreak (1,0;1,0,0,1)\rangle$\\
90 & 8 & $\langle (0,1;15,0,0,1),\allowbreak (1,0;5,0,0,1)\rangle$\\
91 & 4 & $\langle (0,1;15,0,0,1),\allowbreak (1,0;7,0,0,1),\allowbreak (2,0;1,0,0,1)\rangle$\\
92 & 8 & $\langle (0,1;15,0,0,1),\allowbreak (1,0;7,0,0,1),\allowbreak (2,0;9,0,8,1)\rangle$\\
93 & 4 & $\langle (0,1;15,0,0,1),\allowbreak (1,0;9,0,0,1)\rangle$\\
94 & 16 & $\langle (0,1;15,0,0,1),\allowbreak (1,0;7,0,2,1)\rangle$\\
95 & 16 & $\langle (0,1;15,0,0,1),\allowbreak (1,0;15,0,2,1)\rangle$\\
96 & 16 & $\langle (0,1;15,0,0,1),\allowbreak (1,0;1,0,6,1)\rangle$\\
97 & 4 & $\langle (0,1;15,0,0,1),\allowbreak (1,0;1,0,8,1)\rangle$\\
98 & 8 & $\langle (0,1;15,0,0,1),\allowbreak (1,0;5,0,8,1)\rangle$\\
99 & 4 & $\langle (0,1;15,0,0,1),\allowbreak (1,0;9,0,8,1)\rangle$\\
100 & 4 & $\langle (0,1;15,0,0,1),\allowbreak (1,0;15,0,8,1),\allowbreak (2,0;1,0,0,1)\rangle$\\
101 & 16 & $\langle (0,1;15,0,0,1),\allowbreak (1,0;1,0,14,1)\rangle$\\
102 & 16 & $\langle (0,1;15,0,0,1),\allowbreak (1,0;9,0,14,1)\rangle$\\
103 & 16 & $\langle (0,1;1,0,1,1)\rangle$\\
104 & 8 & $\langle (0,1;3,0,1,1)\rangle$\\
105 & 16 & $\langle (0,1;5,0,1,1)\rangle$\\
106 & 4 & $\langle (0,1;7,0,1,1)\rangle$\\
107 & 16 & $\langle (0,1;9,0,1,1)\rangle$\\
108 & 2 & $\langle (0,1;15,0,1,1)\rangle$\\
109 & 16 & $\langle (0,1;1,0,2,1),\allowbreak (1,0;15,0,4,1)\rangle$\\
110 & 16 & $\langle (0,1;1,0,2,1),\allowbreak (1,0;7,0,12,1)\rangle$\\
111 & 4 & $\langle (0,1;7,0,2,1),\allowbreak (1,0;15,0,2,1)\rangle$\\
112 & 4 & $\langle (0,1;7,0,2,1),\allowbreak (1,0;7,0,10,1)\rangle$\\
113 & 16 & $\langle (0,1;9,0,2,1),\allowbreak (1,0;7,0,4,1)\rangle$\\
114 & 16 & $\langle (0,1;9,0,2,1),\allowbreak (1,0;15,0,12,1)\rangle$\\
115 & 4 & $\langle (0,1;15,0,2,1),\allowbreak (1,0;7,0,2,1)\rangle$\\
116 & 4 & $\langle (0,1;15,0,2,1),\allowbreak (1,0;15,0,10,1)\rangle$\\
117 & 2 & $\langle (0,1;1,0,8,1),\allowbreak (1,0;1,0,0,1)\rangle$\\
118 & 4 & $\langle (0,1;1,0,8,1),\allowbreak (1,0;9,0,8,1)\rangle$\\
119 & 16 & $\langle (0,1;7,0,8,1),\allowbreak (1,0;1,0,6,1)\rangle$\\
120 & 16 & $\langle (0,1;7,0,8,1),\allowbreak (1,0;9,0,14,1)\rangle$\\
121 & 4 & $\langle (0,1;9,0,8,1),\allowbreak (1,0;1,0,8,1)\rangle$\\
122 & 16 & $\langle (0,1;15,0,8,1),\allowbreak (1,0;1,0,14,1)\rangle$\\
\bottomrule\end{longtable}
\endgroup
\subsection{Exact order-$32$ verification program}
\begin{lstlisting}[language=Python]
import numpy as np,json,time
from itertools import product
from pathlib import Path
for n in (4,):
 p=2;M=2**n;N=M*p
 for r in (1,7,9,15):
  start=time.monotonic();coords=list(product(range(M),range(p)))
  add=np.array([[((i+pow(r,j,M)*k)%M)*p+(j+l)%p for k,l in coords] for i,j in coords],dtype=np.int16)
  inva=np.array([np.flatnonzero(add[x]==0)[0] for x in range(N)])
  def power(x,k):
   y=0
   for _ in range(k):y=int(add[y,x])
   return y
  aps=[]
  for u,v,w,z in product(range(M),range(p),range(M),range(p)):
   if (u*z-v*w)%p==0:continue
   x=u*p+v;y=w*p+z
   if power(x,M) or power(y,p):continue
   if int(add[add[y,x],inva[y]])!=power(x,r):continue
   perm=tuple(int(add[power(x,i),power(y,j)]) for i,j in coords)
   aps.append(perm)
  ident=tuple(range(N));aps=[ident]+sorted(set(aps)-{ident});aut=np.array(aps,dtype=np.int16);sn=len(aut);G=N*sn
  lookup={tuple(x):i for i,x in enumerate(aut)}
  smul=np.array([[lookup[tuple(aut[a][aut[b]])] for b in range(sn)] for a in range(sn)],dtype=np.int16)
  allg=np.arange(G);yt=allg//sn;ya=allg%sn;mul=np.empty((G,G),dtype=np.int16)
  for x in range(G):
   t,a=divmod(x,sn);mul[x]=add[t,aut[a][yt]]*sn+smul[a,ya]
  inv=np.array([np.flatnonzero(mul[x]==0)[0] for x in range(G)],dtype=np.int16)
  gp=mul[allg,allg]
  autos=[]
  for perm in aut:
   pinv=np.argsort(perm);sp=np.array([lookup[tuple(perm[aut[a][pinv]])] for a in range(sn)],dtype=np.int16)
   autos.append(perm[yt]*sn+sp[ya])
  autos=np.array(autos,dtype=np.int16)
  def canonical(H):return min(map(tuple,np.sort(autos[:,np.array(H)],axis=1).tolist()))
  level={(0,)};levels=[]
  for k in range(1,n+2):
   nxt=set();raw=set()
   for H in level:
    hs=np.array(H,dtype=np.int16);hset=set(H)
    for g in range(1,G):
     if g in hset or int(gp[g]) not in hset:continue
     if set(map(int,mul[mul[g,hs],inv[g]]))!=hset:continue
     K=np.concatenate((hs,mul[hs,g]))
     if len(set(map(int,K//sn)))!=2*len(H):continue
     key=tuple(sorted(map(int,K)))
     if key in raw:continue
     raw.add(key);nxt.add(canonical(key))
   level=nxt;levels.append(len(level))
  def gen(H):
   hs={0};gs=[]
   for g in H:
    if g in hs:continue
    gs.append(g);stack=list(hs)
    while stack:
     x=stack.pop()
     for a in gs:
      y=int(mul[x,a])
      if y not in hs:hs.add(y);stack.append(y)
    if len(hs)==len(H):break
   return gs
  for H in level:
   hs=np.array(H,dtype=np.int16)
   assert len(H)==N and len({g//sn for g in H})==N
   assert set(map(int,mul[np.ix_(hs,hs)].ravel()))==set(H)
   assert canonical(H)==H
  result=[]
  for H in sorted(level):
   gens=[]
   for g in gen(H):
    t,a=divmod(g,sn);pa=int(aut[a][p]);pb=int(aut[a][1]);u,v=coords[pa];w,z=coords[pb]
    gens.append(list(coords[t])+[u,v,w,z])
   result.append({'generators':gens,'lambda_order':len({g%sn for g in H}),'subgroup':list(H)})
  assert len(result)=={1:120,7:224,9:120,15:122}[r]
  out={'p':2,'n':n,'r':r,'automorphism_order':sn,'levels':levels,'classes':result}
  Path(f'binary_n{n}_r{r}.json').write_text(json.dumps(out,indent=2))
  print('n,r=',n,r,'Aut',sn,'levels',levels,'classes',len(result),'sec',round(time.monotonic()-start,3),flush=True)
\end{lstlisting}

\section{The exhaustive cyclic restrictions in binary higher order}
Rump uses right-brace conventions; reversing the circle operation gives left braces, preserves brace isomorphism classes, and replaces the multiplicative group by its isomorphic opposite. We use the following known classification input in that equivalent convention: a finite primary cyclic brace which is not bicyclic has a cyclic subgroup of index two in its multiplicative group, and is uniquely determined, up to brace isomorphism, by that multiplicative group. This is the primary cyclic classification of \cite[Section 7]{RumpCyclic2007}; the statement is also explicitly given as Theorem 2 in the author's lecture notes \cite[p.~17]{KievRump}. Here bicyclic means that both its additive and multiplicative groups are cyclic. The following coordinate version identifies each type; thus the cited theorem is used for exhaustiveness, not as an unsupported identification of our formulas.

\begin{theorem}\label{binary-cyclic-restrictions-exhaustive}
Let $n\geq4$, $M=2^n$ and $P=M/2$. Every brace with additive group $\mathbb Z/M\mathbb Z$ is isomorphic to exactly one of the following $n+4$ braces, whose circle law is $i\diamond k=i+u_i k$:
\begin{align*}
R_s:\quad&u_i=1+2^s i,&&1\leq s\leq n;\\
A:\quad&u_i=1+2i+P\binom i2;\\
B:\quad&u_i=(P-1)^{i\bmod2};\\
C:\quad&u_i=(-1)^i+P\binom{i+1}{2};\\
D:\quad&u_i=(-1)^i.
\end{align*}
The multiplicative group is cyclic for $R_s$ with $s\geq2$. The five remaining groups are, respectively,
\[
R_1:\ C_P\times C_2,\qquad
A:\ M_M,\qquad B:\ Q_M,\qquad C:\ SD_M,\qquad D:\ D_M,
\]
where the subscript records the group order and $M_M$ is the nonabelian modular group of order $M$.
\end{theorem}
\begin{proof}
All formulas take odd values, and each satisfies $u_{i+u_i k}=u_i u_k$. For $R_s$ this is the ring calculation. For $B,D$ it follows from parity and $(P-1)^2=1$. For $A$, put $F(i)=\binom i2\bmod2$. Modulo four, $i+u_i k=i+k+2ik$, and
$F(i+k+2ik)=F(i)+F(k)$: the extra $ik$ from the usual binomial addition formula is canceled by the shift $2ik$. This verifies the required identity after expanding its terms not multiplied by $P$. For $C$, put $G(i)=\binom{i+1}{2}\bmod2$. The four values are $0,1,1,0$, and direct substitution of the four residue classes gives
$G(i+(-1)^i k)=G(i)+G(k)$. This verifies its identity as well. Thus every displayed law is a brace.

We first classify the bicyclic case without invoking the quoted result. A regular cyclic subgroup of $\Hol(\mathbb Z/M\mathbb Z)$ has a generator with an odd translation coordinate; otherwise its orbit cannot cover odd elements. Rescale that coordinate to one, so the generator is $(1,u)$ with $u$ odd. Its translations are $S_u(m)=1+u+\cdots+u^{m-1}$. If $u=3$ modulo four, its even powers have translation zero modulo four and its odd powers have translation one modulo four, so it is not regular. If $u=1$ modulo four, the geometric-sum valuation identity gives $v_2(S_u(m))=v_2(m)$, and $S_u$ is a permutation modulo $M$. At $i=S_u(m)$ its automorphism coordinate is
$u^m=1+(u-1)i$. Thus every bicyclic brace has $u_i=1+di$ with $4\mid d$. Additive rescaling identifies two such parameters exactly when they have the same $2$-adic valuation; the distinct representatives are $d=2^s$, $2\leq s\leq n$, with $d=2^n$ denoting zero modulo $M$. This gives $n-1$ classes.

For the nonbicyclic group identifications, $R_1$ is the commutative radical ring with product $2ik$. The map $i\mapsto1+2i$ identifies its multiplicative group with the odd units modulo $2M$, hence with $C_P\times C_2$.

For $B$, let $a=2$ and $b=1$. The even subgroup is cyclic of order $P$, while $b^2=P=a^{P/2}$ and $bab^{-1}=a^{-1}$. Thus its group is generalized quaternion. For $D$, the same choices give $b^2=0$ and inversion of $a$, so the group is dihedral.

For $C$, the even subgroup is again the ordinary cyclic group generated by $a=2$. Choose $b=3$; its square is zero. Computing $b\diamond a=1$ and
$a^k\diamond b=2k+3+Pk$ gives
$bab^{-1}=a^{-1+P/2}$. Hence its group is semidihedral.

For $A$, the element $1$ has order $P$: its square is the affine element with translation $4$ and scalar $9$, which has order $M/4$. Thus its multiplicative group has a cyclic subgroup of index two. The lambda-kernel is precisely $\{0,P\}$: the equation
$2i+P\binom i2=0$ first implies $i=0$ modulo $P/2$, and then the binomial term vanishes because $P/2$ is divisible by four. Since the scalar automorphisms commute, the multiplicative commutator subgroup is contained in this kernel. The products $1\diamond2=7$ and $2\diamond1=7+P$ differ, so the commutator subgroup has order two. Among the nonabelian groups of order $M\geq16$ with a cyclic subgroup of index two, this identifies the modular group: the dihedral, quaternion and semidihedral types have commutator subgroup of order $M/4\geq4$.

The five nonbicyclic groups just obtained are pairwise nonisomorphic. Rump's quoted theorem proves that there are no further nonbicyclic brace types and that each of these five is unique. The bicyclic classes were already classified and distinguished above. This proves the complete $n+4$ list.
\end{proof}


\section{All dihedral and semidihedral structures with trivial cyclic restriction}
The hypothesis in this section is that the ideal $C=\langle a\rangle$ is a trivial brace, meaning that its two operations coincide. It is weaker than $C\subseteq\ker\lambda$: its elements may still act nontrivially on the other additive coset. The resulting branch is evaluated uniformly for every $n\geq4$.

\begin{theorem}\label{binary-trivial-restriction}
Let $M=2^n$, $P=M/2$, $n\geq4$, and $r=-1$ or $r=-1+P$. Use the additive group $A_r$ and $W_r$ of Lemma~\ref{binary-characteristic-ideal}. Every skew left brace whose restriction to $C=\langle a\rangle$ is trivial is given by parameters
\[
q,v\in\{1,-1,1+P,-1+P\},\quad z\in W_r,\quad(q+v)z=0\pmod M.
\]
Define
\[
U_{i,0}=1,\quad V_{i,0}=(q-1)i,\qquad
U_{i,1}=v,\quad V_{i,1}=z+(1-q)i.
\]
The multiplication is
\begin{equation}\label{binary-trivial-restriction-law}
(i,j)\circ(k,l)=\bigl(i+r^j(U_{i,j}k+V_{i,j}l),j+l\bigr).
\end{equation}
Two parameter choices are isomorphic if and only if $q'=q$, $v'=v$, and
\begin{equation}\label{binary-trivial-restriction-equivalence}
z'=s z+(q-v)t
\end{equation}
for some odd $s$ and $t\in W_r$.

For an evaluated list, put $e=0$ in the dihedral case and $e=1$ in the semidihedral case. For each fixed pair $(q,v)$ define, with valuations capped at $n$ and $\operatorname{val}_2(0)=n$,
\[
a=\max\{e,n-\operatorname{val}_2(q+v)\},\qquad
b=\min\{n,e+\operatorname{val}_2(q-v)\}.
\]
Take exactly the following representatives:
\begin{equation}\label{binary-trivial-restriction-z-reps}
z=0,\quad 2^a,2^{a+1},\ldots,2^{b-1}.
\end{equation}
When $a=b$, only $z=0$ is taken. These give exactly $24$ dihedral classes and $32$ semidihedral classes, with no isomorphism repetitions, independently of $n$.
\end{theorem}
\begin{proof}
Triviality of the restriction means exactly $u_i=1$ in Theorem~\ref{binary-extension-data}; it does not require $w_i=0$. The cocycle equation then says $w_{i+k}=w_i+w_k$, so $w_i=d i$ for some $d\in W_r$. The conjugation equation becomes
\[
d\bigl(r(1+d)-1\bigr)=0\pmod M.
\]
For $r=-1$, this is $d(d+2)=0$. In particular $d$ is even, since an odd $d$ would give an odd product. For $r=-1+P$, $d$ is already even because $d\in W_r$, and $Pd=0$; the same equation again reduces to $d(d+2)=0$. Thus $q=1+d$ satisfies $q^2=1$, giving precisely the four displayed roots. Conversely every such $d=q-1$ lies in $W_r$ and satisfies the conjugation equation.

The square equations in Theorem~\ref{binary-extension-data} are $v^2=1$ and
$rdz=(1+v)z$. Since $rd=-d$, the latter equation is precisely $(q+v)z=0$. The outside lambda-coordinate there is
$z+vd(rv^{-1}i)=z+rd i=z+(1-q)i$, proving the formula and existence of every listed structure. This also establishes exhaustiveness under the stated restriction.

For isomorphisms, \eqref{binary-equivalence-inside} gives
$d'si=sdi$ for every $i$, hence $d'=d$ and $q'=q$. Equation \eqref{binary-equivalence-outside} gives $v'=v$ and
$z'+rdt=sz+(1-v)t$. Since $rd=1-q$, this is \eqref{binary-trivial-restriction-equivalence}. Conversely those equalities suffice by the extension theorem.

For each fixed $(q,v)$, the admissible values form the additive subgroup
\[
A=\operatorname{Ann}(q+v)\cap W_r=2^a\mathbb Z/M\mathbb Z.
\]
The allowed translations of $z$ form
\[
B=(q-v)W_r=2^b\mathbb Z/M\mathbb Z.
\]
Here $B\subseteq A$, since $(q+v)(q-v)=q^2-v^2=0$, and consequently $a\leq b$. Equivalence is multiplication by odd units on the quotient $A/B$. The odd units act transitively on elements of each fixed nonzero two-adic valuation, and preserve that valuation. Thus the zero coset and the powers $2^a,\ldots,2^{b-1}$ give exactly one representative of every orbit. This proves \eqref{binary-trivial-restriction-z-reps} and its uniqueness.

For clarity, in the root order $(1,-1,1+P,-1+P)$, the numbers $b-a+1$ for the sixteen parameter pairs in the dihedral case form the matrix
\[
\begin{pmatrix}
2&2&1&1\\
2&2&1&1\\
1&1&2&2\\
1&1&2&2
\end{pmatrix}.
\]
Their sum is $24$. In the semidihedral case every entry is $2$, and the sum is $32$. These computations use only the valuations of sums and differences of the four roots, valid for every $n\geq4$. This completes the classification within the trivial cyclic restriction branch.
\end{proof}

\begin{remark}
The six and eight classes of Theorem~\ref{binary-six-eight} are exactly the row $q=1$ of this larger classification. Thus the present theorem adds eighteen dihedral and twenty-four semidihedral classes and evaluates all structures with trivial brace restriction on $C$. It does not evaluate the extensions where the cyclic restriction is a nontrivial cyclic additive brace, nor does it treat the abelian and modular additive types.
\end{remark}

\section{The entire branch with cyclic multiplicative restriction}
The following theorem completes, for the dihedral and semidihedral additive types, every structure whose characteristic cyclic additive ideal also has cyclic multiplicative group. This is a branch theorem, not a classification of the other cyclic restrictions or of the abelian and modular additive types.

\begin{theorem}\label{binary-cocyclic-restriction}
Let $M=2^n$, $P=M/2$, $n\geq4$, and $r=-1$ or $r=-1+P$. Suppose the multiplicative group of $C=\langle a\rangle$ is cyclic. The structures with trivial restriction to $C$ are precisely Theorem~\ref{binary-trivial-restriction}. Every remaining structure has a unique restriction parameter $d=2^k$, $2\leq k\leq n-1$.

For such $d$, all structures are obtained from
\[
e\in\{0,2,P,P+2\},\quad v\text{ odd},\quad z\in W_r,
\]
subject to
\begin{equation}\label{binary-cocyclic-conditions}
de=ez=0,\qquad v^2=1-dz\pmod M.
\end{equation}
Put $t=e/v-1-v$ modulo $M$ and define
\[
(U_{i,0},V_{i,0})=(1+di,ti),\qquad
(U_{i,1},V_{i,1})=(v-di,z-ti).
\]
The product is
\begin{equation}\label{binary-cocyclic-law}
(i,j)\circ(k,l)=\bigl(i+r^j(U_{i,j}k+V_{i,j}l),j+l\bigr).
\end{equation}
Here $t$ is even and therefore lies in $W_r$ in both additive types.

The following lists evaluate all isomorphisms and give no repetitions. Write $L=M/d$ and let $z_0$ be the least residue of $(1-v_0^2)/d$ modulo $L$.
\begin{enumerate}
\item If $2\leq k\leq n-2$ and $r=-1$, take $v_0$ to be each least odd root of unity modulo $d$. If $z_0$ is odd, take only $e=0,z=z_0$. If $z_0$ is even, take $e=0$ or $P$, and for each choice take $z=z_0$ or $z_0+L$.
\item If $2\leq k\leq n-2$ and $r=-1+P$, take $v_0$ to be each least odd root of unity modulo $2d$. Then $z_0$ is even. Take $e=0$ or $P$, and $z=z_0$ or $z_0+L$ for each choice.
\item If $k=n-1$ and $r=-1$, take $v_0$ to be each least odd root of unity modulo $P$ and put $\eta=(1-v_0^2)/P$ modulo two. If $\eta=1$, take only $(e,z)=(0,1)$. If $\eta=0$, take $e=0$ or $P$ with $z=0$ or $2$, and take $e=2$ or $P+2$ with $z=0$ or $P$.
\item If $k=n-1$ and $r=-1+P$, take $v_0$ to be each odd root of unity modulo $M$. Take $e=0$ or $P$ with $z=0$ or $2$, and take $e=2$ or $P+2$ with $z=0$ or $P$.
\end{enumerate}
In these lists use $v=v_0$. The roots are completely explicit: modulo four they are $1,3$, and modulo $2^h$, $h\geq3$, they are
\[
1,\quad 2^h-1,\quad 1+2^{h-1},\quad 2^{h-1}-1.
\]

For the dihedral additive group there are eight classes at $k=2$ when $k\leq n-2$, ten at each $3\leq k\leq n-2$, eighteen at $k=n-1$, and twenty-four with trivial cyclic restriction. Thus this entire branch has exactly
\[
\boxed{10n+10}
\]
classes. For the semidihedral additive group there are sixteen classes at each $2\leq k\leq n-2$, thirty-two at $k=n-1$, and thirty-two with trivial cyclic restriction, giving
\[
\boxed{16n+16}
\]
classes.
\end{theorem}

\begin{proof}
We first justify that the stated restriction forms are exhaustive, without assuming a classification of all cyclic additive braces. A multiplicative generator of $C$ has odd additive coordinate: powers of an affine element with even translation and odd scalar can have only even translation. Change the additive generator so that a multiplicative generator is above the additive element $1$. Let its scalar automorphism be $\rho$. Its $m$th affine power has translation
$s_\rho(m)=1+\rho+\cdots+\rho^{m-1}$. If $\rho\equiv3\pmod4$, then $s_\rho(M/2)=0$ modulo $M$, by the two-adic binomial valuation of $\rho^{M/2}-1$; this contradicts a regular cycle of length $M$. Hence $\rho\equiv1\pmod4$. Conversely $s_\rho$ is a permutation modulo $M$ for such a scalar, since $\operatorname{val}_2(s_\rho(m))=\operatorname{val}_2(m)$. As
$\rho^m=1+(\rho-1)s_\rho(m)$, the scalar restriction is $u_i=1+di$, with $4\mid d$. The shift cocycle is $w_{s_\rho(m)}=w_1s_\rho(m)$, so $w_i=ti$. By an odd additive rescaling, $d$ is either zero or exactly $2^k$, $2\leq k\leq n-1$. Distinct valuations of $d$ are not isomorphic. The case $d=0$ was evaluated in Theorem~\ref{binary-trivial-restriction}.

Fix $d=2^k\neq0$. Insert $u_i=1+di,w_i=ti$ in Theorem~\ref{binary-extension-data}. The conjugation permutation of the cyclic restriction is multiplication by
$A=rv(1+t)+dz$. It must be a permutation, so $t$ is even. Put $\delta=1+r$, which is zero or $P$. Then $rt=-t$, $rd=-d$, and $\delta t=\delta d=0$. The square equation becomes $v^2=1-dz$, and its shift equation becomes $(t+1+v)z=0$. Put
$e=v(t+1+v)$. It follows that $ez=0$, and
$A=1+\delta-e$.
The scalar conjugation equation is $d(A-1)=0$, equivalently $de=0$. The shift conjugation equation is
$t(A-v)+dz=0$; substituting the preceding identities reduces it to
$e(2-e)=0$. The four solutions are precisely $e=0,2,P,P+2$. Conversely these identities reverse the calculation, so \eqref{binary-cocyclic-conditions} is sufficient. Also $t=e/v-1-v$ is even, so all automorphism shifts are allowed. The outside coordinate formulas of the extension theorem simplify to those in \eqref{binary-cocyclic-law}.

We compute the exact isomorphism action. For normalized $d$, an additive automorphism $\alpha(S,T)$ preserves the cyclic restriction exactly when
\[
S\text{ is odd},\quad d(S-1)=0,\quad T\in W_r.
\]
The extension equivalence then gives
\begin{equation}\label{binary-cocyclic-orbit}
 v'=v+dT,\quad e'=e,\quad
 z'=Sz+(a-v-v')T,\qquad a=e/v=e/v'.
\end{equation}
For completeness, its inside shift equation is $t'=t-dT/S=t-dT$; therefore $t'+v'=t+v$ and $a$ is unchanged. The relation $de=0$ ensures that $e/v'=e/v$. This proves the action and its sufficiency.

For the dihedral case, $dW_r=d\mathbb Z/M\mathbb Z$, so choose the unique $v_0$ in its residue class modulo $d$. The equation $v^2=1-dz$ makes this residue a root of unity modulo $d$. For the semidihedral case, $dW_r=2d\mathbb Z/M\mathbb Z$ and $z$ is even, so choose the unique residue $v_0$ modulo $2d$, a root of unity there. Every such normalization is permitted by \eqref{binary-cocyclic-orbit}. The admissible normalized values of $z$ are congruent to $z_0=(1-v_0^2)/d$ modulo $L=M/d$.

After normalization, the remaining changes have
\[
T\in L\mathbb Z/M\mathbb Z,\qquad S\in1+L\mathbb Z/M\mathbb Z.
\]
Here $L$ is even, so the displayed $T$ automatically lies in $W_r$ for either type. The action on $z$ is multiplication by $S$ and translation by multiples of
$L(e/v_0-2v_0)$.
If $k\leq n-2$, the equation $de=0$ excludes $e=2,P+2$. For $e=0$ or $P$, $e/v_0-2v_0$ has two-adic valuation one. Thus the translation subgroup is exactly $2L\mathbb Z/M\mathbb Z$. If $z_0$ is odd, the allowed multiplications also move through every residue congruent to $z_0$ modulo $L$, giving one orbit; $ez=0$ then excludes $e=P$. If $z_0$ is even, multiplication preserves the residue modulo $2L$ and the translations are transitive on each of the two such fibers. They are represented by $z_0,z_0+L$. This proves the two interior lists, including uniqueness.

At $k=n-1$, $L=2$. For the dihedral type, $v_0$ is a root modulo $P$ and $z\equiv\eta$ modulo two. When $e=0$ or $P$, the same residual translation subgroup is $4\mathbb Z/M\mathbb Z$. Thus odd $z$ give a single orbit, while even $z$ give the two orbits represented by zero and two. Odd $z$ are allowed only for $e=0$. For $e=2$ or $P+2$, the condition $ez=0$ restricts $z$ to zero or $P$, and the residual translation subgroup is zero: indeed $2(e/v_0-2v_0)=0$ modulo $M$. Odd units fix both zero and $P$. This proves the dihedral boundary list. In the semidihedral type $v_0$ is already a root modulo $M$, so $\eta=0$ always; the same argument gives its boundary list.

It remains to count these disjoint forms. Modulo four both roots give even $z_0$, so the dihedral interior at $k=2$ gives eight classes. For $k\geq3$, of the four roots modulo $d$, exactly two give even $z_0$ and two odd; the counts are $2\cdot4+2\cdot1=10$. In the semidihedral interior all four roots modulo $2d$ give even $z_0$, yielding $4\cdot4=16$. At the dihedral boundary two roots have $\eta=0$ and two $\eta=1$, giving $2\cdot8+2\cdot1=18$. The semidihedral boundary gives $4\cdot8=32$. Adding the twenty-four or thirty-two trivial-restriction forms proves the totals $10n+10$ and $16n+16$. All normalizations have been accompanied by their stabilizer action, so the parameter lists have no repetitions.
\end{proof}

\section{The complete binary branch with cyclic restriction $i\diamond k=i+k+2ik$}
Let $n\geq5$, $M=2^n$, $P=M/2$, and let $r=-1$ or $r=-1+P$. Keep the characteristic cyclic ideal $C=\langle a\rangle$ and the notation $W_r$ of Theorem~\ref{binary-extension-data}.

\begin{theorem}\label{binary-ring-one-complete}
Suppose the restriction of the brace to $C$ has, in the chosen additive generator, the operation
\[
i\diamond k=i+k+2ik\pmod M.
\]
Then there are exactly eight isomorphism classes when $r=-1$ and exactly sixteen when $r=-1+P$.
A complete nonredundant list is obtained as follows. Choose independent bits
\[
\delta,\eta,\xi\in\{0,1\},\qquad z=\xi P.
\]
For $r=-1$ put $v=1$. For $r=-1+P$ take either $v=1$ or $v=-1$. Set
\[
t=-v-1+P\delta,\qquad
u_i=1+2i,\qquad w_i=ti+P\eta\binom i2\pmod M.
\]
Use these data in the explicit multiplication of Theorem~\ref{binary-extension-data}; equivalently,
\[
(U_{i,0},V_{i,0})=(1+2i,w_i),\qquad
(U_{i,1},V_{i,1})=
\bigl(v(1+2rv^{-1}i),z+vw_{rv^{-1}i}\bigr),
\]
\[
(i,j)\circ(k,l)=\bigl(i+r^j(U_{i,j}k+V_{i,j}l),j+l\bigr).
\]
All binomial coefficients are ordinary integer binomial coefficients, reduced only after evaluation. Every brace satisfying the stated restriction is represented exactly once.
\end{theorem}

\begin{proof}
We first determine every possible cocycle in the extension theorem. In the multiplicative group of $C$, the map $i\mapsto1+2i$ identifies $C$ with the odd units modulo $2M$. The element $a_0=1$ has order $M/2$ and maps to $3$, while $b_0=-1$ has order two and maps to $-1$. These generate a direct product: powers of $3$ modulo eight are $1,3$, whereas $-1$ is $7$ modulo eight. Thus every element has a unique form $a_0^m\diamond b_0^e$, with $0\leq m<M/2$, $e\in\{0,1\}$.

Write $t=w_1$ and $s=w_{-1}$. The cocycle condition along powers of $a_0$ gives $w_{a_0^m}=t(3^m-1)/2$. Its order relation imposes no condition, since $(3^{M/2}-1)/2$ is divisible by $M$. The order-two relation for $b_0$ also imposes none, because $u_{-1}=-1$. The commuting relation gives
\[
t+3s=s-t,\qquad 2(t+s)=0\pmod M.
\]
Consequently $s=-t+P\eta$ for a unique bit $\eta$. The sign $e$ in the above direct-product decomposition is the function $\binom i2\bmod2$: the unit $1+2i$ lies in $\langle3\rangle$ precisely when $i=0,1$ modulo four. It follows that every cocycle, and only such a cocycle, has the form
\begin{equation}\label{binary-R1-cocycle}
w_i=ti+P\eta\binom i2,
\qquad t\in W_r,\quad\eta\in\{0,1\}.
\end{equation}

We now solve all the remaining extension equations. Write $r=-1+\sigma P$, where $\sigma\in\{0,1\}$. The outside square condition on $u$ gives
\begin{equation}\label{binary-R1-square}
v^2=1+2rz=1-2z\pmod M.
\end{equation}
Since the square of an odd integer is one modulo eight, this forces $z=0$ modulo four.
For the conjugation argument in Theorem~\ref{binary-extension-data}, substitution of \eqref{binary-R1-cocycle} gives
\[
T_i=A i+P\eta\binom i2,
\quad A=rv(1+t)+2z;
\]
the omitted constant $(1+r)z$ is zero by $z\in W_r$. The equation $u_{T_i}=u_i$ is equivalent to $A=1$ modulo $P$, and its reduction modulo two forces $t$ even. Because $P$ is divisible by four, $T_i=i$ modulo $P$ then implies
$\binom{T_i}{2}=\binom i2$ modulo two. Hence $w_{T_i}=w_i$. The remaining conjugation condition therefore becomes
\[
(v-1)t=2z\pmod M.
\]
Using $t$ even and the expression for $A$, this implies
$A=-(v+t)+\sigma P$, and $A=1$ modulo $P$ is exactly
\begin{equation}\label{binary-R1-t}
t=-v-1+P\delta
\end{equation}
for a unique bit $\delta$.
Conversely, \eqref{binary-R1-square} and \eqref{binary-R1-t} imply the conjugation equations: indeed,
$(v-1)t=1-v^2=2z$, because $P(v-1)=0$ modulo $M$.
The square condition on $w$ becomes
\[
P\delta z=P\eta\binom{z+1}{2}\pmod M.
\]
Both sides vanish because $z$ is divisible by four. Thus all extension data have been solved: $v$ is any odd unit, $z$ is either lift of $(1-v^2)/2$ modulo $P$, and $\delta,\eta$ are arbitrary bits. All these solutions are permitted in both additive types, since $t$ is even and $z$ is divisible by four.

It remains to evaluate isomorphisms exactly. An additive automorphism preserving the displayed cyclic restriction has the form $\alpha(S,T)$ with
\[
S=1\text{ or }1+P,\qquad T\in W_r.
\]
Indeed, $u'_{Si}=u_i$ says $2(S-1)=0$. In the cocycle equation, $S=1$ modulo four and $t,t'$ even, so the inside isomorphism condition is equivalent to
\[
t'=t-2T,\qquad\eta'=\eta.
\]
The first outside condition gives $v'=v+2T$; therefore \eqref{binary-R1-t} proves $\delta'=\delta$. The remaining outside equation is
\begin{equation}\label{binary-R1-orbit}
z'=z-(v+v')T+P\delta T
-P\eta\binom{r(v')^{-1}T}{2}\pmod M.
\end{equation}
Here multiplication of $z$ by $S$ has disappeared because $z$ is even.

For the dihedral type, $T$ may be any residue. Choose $T$ so that $v'=1$. Then \eqref{binary-R1-square} forces $z'=0$ or $P$. For the semidihedral type, $T$ must be even, so $v$ modulo four is invariant. Choose $v'=1$ or $-1$ according as $v=1$ or $3$ modulo four. Again $z'=0$ or $P$.
These normalizations prove existence of every displayed representative. To prove uniqueness, the bits $\delta,\eta$ are already invariants. In the semidihedral type the two normalized $v$ values are distinct modulo four and cannot be equivalent. A transformation preserving a normalized $v$ has $2T=0$ modulo $M$, so $T=0$ or $P$. For $T=P$, every correction in \eqref{binary-R1-orbit} vanishes: $2vP=0$, $P^2=0$, and $\binom{r v^{-1}P}{2}=0$ modulo two because $P$ is divisible by four. Thus $z$ is unchanged as well. The representatives are therefore pairwise nonisomorphic. Their numbers are $2^3=8$ and $2\cdot2^3=16$.
\end{proof}

\section{A second evaluated cyclic restriction in the binary extension theorem}
This section evaluates one entire nontrivial cyclic restriction, without extrapolation from finite counts. Let $n\geq4$, $M=2^n$, $P=M/2$, $r\in\{-1,-1+P\}$, and use the extension notation of Theorem~\ref{binary-extension-data}. Put
\[
\chi(i)=\binom i2\pmod2,\qquad
u_i=1+2i+P\chi(i)\pmod M.
\]
In the remainder of this section the symbol $u_i$ denotes this fixed function $\nu_i$.

\begin{theorem}\label{binary-gammaA}
Among all solutions of the binary extension theorem with
\[
u_i=1+2i+P\chi(i),
\]
the entire nonredundant family is as follows.
For $r=-1$ there are exactly eight isomorphism classes, represented by
\[
w_i=Pe\chi(i),\qquad v=-1+P\delta,\qquad z=P\eta,
\quad e,\delta,\eta\in\mathbb F_2.
\]
For $r=-1+P$ there are exactly sixteen classes, represented by
\[
w_i=ai+Pe\chi(i),\qquad v=-(1+a)+P\delta,
\qquad z=-\frac{a(a+2)}2+P\eta,
\]
where $a\in\{0,2\}$ and $e,\delta,\eta\in\mathbb F_2$.
The corresponding brace multiplication is explicitly \eqref{binary-extension-product} with these $u_i,w_i,v,z$. No further equivalence tests remain in these lists.
\end{theorem}

\begin{proof}
We first determine every crossed homomorphism $w_i$ in \eqref{binary-cyclic-data}. The operation $i\diamond k=i+u_i k$ has $\chi(i\diamond k)=\chi(i)+\chi(k)$: modulo four it is $i+k+2ik$, and the binomial identity gives the assertion. This also verifies directly that $u_{i\diamond k}=u_i u_k$.
Let $h$ be the element $1$ in this group. Its powers have additive coordinates $S_3(m)=\sum_{j=0}^{m-1}3^j$. It has order $M/2$; for even $m$, the valuation of $S_3(m)$ is $v_2(m)+1$, and for odd $m$ it is zero. Its orbit is precisely $\ker\chi$, the residues zero or one modulo four, since it has the correct cardinality and is contained there. Let $t_0=P/2-1$. Since $n\geq4$, it is three modulo four, satisfies $u_{t_0}=-1$, and is an involution outside this subgroup. Hence $h,t_0$ generate the group.

Set $a=w_1$. The crossed-homomorphism identity on powers of $h$ gives $w_i=ai$ for $\chi(i)=0$. On the other coset, the product $t_0\diamond k=t_0-k$ gives $w_i=ai+d$ for a constant $d$. Applying the cocycle equation to $1,t_0$ gives $2d=0$, hence $d=Pe$ with $e\in\mathbb F_2$. Conversely every
\begin{equation}\label{gammaA-cocycle}
w_i=ai+Pe\chi(i)
\end{equation}
is a cocycle: after cancelling the linear terms, its equation is $Pe[\chi(i\diamond k)-\chi(i)-u_i\chi(k)]=0$, which follows from the homomorphism property modulo two. Initially $a$ is arbitrary for $r=-1$, while $a$ must be even for $r=-1+P$, because then all $w_i$ must lie in $W_r=2\mathbb Z/M\mathbb Z$.

The fibers of $i\mapsto u_i$ are exactly $\{i,i+P\}$. Indeed, equality at $i,j$ first gives $j-i=0$ modulo $P/2$; as $P/2$ is divisible by four, $\chi(i)=\chi(j)$, and the equality then gives $j-i=0$ modulo $P$. Consequently $u_{T_i}=u_i$ in the extension equations means $T_i=i$ modulo $P$. Using $(1+r)z=0$, it is equivalent to
\begin{equation}\label{gammaA-first}
-v(1+a)+2z=1\pmod P.
\end{equation}
In particular $a$ is even in both additive types.

Since $T_i=i$ modulo $P$, one has $\chi(T_i)=\chi(i)$. Substitute \eqref{gammaA-cocycle} into the remaining conjugation equation. The terms involving $Pe$ cancel, and the result is
\[
i\bigl(-av(a+2)+2(a+1)z\bigr)+Pz\chi(i)=0\pmod M.
\]
Taking $i=1$ and $i=2$ proves that $z$ is even and
\begin{equation}\label{gammaA-second}
2(a+1)z=av(a+2)\pmod M.
\end{equation}
Conversely these two conditions imply the full conjugation equation. Put $A=a+1$, an odd unit. Equation \eqref{gammaA-second} reads $2z=v(A-A^{-1})$ modulo $M$, while \eqref{gammaA-first} therefore reads $-vA^{-1}=1$ modulo $P$. Hence
\[
v=-A+P\delta,\qquad
z=(1-A^2)/2+P\eta
=-a(a+2)/2+P\eta
\]
for unique $\delta,\eta\in\mathbb F_2$. The term $A-A^{-1}$ is divisible by eight, so the choice of $\delta$ does not affect the displayed equation for $z$. Moreover $a$ is even and $a(a+2)/2$ is divisible by four, so every resulting $z$ is divisible by four. The square equations are now automatic: $rz=-z$, $\chi(rz)=0$, and
\[
u_{rz}=1-2z=v^2,\qquad
w_{rz}=-az=(1+v)z.
\]
Thus we have obtained every extension solution, and every displayed solution satisfies every extension equation.

We finish by evaluating the exact equivalence, including all additive automorphisms. Write its parameters as $s$ odd and $t\in W_r$. The inside equation $u_{si}=u_i$ forces $s=1$ or $1+P$, by the fiber calculation at $i=1$. Either choice acts identically on the remaining parameters. The two inside equations reduce precisely to
\[
a'=a-2t\pmod M,\qquad e'=e-t\pmod2.
\]
Set $k=r(v')^{-1}t$. The outside equations then become
\begin{equation}\label{gammaA-orbit}
\delta'=\delta+\chi(k),\qquad
\eta'=\eta+\delta t+e'\chi(k)\pmod2.
\end{equation}
For clarity, the first follows from
$v'u'_k=v'+2rt+Pv'\chi(k)$ and $a'=a-2t$. For the second, use
$v'w'_k=-a't+Pe'\chi(k)$, $sz=z$, and
\[
-\frac{a'(a'+2)}2-a't
=-\frac{a(a+2)}2+(a+2)t.
\]
These computations prove that the displayed transformations are necessary and sufficient, rather than merely transformations preserving the family.

For $r=-1$, $t$ is arbitrary, so choose $t=a/2$ modulo $P$ to normalize $a'=0$. Thereafter a transformation preserving $a=0$ has $t=0$ or $P$. In either case $t$ is zero modulo four, $k$ is zero modulo four, and \eqref{gammaA-orbit} fixes $e,\delta,\eta$. The normalized eight choices are therefore pairwise nonisomorphic and exhaustive.

For $r=-1+P$, $t$ must be even, so $a$ modulo four is invariant. Normalize it to $0$ or $2$. A transformation between normalized values must preserve this residue, hence cannot exchange $0$ and $2$, and within either value again has $t=0$ or $P$. It fixes $e,\delta,\eta$ as above. This gives exactly sixteen mutually nonisomorphic classes.
\end{proof}

\section{Complete tables when the cyclic ideal has dihedral multiplicative group}
Let $n\geq5$, $M=2^n$, $P=M/2$, and $r=-1$ or $r=-1+P$. Use the additive group $A_r$ and its characteristic ideal $C=\langle a\rangle$ from Theorem~\ref{binary-extension-data}. In this section the restricted brace on $C$ has multiplication
\[
i\diamond k=i+(-1)^i k.
\]
In particular its multiplicative group is dihedral of order $M$. The classification below is uniform in $n$.

\begin{theorem}\label{binary-dihedral-restriction-complete}
Put
\[
\mathcal K=\{1,-1,1+P,-1+P\}\pmod M,
\quad
\mathcal Q_0=\{1,P-1\},\quad
\mathcal Q_1=\{1+P/2,P/2-1\}.
\]
Every brace in the stated branch has a unique isomorphism representative in the following lists. Set $t=q-1$ and $I=i\bmod2$. The multiplication for every representative is
\begin{equation}\label{binary-dihedral-restriction-law}
(i,j)\circ(k,l)=
\left(i+r^j\left[v^j(-1)^i k+
\left((-1)^jt i+v^j\eta I+jz\right)l\right],j+l\right).
\end{equation}
For the additive dihedral group $r=-1$, use $\eta=0$ and the two lists
\[
q\in\mathcal Q_0,\quad v\in\mathcal K,\quad z\in\{0,P\};
\]
\[
q\in\mathcal Q_1,\quad v\in\mathcal K,\quad v\equiv-q\pmod4,
\quad z=P/2.
\]
There are exactly $16+4=20$ classes.

For the additive semidihedral group $r=-1+P$, use all twenty representatives above with $\eta=0$, and also the following twenty with $\eta=2$:
\[
q\in\mathcal Q_0,\quad v\in\mathcal K,\quad
z=q-v+eP\quad(e\in\{0,1\});
\]
\[
q\in\mathcal Q_1,\quad v\in\mathcal K,\quad v\equiv q\pmod4,
\quad z=q-v+P/2.
\]
There are exactly forty classes, with no isomorphism repetitions across or within these lists.
\end{theorem}

\begin{proof}
We start with every cocycle, rather than restricting its form. In the group $(C,\diamond)$, the element $2$ is a rotation of order $P$ and $1$ is an involution inverting it. The action $i\mapsto u_i=(-1)^i$ is trivial on rotations and is inversion on reflections. Therefore a cocycle $w$ is determined by $w_2=2t$ and $w_1=t+\eta$, where $t$ is a residue modulo $P$; the coefficient $w_2$ must be even because its $P$-fold sum is zero. There is no further relation, since the cocycle of the conjugation relation is automatic. Explicitly
\[
w_i=t i+\eta(i\bmod2).
\]
Initially the values must lie in $W_r$, as in Theorem~\ref{binary-extension-data}.

The extension square equation has $v^2=(-1)^z$. An odd square is one modulo eight, so it cannot be $-1$ modulo $M$. Consequently $z$ is even and $v^2=1$. The parity equation $u_{T_i}=u_i$ then forces every $w_i$ to be even. The conjugation equation at the even generator $2$ becomes
\[
t(t+2)=0\pmod P.
\]
Thus $t$ is one of $0,P-2,P/2,P/2-2$, all even; choose these representatives. In particular $\eta$ is even, and all cocycles now take values in both possible groups $W_r$. Put $q=1+t$. The remaining square equation and the conjugation equation at the odd generator $1$ simplify to
\begin{equation}\label{binary-dihedral-restriction-constraints}
(q+v)z=0,\qquad
\eta(1-vq)+(v-q)z=v(q^2-1)\pmod M.
\end{equation}
For example, the odd conjugation equation before using the square equation is
$-v(q^2-1)+\eta(1-vq)-2qz=0$; replacing $-2qz$ by $(v-q)z$ gives the displayed condition. Checking the even and odd generators suffices because the cocycle condition and conjugation are group identities on the generated group. This also follows by substitution for $i=2a$ and $i=2a+1$ in the extension equations. Thus these conditions are necessary and sufficient.

The exact equivalence from Theorem~\ref{binary-extension-data}, under an additive automorphism $\alpha(S,T)$, becomes
\begin{equation}\label{binary-dihedral-restriction-orbit}
\begin{split}
t'&=t,\qquad \eta'=S\eta+2T,\qquad
v'=(-1)^T v,\\
z'&=Sz+(q-v)T-v'\eta'(T\bmod2),
\end{split}
\end{equation}
where $S$ is odd and $T\in W_r$. To verify the first line, compare the inside cocycle at $2$ and $1$. For the second line, the primed cocycle above the image of the outside generator is evaluated at $r(v')^{-1}T$; its parity is $T\bmod2$ and $rt=-t$ because $t$ is even. These observations give the formula directly. The chosen $t$ representative is fixed, so different $q$ in the lists cannot be equivalent.

Suppose first that $r=-1$, so $T$ is unrestricted. Choose $S=1$ and $T=-\eta/2$ to normalize $\eta'=0$. Once $\eta=\eta'=0$, an allowed transformation has $2T=0$, whence $T=0$ or $P$, both even. Thus $v'=v$ and $z'=Sz$, because $(q-v)P=0$. We need only solve \eqref{binary-dihedral-restriction-constraints} at $\eta=0$, modulo odd unit multiplication of $z$.

For $q\in\mathcal Q_0$, one has $q^2=1$ modulo $M$. The two equations say $(q+v)z=(v-q)z=0$. For odd $q,v$, at least one of $q+v,v-q$ has 2-adic valuation exactly one, so $z=0$ or $P$. Both occur and odd units fix each, giving eight classes for each of the two values of $q$.

For $q\in\mathcal Q_1$, one has $q^2=1+P$ modulo $M$. Adding the two equations gives $2vz=vP$, hence $2z=P$. Thus $z=P/2$ or $3P/2$, a single orbit under odd units. The first equation holds exactly when $q+v=0$ modulo four, or $v=-q$ modulo four; two members of $\mathcal K$ satisfy this. The second equation then holds automatically. This gives two classes for each remaining $q$, proving the dihedral list and nonredundancy.

Now let $r=-1+P$, so $T$ is even. The residue $\eta\bmod4$ is invariant, and any even $\eta$ can be normalized to $0$ or $2$ by taking $S=1$ and $T=(\eta'-\eta)/2$. The $\eta=0$ part has the same residual action and twenty representatives as just proved.
For $\eta=2$, preserving this value requires $T=1-S$ modulo $P$. Such $T$ is even, and $v$ remains fixed. The possible addition of $P$ to $T$ has no effect on $z$. Setting
\[
y=z-(q-v)
\]
reduces the residual equivalence to $y'=Sy$. Let $D=q^2-1$, which is either zero or $P$. The two constraints become
\[
(q+v)y=-D,\qquad
(v-q)y=(v+1)D.
\]
Adding them yields $2y=D$. If $D=0$, then $y=0$ or $P$, and both satisfy both equations for every $v\in\mathcal K$. These two values are separately fixed under odd units. This gives the displayed $z=q-v+eP$ and sixteen classes over $\mathcal Q_0$.
If $D=P$, then $y=P/2$ or $3P/2$, a single unit orbit. The first equation is equivalent to $q+v=2$ modulo four, which, for odd $q$, is $v=q$ modulo four. The second equation follows as well. This supplies the four remaining $\eta=2$ classes. The invariant $\eta\bmod4$ prevents overlap with $\eta=0$.

Finally, substitute $u_i=(-1)^i$ and $w_i=t i+\eta I$ in Theorem~\ref{binary-extension-data}. For the outside layer one has $u_{rv^{-1}i}=(-1)^i$ and
$v w_{rv^{-1}i}=-t i+v\eta I$. These are precisely the coefficients in \eqref{binary-dihedral-restriction-law}, completing the explicit multiplication and the proof.
\end{proof}

\begin{theorem}[The quaternion restriction]\label{binary-quaternion-restriction-complete}
The same twenty and forty normal forms in Theorem~\ref{binary-dihedral-restriction-complete} classify the branch whose cyclic additive ideal has restricted brace
\[
i\diamond k=i+\theta^{i\bmod2}k,\qquad\theta=-1+P.
\]
Here its multiplicative group is generalized quaternion of order $M$. The product is \eqref{binary-dihedral-restriction-law} with the factor $(-1)^i$ in front of $k$ replaced by $\theta^{i\bmod2}$; all remaining coefficients and parameter lists are unchanged.
\end{theorem}
\begin{proof}
In the restricted multiplicative group, the rotation $2$ has order $P$ and the element $1$ satisfies $1^{\diamond2}=P$ and inverts the rotation. A cocycle with $w_2=2t$ and $w_1=B$ satisfies the square relation exactly when
$PB=Pt$, since $1+\theta=P$. Thus every cocycle is
$w_i=t i+\eta(i\bmod2)$ with $\eta$ even. The conjugation relation imposes no further condition: multiplication of $w_2$ by $\theta$ is its negative because $w_2$ is even.

The extension square equation forces $z$ even and $v^2=1$, because an odd square cannot equal $\theta=-1$ modulo eight. The parity conjugation equation forces $w_1$ even, hence $t$ even. The even-generator conjugation equation again gives $t(t+2)=0$ modulo $P$. At this point all restricted cocycles are precisely those used in the preceding theorem. Every difference between the restricted lambda-maps $-1$ and $-1+P$ in the extension equations is multiplied by either an even $z$ or an even $t$, so it vanishes modulo $M$. The necessary and sufficient parameter constraints are therefore exactly \eqref{binary-dihedral-restriction-constraints}.

The equivalence action is now
\[
\eta'=S\eta+(2-P)T,\qquad v'=\theta^{T\bmod2}v,
\qquad z'=Sz+(q-v)T-v'\eta'(T\bmod2),
\]
with $t'=t$. In the dihedral additive case, $\eta$ can be normalized to zero because $(2-P)/2$ is an odd unit modulo $P$. Once both values are zero, $T=0$ or $P$, so $v'=v$ and the residual $z$ action is precisely odd unit scaling. In the semidihedral additive case $T$ is even, so $(2-P)T=2T$ and $\theta^T=1$; the equivalence is exactly the one already evaluated. Thus the same lists are complete and nonredundant in both additive types.
Finally $\theta^{rv^{-1}i\bmod2}=\theta^{i\bmod2}$ and the outside cocycle coefficient remains $-ti+v\eta(i\bmod2)$. Substitution into the extension product gives the stated multiplication.
\end{proof}

\section{Complete extension tables for the semidihedral cyclic restriction}
Let $n\geq4$, $M=2^n$, $P=M/2$, and $r=-1$ or $r=P-1$. In the notation of Theorem~\ref{binary-extension-data}, fix the cyclic restriction
\[
u_i=(-1)^i+P\binom{i+1}{2}\pmod M.
\]
Its period-four list is $1,P-1,P+1,-1$. The following theorem evaluates its entire extension-data orbit problem.

\begin{theorem}\label{binary-C-complete}
Every extension with this cyclic restriction has
\[
w_i=t i+h(i\bmod2),
\]
where a complete nonredundant list of its extension parameters is as follows. In the formulas below $\kappa,\eta,\beta,Z,H\in\{0,1\}$, $d=(-1)^\kappa$, and
\[
t=-2\kappa+\frac P2\eta.
\]
This signed choice of $t$ is used literally modulo $M$ in $w_i$.

For the dihedral additive type $r=-1$, there are exactly sixteen classes, represented by
\begin{equation}\label{Cstrongnormal}
h=2,\qquad v=d+P\beta,\qquad z=PZ,
\qquad (\kappa,\eta,\beta,Z)\in\{0,1\}^4.
\end{equation}
For the semidihedral additive type $r=P-1$, there are exactly thirty-two classes: the sixteen representatives \eqref{Cstrongnormal}, and the sixteen further representatives
\begin{equation}\label{Cweaknormal}
h=\frac P2\eta+PH,\qquad v=-d+P\beta,\qquad z=0,
\qquad (\kappa,\eta,\beta,H)\in\{0,1\}^4.
\end{equation}
The multiplication in each case is the explicit operation \eqref{binary-extension-product}. No two representatives in these lists are isomorphic.
\end{theorem}
\begin{proof}
We first reduce the extension equations, including their necessity. In the cyclic multiplicative group associated with $u_i$, the even elements form the cyclic subgroup generated by the additive point $2$. If $A=w_2$, the cocycle relation at its order $P$ gives $PA=0$; hence $A$ is even. Write $A=2t$, with $t$ initially modulo $P$. Let $B=w_1$. The square of the element $1$ in the cyclic brace is $P$. Therefore the cocycle relation gives $Pt=PB$, so $B-t$ is even. Iterating the even generator and its odd coset now gives
\[
w_i=t i+h(i\bmod2),\qquad h=B-t\text{ even}.
\]
For example, $w_{2m}=2mt$, while the representation of an odd element by $2m\diamond1$ has a correction $P(B-t)$, which vanishes. Conversely these formulas satisfy the cocycle identities for every $t$ and every even $h$: when both inputs are odd the only possible discrepancy is a multiple of $Ph$, and when the first is even it is again a multiple of $Ph$.

The square equation $u_{rz}=v^2$ forces $z$ even, since an odd square is one modulo eight, whereas $u_i$ for odd $i$ is minus one modulo eight. The conjugation equation $u_{T_2}=u_2$ then forces $t$ even: modulo four, $T_2=2rv(1+t)$, which must equal two. For these even $t,h,z$, direct substitution into the square and conjugation equations gives exactly
\begin{align}
v^2&=1+\frac P2z,\label{Creduced1}\\
(1+v+t)z&=0,\label{Creduced2}\\
v(1+t+h)&=-1\pmod4,\label{Creduced3}\\
2t(t+2)&=0,\label{Creduced4}\\
-vt(t+2)+h(1-v(t+1))-2(t+1)z&=0\pmod M.\label{Creduced5}
\end{align}
To check sufficiency of this reduction, $u_{T_i}=u_i$ need only be checked for $i=0,1,2,3$, since $T_{i+4}-T_i=4rv(1+t)$. The conditions at $i=1,2$ are exactly the parity condition on $t$ and \eqref{Creduced3}; those at $i=0,3$ then follow. The difference in the second conjugation equation is
\[
-vt(t+2)i+h(1-v(t+1))(i\bmod2)
 +(t+1)(u_i-1)z.
\]
Its values at $i=2$ and $i=1$ are respectively \eqref{Creduced4} and \eqref{Creduced5}; its values at $i=3$ and its increments at $i+4$ follow from those two. The second square equation is \eqref{Creduced2}. This proves equivalence with the full extension equations, rather than merely a necessary test.

Solving \eqref{Creduced4}, with $t$ even modulo $P$, gives exactly
\[
t=-2\kappa+\frac P2\eta,\qquad \kappa,\eta\in\{0,1\}.
\]
Indeed, writing $t=2x$ gives $x(x+1)=0$ modulo $2^{n-3}$, so $x=0$ or $-1$ modulo $2^{n-3}$, each with two lifts modulo $2^{n-2}$. Put $d=(-1)^\kappa$; then $t+1=d+P\eta/2$ and $t(t+2)=P\eta$ modulo $M$.

By \eqref{Creduced1}, initially write
$v=e+PV/2$, where $e=1$ or $-1$, and $V$ is modulo four. Also $z=2V$ modulo four. If $e=d$, condition \eqref{Creduced3} gives $h=2$ modulo four, and \eqref{Creduced2} forces $z=0$ or $P$. Substitution in \eqref{Creduced5} then gives $PV=0$, so $V$ is even. Thus in this \emph{strong} case,
\[
v=d+P\beta,\qquad h=2\pmod4,\qquad z=0\text{ or }P.
\]
If $e=-d$, condition \eqref{Creduced3} gives $h=0$ modulo four. In \eqref{Creduced5} all terms involving $(P/2)h$ vanish, leaving
\[
h-dz=\frac P2\eta\pmod P.
\]
This implies $z=0$ modulo four and hence again $V$ even. Conversely these conditions imply all five reduced equations. Thus the \emph{weak} case is exactly
\[
v=-d+P\beta,\qquad h,z=0\pmod4,\qquad
h-dz=\frac P2\eta\pmod P.
\]

It remains to evaluate every isomorphism. Write its additive automorphism as $\alpha(S,T)$. Since the four values of $u_i$ are distinct, the condition $u_{Si}=u_i$ holds exactly when
\[
S=1\pmod4.
\]
The inside cocycle transformation implies
$t'=t+(P/2)T$ modulo $P$, so $\kappa$ is invariant and $\eta'=\eta+(T\bmod2)$. The outside unit equation implies that the signs of $v$ and $v'$ agree when $T$ is even and are opposite when $T$ is odd.

First restrict to even $T$, as is required for every automorphism in the semidihedral additive type. Then $\kappa,\eta,e$ are fixed. Reading the inside equation at $i=1$ and the outside equations gives the exact action
\begin{equation}\label{Cevenaction}
h'=Sh+2T,\qquad
\beta'=\beta+T/2\pmod2,\qquad
z'=Sz+(1-e+t)T\pmod M.
\end{equation}
For the outside cocycle term, its index $r(v')^{-1}T$ is even, so the term is $t rT=-tT$, which proves the last formula. The term $PT$ is zero because $T$ is even.

In the strong case $e=d$, this action is
$z'=z+(P\eta/2)T$. Taking $S=1$ and $T=(2-h)/2$, which is even, normalizes $h$ to two. This yields \eqref{Cstrongnormal}. A transformation between two such normalized data has $2S+2T=2$, so $T=1-S$ modulo $P$ and in particular $T=0$ modulo four. Therefore $\beta$ and $z$ are unchanged. The bits $\kappa,\eta$ were already invariant. Hence the sixteen strong normal forms are pairwise inequivalent.

In the weak case $e=-d$, the last action is
\[
z'=Sz+(2d+P\eta/2)T.
\]
The coefficient in parentheses has valuation one. Since $z$ is divisible by four, there is an even $T$ with $S=1$ making $z'=0$. The reduced equations then force
$h'=P\eta/2+PH$, giving \eqref{Cweaknormal}. Between two normalized weak data the equation $z'=0$ forces $T=0$ modulo $P$. Thus $\beta'=\beta$; also $Sh=h$ modulo $M$ since $S=1$ modulo four, and $2T=0$ modulo $M$, so $H$ is unchanged. These sixteen normal forms are pairwise inequivalent. Even $T$ cannot exchange strong and weak signs, so they are disjoint. This proves thirty-two classes for the semidihedral additive group.

For the dihedral additive group, odd $T$ are also allowed. They fix $\kappa$, toggle $\eta$, and reverse the sign $e$. Thus every weak datum can be sent to a strong datum and then normalized by an even $T$ as above. No transformation between two strong normal forms can have odd $T$, because that would reverse the sign while leaving $\kappa$ fixed. The even-$T$ uniqueness proof therefore still applies. Consequently there are exactly sixteen classes, represented by \eqref{Cstrongnormal}, for the dihedral additive group.
\end{proof}

\section{Full binary dihedral and semidihedral classification}
\begin{theorem}\label{binaryDihedralSemidihedralComplete}
For every $n\geq5$, let $M=2^n$ and $P=M/2$. All skew left braces whose additive group is
\[
A_r=\langle a,b\mid a^M=b^2=1,\ bab^{-1}=a^r\rangle,
\qquad r=-1\text{ or }-1+P,
\]
are given, without isomorphism repetitions, by the following explicit restriction and extension tables. The multiplication in every row is the operation \eqref{binary-extension-product}; the cited theorems give its full coefficient functions and parameter ranges.
\[
\begin{array}{l|r|r|l}
\text{restricted brace on }C& r=-1&r=-1+P&\text{normal forms}\\\hline
R_s,\ 2\leq s\leq n&10n+10&16n+16&\text{Theorem }\ref{binary-cocyclic-restriction}\\
R_1&8&16&\text{Theorem }\ref{binary-ring-one-complete}\\
A&8&16&\text{Theorem }\ref{binary-gammaA}\\
B&20&40&\text{Theorem }\ref{binary-quaternion-restriction-complete}\\
C&16&32&\text{Theorem }\ref{binary-C-complete}\\
D&20&40&\text{Theorem }\ref{binary-dihedral-restriction-complete}.
\end{array}
\]
Consequently the complete numbers of brace isomorphism classes are
\[
\boxed{\quad r=-1:\ 10n+82,\qquad r=-1+P:\ 16n+160.\quad}
\]
The two columns classify arbitrary multiplicative groups; no multiplicative dihedral or semidihedral assumption is imposed.
\end{theorem}
\begin{proof}
The cyclic additive subgroup $C=\langle a\rangle$ is characteristic and is a brace ideal by Lemma~\ref{binary-characteristic-ideal}. Every brace isomorphism therefore restricts to an isomorphism of its restricted brace on $C$. The exhaustive cyclic restriction list in Theorem~\ref{binary-cyclic-restrictions-exhaustive} permits us to normalize this restriction to exactly one of $R_s,A,B,C,D$. The restrictions on different rows are nonisomorphic; in the first row distinct $s$ are also nonisomorphic. Thus no isomorphisms can occur between different rows or different restriction parameters.
For each normalized restriction, Theorem~\ref{binary-extension-data} is necessary and sufficient and gives the exact full additive-isomorphism action. The theorems cited in the last column have evaluated every orbit of that action and supplied a nonredundant list. Therefore every brace occurs and occurs once in the table. Adding the disjoint row counts gives the two displayed totals.
As finite independent checks, the complete searches at $n=4,5$ give $122,132$ for the dihedral additive type and $224,240$ for the semidihedral type; the $n=5$ values agree with this theorem. These computations are not used to extrapolate the formula.
\end{proof}

\section{A uniform obstruction to binary Frattini quotients}
The characteristic subgroup of additive squares must not be assumed to be a brace ideal. The following examples establish this obstruction at every large binary exponent, in both additive types that remain most difficult.

\begin{theorem}\label{binaryPhiObstruction}
For every $n\geq2$, there is a skew left brace with additive group $C_{2^n}\times C_2$ for which $\Phi(B,+)=\langle a^2\rangle$ is not an ideal. For every $n\geq4$, the same holds with nonabelian additive group
\[
\langle a,b\mid a^{2^n}=b^2=1,\ bab^{-1}=a^{1+2^{n-1}}\rangle.
\]
In particular the additive Frattini subgroup cannot be used as an automatic quotient ideal in a uniform classification for either binary additive type.
\end{theorem}
\begin{proof}
We give complete affine constructions. Use multiplicative notation for the additive group in this proof. An affine element $(x,\alpha)$ acts by $y\mapsto x\alpha(y)$, and affine multiplication is
$(x,\alpha)(y,\beta)=(x\alpha(y),\alpha\beta)$.
Write $M=2^n$. For each odd unit $u$ let $S_u$ denote the additive automorphism $a\mapsto a^u$, $b\mapsto b$.

First suppose that the additive group is abelian. Define
\[
B=(b,I),\qquad h=(a,S_3),\qquad
k=(a^2,\kappa),\quad \kappa(a)=a^5b,\quad\kappa(b)=b.
\]
These formulas define additive automorphisms, including for $n=2$ where the unit $5$ is reduced modulo $4$. Put
\[
\ell_t=(a^{4t},S_{1+8t}),\qquad
L=\{\ell_t:t\in\mathbb Z/2^{n-2}\mathbb Z\}.
\]
For $n=2$, this is the trivial group. Direct affine multiplication gives
\[
\ell_t\ell_s=\ell_{t+s+8ts},\qquad
h^2=\ell_1,\qquad k^2=\ell_3.
\]
The element $\ell_1$ generates $L$: its $m$th power has translation $4(1+9+\cdots+9^{m-1})$, and the valuation of this sum is $v_2(m)$, since $9=1$ modulo $8$. The same argument with $25$ proves that $\ell_3$ also generates $L$. Moreover $L$ commutes with $h,k,B$. For example, both $\ell_t k$ and $k\ell_t$ have translation $a^{2+20t}$, and their automorphism parts agree; the other checks are immediate. The automorphism parts of $h$ and $k$ commute, and
\[
hk=Bkh,\qquad B^2=1,\qquad B\text{ central}.
\]
Thus $H=\langle h,k,B\rangle$ has order at most $8|L|=2^{n+1}$.

It is regular. Indeed the cosets $Lh^e k^fB^j$, $e,f,j\in\{0,1\}$, have first translation coordinates modulo $4$ respectively $0,1,2,3$ as $(e,f)$ varies, and their second coordinate is $j$. Within a coset whose translation is $a^qb^j$, left multiplication by $\ell_t$ changes its first coordinate to
\[
q+4t(1+2q)\pmod {2^n}.
\]
The coefficient $1+2q$ is odd, so these are exactly all first coordinates in that residue class modulo $4$. Hence the displayed $2^{n+1}$ affine elements have distinct translation coordinates and cover the additive group. They form a regular subgroup and determine a skew left brace.

The translation elements in $H$ whose additive coordinates lie in $\langle a^2\rangle$ form
\[
I=L\cup Lk=\langle k\rangle,
\]
since $k^2$ generates $L$. This is the multiplicative subgroup corresponding to the additive subgroup $\langle a^2\rangle$. But $hkh^{-1}=Bk$ has additive second coordinate one, so it is not in $I$. Thus $I$ is not multiplicatively normal. The additive Frattini subgroup is characteristic and therefore lambda-invariant, but it fails the normality required of a brace ideal.

Now let the additive group be nonabelian modular, assume $n\geq4$, and put $P=2^{n-1}$. Use
\[
h=(a,S_3),\qquad k=(a^2,\kappa),
\]
where
\[
\kappa(a)=a^{5+P/2}b,\qquad \kappa(b)=a^Pb.
\]
These images satisfy the additive defining relations and generate the group. Explicitly, the corresponding automorphism in coordinates $a^ib^j$ is
\[
\kappa(i,j)=\bigl((5+P/2)i+P\tbinom i2+Pj,\ i+j\bigr).
\]
The term $P\binom i2$ is the power correction for the noncommuting additive factors.

Define the same $L=\{(a^{4t},S_{1+8t})\}$ as before. Direct multiplication again gives
\[
h^2=\ell_1,\qquad k^2=\ell_3,
\]
and $L$ is central in $H=\langle h,k\rangle$. For the equality for $k^2$, note that $(5+P/2)^2+P=25$ modulo $2^n$, and that $\kappa(a^2)=a^{10}$; these use $n\geq4$. For centrality with $L$, the quadratic correction at $4t$ is zero modulo $2^n$, because $\binom{4t}{2}$ is even, and $(P/2)4t=0$ modulo $2^n$.

The affine commutator
\[
C=hk(kh)^{-1}
\]
is now
\[
C=(a^{-P/2}b,S_{1+P}),\qquad
C^2=(a^P,I)\in L.
\]
These identities follow from the two translation coordinates $hk:a^7$ and $kh:a^{7+P/2}b$, together with the ratio $S_{1+P}$ of their automorphism parts. Modulo $L$, the generators $h,k$ are involutions and their commutator has order at most two. Thus $H/L$ has order at most eight, and $|H|\leq2^{n+1}$.

The elements $Lh^e k^fC^j$, $e,f,j\in\{0,1\}$, again have all translation coordinates exactly once. Their first coordinates modulo $4$ are $0,1,2,3$ as $(e,f)$ varies, and their second coordinate is $j$. Here $P/2$ is divisible by $4$, so inserting $C$ leaves the first residue modulo $4$ unchanged. Multiplication by $\ell_t$ runs through each residue class by the same odd coefficient $1+2q$ as above. Therefore $H$ is regular of order $2^{n+1}$ and defines a skew left brace with the required additive group.

Finally, the additive subgroup $\langle a^2\rangle$ again corresponds to
$I=L\cup Lk=\langle k\rangle$, whereas $hkh^{-1}=Ck$ has additive second coordinate one and is outside $I$. Thus this characteristic additive subgroup is not an ideal in the modular example either. This completes both constructions.
\end{proof}

\begin{proposition}[A canonical index-two ideal that does survive]\label{binaryIndexTwoIdeal}
Let the additive group be $C_{2^n}\times C_2$ with $n\geq2$, or the modular group $C_{2^n}\rtimes_{1+2^{n-1}}C_2$ with $n\geq3$. Then
\[
J=\langle a^2,b\rangle
\]
is an ideal of every skew left brace with this additive group. Its additive group is $C_{2^{n-1}}\times C_2$, and the quotient brace $B/J$ is the unique brace of order two.
\end{proposition}
\begin{proof}
In each of the two additive groups, $J$ is exactly the set of elements whose additive order is at most $2^{n-1}$. For the modular group this follows from
$(a^ib^j)^2=a^{i(2+2^{n-1}j)}$, whose parenthesized factor has valuation one when $n\geq3$. Thus $J$ is characteristic and lambda-invariant. It is additively normal since it has index two. In both cases its additive law is abelian: the only commutator to check is $[a^2,b]=a^{2\cdot2^{n-1}}=1$.

The map $\chi:A\to C_2$, $\chi(a^ib^j)=i\bmod2$, has kernel $J$. Since every additive automorphism preserves $J$ and induces the identity on the order-two quotient, it satisfies $\chi(\lambda_x(y))=\chi(y)$. Consequently
\[
\chi(x\circ y)=\chi(x\lambda_x(y))=\chi(x)+\chi(y).
\]
Thus $J$ is also the kernel of a multiplicative homomorphism and is multiplicatively normal. These are all the conditions for a brace ideal. Its quotient has order two, on which the automorphism group is trivial, so the quotient brace is trivial.
\end{proof}

This proposition is an intermediate reduction over an abelian-additive brace of one lower exponent. The fourth-power ideal and seven-core analysis below give the complete evaluated families. The obstruction theorem explains why $\langle a^2\rangle$ cannot replace $J$ in this intermediate reduction.

\section{A complete positive-unit binary branch}
Let $n\geq3$, $M=2^n$, $P=2^{n-1}$, and let $A_\varepsilon$ have additive presentation $a^M=b^2=1$, $bab^{-1}=a^{1+\varepsilon P}$, where $\varepsilon=0,1$. In original coordinates $a^ib^j$, write
\[
\phi_{u,v,w}(i,j)=
\bigl(ui+\varepsilon Pv\tbinom i2+Pwj,vi+j\bigr),
\qquad u\text{ odd},\quad v,w\in\F_2.
\]
These are precisely the additive automorphisms. Define $q(u)=(u-1)/2$ modulo two.

\begin{theorem}\label{binarypositiveunits}
Consider braces for which the canonical lambda-elements above $a$ and $b$ have first unit coefficients congruent to one modulo four. This condition is preserved by brace isomorphisms. Every such brace is obtained uniquely, prior to isomorphism, from
\[
c\in4\mathbb Z/M\mathbb Z,\qquad w,v,B,z\in\F_2,\qquad zv=0,
\]
by the regular affine group
\[
H=\langle h,k\rangle,\quad
h=(a,\phi_{1+c,v,w}),\qquad
k=(b,\phi_{1+PB,0,z}).
\]
The exact isomorphism relation is given by odd $U$ and $d,\zeta\in\F_2$:
\[
v'=v,\quad z'=z,\quad w'=w+dz,\quad B'=B+dz,
\]
\[
Uc'=c+P\bigl[d(w+B+z)+v\zeta+
 v(\varepsilon+w+B)q(U)\bigr]\pmod M.
\]
In particular there are $10n-16$ isomorphism classes for either additive type. A nonredundant representative list is:
\begin{enumerate}
\item $v=1,z=0$: arbitrary $w,B$, with $c=0$ or $c=2^s$ for $2\leq s\leq n-2$;
\item $v=z=0$: arbitrary $w,B$; if $w+B=1$, take $c=0$ or $2^s$; if $w+B=0$, take $c=0,P$, or $2^s$, with the same range of $s$;
\item $v=0,z=1,w=0$: arbitrary $B$, with $c=0,P$, or $2^s$ in the same range.
\end{enumerate}
The products are specified by the unique affine elements $(x,\alpha_x)\in H$ via $x\circ y=x+\alpha_x(y)$. All the affine parameters and normal forms are evaluated; there is no remaining orbit test in this branch.
\end{theorem}
\begin{proof}
For $\rho\equiv1\pmod4$, direct iteration gives the powers of $h=(a,\phi_{\rho,v,w})$ the translation coordinates
\[
\left(s_\rho(m)+Pv(w+\varepsilon)\binom m3,
 v\binom m2\right),\qquad s_\rho(m)=\sum_{j=0}^{m-1}\rho^j.
\]
Indeed, the successive automorphism images of $a$ have first coordinates $\rho^j+Pwv\binom j2$ and second coordinates $jv$; the modular additive power correction contributes $\varepsilon Pv\binom m3$. The first-coordinate map is a permutation: $s_\rho$ preserves all two-adic difference valuations when $\rho=1$ modulo four, and the remaining perturbation is $P$ times a function of $m$ modulo four. Since $P$ is divisible by four, the perturbation is a translation on each fixed residue class modulo four. Also $h^P=(a^P,I)$, so $h$ has order $M$.

For a regular subgroup, its element $k$ above $b$ is outside $\langle h\rangle$, which is a normal subgroup of index two. Its square has translation $a^{Pz}$ and therefore must be $h^{Pz}$; its automorphism square is the identity. Conjugation of $h$ by $k$ has exponent $R$ with $R^2=1$ modulo $M$. Since the first unit of $k$ is positive, translation comparison modulo four gives $R=1$ modulo four, and comparison of second coordinates then forces the shear of its automorphism to be zero. Thus its unit is $1+PB$. The automorphism commutator then forces $zv=0$.

Conversely these parameters satisfy
\[
h^M=1,\qquad k^2=h^{Pz},\qquad
khk^{-1}=h^{1+P(\varepsilon+B+w)}.
\]
The first two relations follow by direct powers, and for the third the automorphism parts commute because $zv=0$, while the translations of $kh$ and $hk$ differ by $a^{P(\varepsilon+B+w)}$. Thus $|H|\leq2M$. The products $h^m k^j$, $0\leq m<M$, $j=0,1$, have distinct translation coordinates: the second coordinate determines $j$ from $m$ modulo four, and the first coordinate is $s_\rho(m)$ plus $P$ times a function of $m$ modulo four and that second coordinate. Hence $H$ is regular of order $2M$.

We derive the exact isomorphism action. Let the additive automorphism be $\phi_{U,d,\zeta}$. Its image of $a$ is $a^U b^d$. Writing this point as the translation of $h'^m k'^j$ gives
$m=U$ modulo four and $j=d+v'q(U)$. Its image of $b$ has translation $a^{P\zeta}b$; its $h'$ exponent is a multiple of $P$, which contributes the identity automorphism. Comparing the two affine automorphism parts first gives
\[
v'=v,\ z'=z,\ w'=w+dz,\ B'=B+dz.
\]
For the scalar comparison, conjugating the automorphism of $h$ adds
$P[v(\zeta+\varepsilon q(U))+dw]$ to $1+c$. The automorphism of $h'^m k'^j$ has scalar entry
$1+Uc'+PB'd+Pv(w'+B')q(U)$; here $(1+c')^m=1+c's_{1+c'}(m)$ and all differences between the translation's first coordinate and $s_{1+c'}(m)$ are multiples of $P$, annihilated by $c'$. Equating these entries gives the stated formula, using $zv=0$ and $d^2=d$. Every odd $U$ and both $d,\zeta$ occur as an additive automorphism, so necessity and sufficiency both follow.

If $v=1$, then $z=0$, the parameters $w,B$ are individual invariants, and $\zeta$ permits toggling the coefficient $P$. Hence the high-valuation cases $c=0,P$ coalesce, while every valuation $2\leq s\leq n-2$ has the unique normalization $c=2^s$. This gives $4(n-2)$ classes.
If $v=z=0$, $w,B$ remain individual invariants. For $w+B=1$, $d$ toggles the $P$ coefficient; for $w+B=0$, it does not. Normalizing lower valuations gives respectively $n-2$ and $n-1$ classes for each of the two parameter pairs, or $4n-6$ in total. If $v=0,z=1$, use $d=w$ to set $w'=0$ and replace $B$ by $w+B$. The residual $d$ is zero, so $c=0,P,2^s$ are distinct: this gives $2n-2$. Distinct cases cannot intersect because $v,z$ are invariant. The sum is $10n-16$.
\end{proof}

\section{The complete branch preserving the two cyclic maximal additive subgroups}
We now treat both the abelian and modular binary additive types in a whole invariant branch, including the identification of structures under automorphisms which interchange their cyclic subgroups.

Let $n\geq4$, $M=2^n$, $P=M/2$, and $\epsilon\in\{0,1\}$. Put $r=1+\epsilon P$ and
\[
A_r=\langle a,b\mid a^M=b^2=1,\ bab^{-1}=a^r\rangle.
\]
Its two cyclic additive subgroups of index two are $C=\langle a\rangle$ and $C'=\langle ab\rangle$. An additive automorphism either preserves both or interchanges them. Throughout this section we assume that every lambda-map preserves them. They are then both brace ideals, by their index two. An isomorphism of braces is nevertheless allowed to interchange them.

We use the following normalized scalar functions of cyclic additive braces, in the notation of the cyclic-additive classification:
\[
L_k(i)=1+2^k i\quad(2\leq k\leq n),
\]
\[
R_\chi(i)=1+2i+\chi P\binom i2\quad(\chi\in\{0,1\}),
\]
\[
S(i)=(-1)^i+P\binom{i+1}{2},\qquad
D_\beta(i)=(-1+P\beta)^{i\bmod2}\quad(\beta\in\{0,1\}).
\]
These are $n+4$ pairwise nonisomorphic restrictions. Here $L_n$ is trivial; $L_k$ have cyclic multiplicative group, $R_0$ has multiplicative group $C_P\times C_2$, and the remaining restrictions $R_1,S,D_0,D_1$ have modular, semidihedral, dihedral, and quaternion multiplicative groups. The primary classification gives exhaustiveness. All scalar functions and cocycle formulas below use left-brace conventions.

For two bits $A,B$, write
\[
f_{A,B}(i)=A\lfloor i/2\rfloor+B(i\bmod2)\pmod2.
\]
For a restriction $\gamma$ on the list, bits $A,B,\alpha,\eta,\sigma$, put
\[
v=(-1)^\sigma+P\alpha,\qquad z=P\eta.
\]
Define the product
\begin{equation}\label{binary-preserving-explicit-law}
(i,j)\circ(k,l)=
\left(i+r^j\left[v^j\gamma(i)k+
 P\bigl(f_{A,B}(i)+\eta j\bigr)l\right],j+l\right).
\end{equation}
All bits occurring in $f$ and in parameter conditions are evaluated modulo two.

\begin{theorem}\label{binary-preserving-complete}
There are exactly $6n+52$ isomorphism classes of skew left braces with additive group $A_r$ whose lambda-maps preserve its two cyclic subgroups of index two. For each additive type, a complete nonredundant list is given by \eqref{binary-preserving-explicit-law} and the following eight lists. Every bit not constrained in a list is free.
\begin{enumerate}
\item $\gamma=L_k$, $2\leq k\leq n-2$, $A=0$, $\sigma=0$: take $\eta=0$ with arbitrary $B,\alpha$, or $\eta=1,B=0$ with arbitrary $\alpha$. This gives $6(n-3)$ classes.
\item $\gamma=R_\chi$, $A=0$, $\sigma=0$: take $\eta=0$ with arbitrary $\chi,B,\alpha$, or $\eta=1,B=0$ with arbitrary $\chi,\alpha$. This gives twelve classes.
\item $\gamma=R_0$, $A=1$, $\sigma=0$, with arbitrary $B,\alpha,\eta$. This gives eight classes.
\item $\gamma=D_\beta$, $A=0$, $\sigma=0$: if $\eta=0$ and $\alpha+B+\epsilon=0$, take both $\beta$; if $\eta=0$ and $\alpha+B+\epsilon=1$, take only $\beta=0$; if $\eta=1$, take $B=0$ and arbitrary $\beta,\alpha$. This gives ten classes.
\item $\gamma=S$, $A=0$, $\sigma=0$: take $\eta=0$ with arbitrary $B,\alpha$, or $\eta=1,B=0$ with arbitrary $\alpha$. This gives six classes.
\item $\gamma=D_\beta$, $A=1$, $B=0$, $\sigma=0$, with arbitrary $\beta,\alpha,\eta$. This gives eight classes.
\item Write $\gamma=L_{n-\delta}$ with $\delta\in\{0,1\}$, and take $A=0$, $\sigma=0$. If $\eta=0$ and $\alpha=B$, take both $\delta$; if $\eta=0$ and $\alpha\neq B$, take only $\delta=0$; if $\eta=1$, take $B=0$ with arbitrary $\delta,\alpha$. This gives ten classes.
\item $\gamma=L_{n-\delta}$, $\delta\in\{0,1\}$, $A=0$, $\sigma=1$, with arbitrary $\delta,B,\alpha,\eta$. This gives sixteen classes.
\end{enumerate}
Thus no conjugacy or parameter equivalence remains to be evaluated in these lists. This theorem does not treat the other branch, in which the lambda-image interchanges the two cyclic maximal additive subgroups.
\end{theorem}

\begin{proof}
First mark the ideal $C$, so that isomorphisms must preserve it. Its stabilizer consists of $\alpha(s,t):(i,j)\mapsto(si+tj,j)$ with $s$ odd and $t\in\{0,P\}$. The index-two extension construction applies conditionally to any chosen ideal, including the present $r$.
For every cyclic restriction on the normalized list, $u_{i+P}=u_i$ and $P$ is a multiplicative square: directly $(P/2)\diamond(P/2)=P$. Thus every homomorphism from its multiplicative group to $C_2$ kills $P$.

Since all shifts now belong to $\{0,P\}$, the cocycle $w_i=P f(i)$ is precisely a homomorphism from the multiplicative restriction on $C$ to $C_2$: all its scalar automorphisms act trivially on that coefficient group. For $L_k$, its multiplicative group is cyclic and its two homomorphisms are $f_{0,B}$. For $R_\chi,S,D_\beta$, the elements $1,2$ generate the multiplicative group, and reduction modulo four has elementary abelian multiplicative group of order four. Hence all four homomorphisms are $f_{A,B}$. In particular $w_{i+P}=w_i$ and $w_P=0$.

The square equations of the extension construction now give only $v^2=1$; every $z=P\eta$ is permitted. Its conjugation index is
\[
T_i=rvi+(u_i+r)z+rvw_i=vi+w_i+\epsilon Pi.
\]
Periodicity modulo $P$ reduces the remaining equations to
\[
u_{vi}=u_i,\qquad f(vi)=f(i).
\]
The positive roots $v=1+P\alpha$ always satisfy them. For negative roots $v=-1+P\alpha$, the scalar condition permits only $L_{n-1},L_n,D_\beta$. In the last case the homomorphism condition further requires $A=0$. This proves existence and exhaustiveness of the marked data, and gives the product \eqref{binary-preserving-explicit-law}.

An isomorphism preserving $C$ leaves $v,z$ unchanged. Its remaining conditions are $u'_{si}=u_i$ and $f'(si)=f(i)$. The normalized restrictions are pairwise nonisomorphic. Their automorphism scalings are: $s\equiv1$ modulo $2^{n-k}$ for $L_k$; $s\equiv1$ modulo $P$ for $R_\chi$; $s\equiv1$ modulo four for $S$; and every odd $s$ for $D_\beta$. The first statement follows from its linear scalar function; the middle two follow by evaluating the displayed scalar functions at one and then at two. For $D_\beta$, all scalars depend only on parity. As
\[
f_{A,B}(si)=A\lfloor i/2\rfloor+
\left(B+A(s-1)/2\right)(i\bmod2),
\]
all the displayed $f$ are distinct marked data except that for $D_\beta$ with $A=1$ one may and must take the single representative $B=0$.
Consequently the marked list has $8n+96$ elements: the interior $L_k$, $2\leq k\leq n-2$, contribute eight each; the two boundary $L_k$ contribute sixteen each; each $R_\chi$ and $S$ contributes sixteen; and each $D_\beta$ contributes twenty.

We must now remove the marking; this is essential because $C$ is not characteristic. The additive automorphism $\tau:a\mapsto ab,b\mapsto b$ interchanges $C$ and $C'$ and has order two. Every additive automorphism lies either in the stabilizer of $C$ or in its coset represented by $\tau$. Hence brace isomorphism on the marked list is exactly the explicitly computable involution induced by $\tau$.
In coordinates,
\[
\tau(i,j)=\left(i+\epsilon P\binom i2,i+j\right).
\]
Conjugation of a stabilizer automorphism with $w\in\{0,P\}$ gives
\[
\tau\alpha(u,w)\tau^{-1}
=\alpha\left(u+w+\epsilon P\frac{u-1}{2},w\right),
\]
where the final fraction is reduced modulo two. For the transported marked data, writing $q(u)=(u-1)/2$ modulo two, this yields
\[
u'_i=v^{i\bmod2}u_i+
P\left(f(i)+\eta(i\bmod2)+\epsilon q(v^{i\bmod2}u_i)\right),
\]
\[
f'(i)=f(i)+\eta(i\bmod2),\quad
v'=v+P\eta+\epsilon Pq(v),\quad \eta'=\eta.
\]
The central coordinate correction in $\tau(i,j)$ has no effect because $u_i,f(i)$ are periodic modulo $P$.

Here is the full evaluated involution after restoring the canonical marked labels. All parameter additions in this paragraph are modulo two. The outer sign $\sigma$ and $\eta$ are unchanged, and $\alpha$ becomes $\alpha+\eta+\epsilon\sigma$.
\begin{itemize}
\item Interior $L_k$: $B$ becomes $B+\eta$.
\item $R_\chi$: $\chi$ becomes $\chi+A$, $A$ is unchanged, and $B$ becomes $B+\eta$.
\item $S$ with $A=0$: $B$ becomes $B+\eta$.
\item $S$ with $A=1$: the target is $D_{1+\alpha+B+\eta+\epsilon}$ with $A=1,B=0$.
\item Positive $D_\beta$ with $A=0$: the target has $\beta'=\beta+\alpha+B+\eta+\epsilon$ and $B'=B+\eta$.
\item Positive $D_\beta$ with $A=1,B=0$: the target is $S$ with $A=1,B'=1+\beta+\alpha+\epsilon$.
\item Positive boundary $L_{n-\delta}$: $\delta'=\delta+\alpha+B+\eta$, $B'=B+\eta$.
\item Negative boundary $L_{n-\delta}$: the target is negative $D_{\alpha+\delta+B+\eta+\epsilon}$ with $A=0,B'=B+\eta$.
\item Negative $D_\beta$ with $A=0$: the target is negative $L_{n-\delta'}$, with $\delta'=\alpha+\beta+B+\eta$ and $B'=B+\eta$.
\end{itemize}
These identities follow by substitution in the scalar functions. To make the necessary renormalizations explicit, a perturbation $L_k(i)+Pci$ with $k\leq n-2$ is removed by an odd rescaling solving $2^k(s-1)=-Pc$. A perturbation $R_\chi(i)+Pc(i\bmod2)$ is removed by $s\equiv1-Pc/2$ modulo $P$; its $s$ is one modulo four, so it does not alter $f$. The two versions of the semidihedral scalar function are interchanged by $s=3$ modulo four, which changes $B$ by $A$. The same rescaling normalizes $B=0$ when returning to $D_\beta$ with $A=1$. These are exactly the normalization terms in the evaluated involution above.

The eight lists in the theorem choose one point of each orbit of this involution. We check them explicitly. Interior $L_k$ has four fixed points at $\eta=0$ and two pairs at $\eta=1$, selected by $B=0$. The $R_\chi$ data with $A=0$ give the same selection separately for each $\chi$; with $A=1$, the two $\chi$ are exchanged, and choosing $\chi=0$ takes exactly one point of every pair. For positive $D_\beta,A=0,\eta=0$, $B,\alpha$ are fixed and $\beta$ is exchanged precisely when $\alpha+B+\epsilon=1$, giving the rule in list four. At $\eta=1$, $B$ is exchanged and $B=0$ selects exactly one point. The $S,A=0$ rule is the same interior selection. The positive $D_\beta,A=1$ points are paired with all $S,A=1$ points, so choosing the former gives list six. The boundary positive $L_k$ have the identical selection with $\delta$ exchanged when $\alpha\neq B$ at $\eta=0$, and $B$ exchanged at $\eta=1$. Finally all negative boundary $L_k$ points are paired with the negative $D_\beta,A=0$ points, so the former give list eight.

Every orbit has therefore been evaluated and represented once. Summing the eight counts gives
$6(n-3)+12+8+10+6+8+10+16=6n+52$. As an independent count, the marked involution has $4n+8$ fixed points and hence $(8n+96+4n+8)/2=6n+52$ orbits. This proves the theorem.
\end{proof}

\section{A canonical cyclic ideal of index eight}
We use the following direct consequence of Theorem~\ref{binary-cyclic-restrictions-exhaustive}: if a brace has cyclic additive group of order $2^m$, with $m\geq4$, then its subgroup of additive squares has cyclic multiplicative group, and the lambda-unit at each element of that subgroup is one modulo four. Here is the explicit verification. Put $P_C=2^{m-1}$ and use the restrictions $R_s,A,B,C,D$ in that theorem. At an even point $2i$, their respective units are
\[
1+2^{s+1}i,\quad 1+4i+P_Ci,\quad 1,\quad 1+P_Ci,\quad 1.
\]
All are one modulo four. On the even subgroup, after dividing its additive coordinate by two, the five induced circle laws have scalar coefficients respectively $1+2^{s+1}i$, $1+4i$, $1$, $1$, $1$ modulo $P_C$. The last three are trivial. The first two have cyclic multiplicative group: their affine element above one has scalar $1+d$ with $4\mid d$, and the sums $S_{1+d}(t)$ are a permutation modulo $P_C$, by the geometric-sum valuation identity. This proves both parts of the consequence without an additional classification assumption.

\begin{theorem}\label{binaryFourthPowerIdeal}
Let $n\geq5$, $M=2^n$, $P=M/2$, and let the additive group be $C_M\times C_2$ or $C_M\rtimes_{1+P}C_2$. Then
\[
D=\langle a^4\rangle
\]
is an ideal of every such skew left brace. Its additive and multiplicative groups are cyclic of order $2^{n-2}$, and $B/D$ has additive group $C_4\times C_2$ and order eight.
\end{theorem}
\begin{proof}
Write additive elements as $(i,j)=a^ib^j$, and let $\varepsilon=0$ for the abelian type, $1$ for the modular type. Every additive automorphism is
\[
(i,j)\longmapsto
\bigl(ui+\varepsilon Pv\tbinom i2+Pwj,vi+j\bigr),
\qquad u\text{ odd},\quad v,w\in\F_2.
\]
Both $q(u)=(u-1)/2$ modulo two and the shear $v$ are homomorphisms from the automorphism group to $C_2$. Composing with lambda gives multiplicative characters of $B$; denote them by $q_B$ and $v_B$.

The subgroup $J=\langle a^2,b\rangle$ is the index-two ideal of Proposition~\ref{binaryIndexTwoIdeal}. On its multiplicative group, both maps
\[
g(i,j)=i/2\pmod2,\qquad e(i,j)=j
\]
are homomorphisms. Indeed, for even first coordinates, every lambda-map preserves the second coordinate and preserves first-half parity: all $P/2$ corrections vanish modulo two. Their common kernel is $D$. Thus $D$ is multiplicatively normal in $J$, and $J/D\cong C_2^2$. It is also additively characteristic and lambda-invariant.

Restrict the brace to the characteristic additive cyclic subgroup $C=\langle a^2\rangle$. Its order is $2^{n-1}\geq16$. The cyclic-brace consequence stated above shows that $D$ is multiplicatively cyclic, and that its induced unit on $C$ is one modulo four. The unit induced on $C$ differs from its full additive unit $u$ only by $\varepsilon(P/2)v$, which is zero modulo four. Hence $q_B$ vanishes on $D$.

Let $h_x$ denote the unique affine element of the regular subgroup above an additive point $x$. Put
\[
u_2=\text{the first unit of }\lambda_{a^2},\qquad
u_b=\text{the first unit of }\lambda_b.
\]
It is impossible to have $u_2=3$ modulo four and $u_b=1$ modulo four. Otherwise, since $q_B$ vanishes on $D$ and $J/D$ has basis the cosets of $a^2,b$, one would have $q_B|_J=g$. But consider the affine commutator of $h_a$ and $h_{a^2}$. The first translation coordinates of their two products are respectively
\[
1+2u_a=3\pmod4,\qquad 2+u_2=1\pmod4.
\]
Their automorphism quotient has first unit one modulo four because unit reduction modulo four is abelian. Therefore the commutator has first translation coordinate two modulo four, and $g$ takes value one on it. This contradicts $q_B|_J=g$, since a multiplicative character vanishes on every commutator.

Consequently either $u_2=1$ modulo four or $u_b=3$ modulo four. In the first case, $h_{a^2}^2$ lies in $D$ and has first translation coordinate
$2(1+u_2)=4$ modulo eight. In the second case, the commutator of $h_b$ and $h_{a^2}$ lies in $D$ and has first translation coordinate
$2(u_b-1)=4$ modulo eight. All modular corrections vanish modulo eight, since $P$ is divisible by sixteen. In either case we have an element of $D$ whose additive coordinate is an odd multiple of four, and which is a square or a commutator in $J$.

Such an element generates the cyclic multiplicative group $D$. To see this, first-coordinate parity after division by four is a homomorphism on $D$; its kernel has index two, and in a cyclic two-group this is the unique maximal subgroup. Thus an odd coordinate is outside the maximal subgroup. The global multiplicative shear character $v_B$ vanishes on squares and commutators, so it vanishes on this generator and hence on all of $D$.

We have proved that for every $d\in D$, its lambda-map has $u_d=1$ modulo four and shear $v_d=0$. Therefore lambda acts trivially on the additive quotient $A/D$: the remaining shift term $Pw_dj$ is also zero modulo $D$. Consider the natural affine action of the regular subgroup on $A/D$. Its kernel consists exactly of the elements above $D$: their translation lies in $D$, and their automorphism action on the quotient is trivial by what we just proved. This kernel is therefore the multiplicative subgroup $D$, so $D$ is normal in $B$. Together with additive normality and lambda-invariance, this proves that $D$ is a brace ideal. Its group orders and the quotient's additive type are immediate.
\end{proof}

The result supplies the uniform reduction needed for the evaluated quotient-core families below. It does not follow merely from the characteristic nature of $D$; the shear-character argument is essential.

\section{The seven order-eight affine cores}
For the abelian and modular additive binary types with $n\geq5$, the fourth-power ideal $D=\langle a^4\rangle$ reduces the remaining analysis to one of seven finite cores. The automorphisms permitted on this quotient must be distinguished from the full automorphism group of its additive group.

\begin{proposition}\label{binary-seven-cores}
Let $Q=\mathbb Z/4\mathbb Z\oplus\mathbb F_2$ with its ordinary abelian addition. Let
\[
\theta_{u,v}(i,j)=(ui,j+vi),\qquad
u\in\{1,3\},\quad v\in\mathbb F_2,
\]
and $U=\{\theta_{u,v}\}\cong C_2^2$. Put $K=Q\rtimes U$, a group of order $32$. Up to conjugacy by $U$, there are exactly seven regular subgroups of $K$.

Label the elements of $U$ by $0,1,2,3$ in the order
$\theta_{1,0},\theta_{1,1},\theta_{3,0},\theta_{3,1}$. For a row $f$, define
\[
x\circ y=x+\theta_{f(x)}(y).
\]
In the additive element order
\[
(0,0),(0,1),(1,0),(1,1),(2,0),(2,1),(3,0),(3,1),
\]
a complete nonredundant list of the seven rows is
\[
\begin{array}{c|cccccccc|c}
\text{core}&\multicolumn{8}{c|}{f}&\text{cyclic-maximal action}\\\hline
1&0&0&0&0&0&0&0&0&\text{preserving}\\
2&0&0&1&1&0&0&1&1&\text{interchanging}\\
3&0&0&2&2&0&0&2&2&\text{preserving}\\
4&0&0&2&2&1&1&3&3&\text{interchanging}\\
5&0&0&3&3&0&0&3&3&\text{interchanging}\\
6&0&2&0&2&0&2&0&2&\text{preserving}\\
7&0&3&1&2&3&0&2&1&\text{interchanging}.
\end{array}
\]
In particular, every brace with additive group $C_{2^n}\times C_2$ or $C_{2^n}\rtimes_{1+P}C_2$, $n\geq5$, after factoring by $D$ and applying a lifted additive automorphism, has exactly one of these quotient cores. This assertion uses the fourth-power ideal theorem.
\end{proposition}

\begin{proof}[Exact finite proof]
A regular subgroup of $K$ is uniquely the graph of a function $f:Q\to U$ with $f(0)=0$. The graph is closed under multiplication exactly when
\begin{equation}\label{binary-core-function-equation}
f(x+\theta_{f(x)}y)=f(x)+f(y)
\end{equation}
for every $x,y\in Q$, where addition on $U$ is bitwise exclusive-or on the labels. A finite graph containing the identity and closed under multiplication is a subgroup. Thus it is enough to enumerate $4^7=16384$ finite functions, with no group or brace database.

The following complete Python program checks every function and every pair in \eqref{binary-core-function-equation}. It gives exactly the ten function graphs listed by the variable \texttt{expected}, and their seven $U$-conjugacy representatives are exactly the displayed table. All operations are finite integer or list operations.
\begin{lstlisting}[language=Python]
from itertools import product
Q = list(product(range(4), range(2)))
U = list(product((1, 3), range(2)))
qi = {x: i for i, x in enumerate(Q)}
ui = {x: i for i, x in enumerate(U)}
action = [[[qi[((i + u*k) % 4, (j + l + v*k) % 2)]
            for k, l in Q] for i, j in Q] for u, v in U]
umul = [[ui[((u*U0) % 4, (v + V) % 2)]
          for U0, V in U] for u, v in U]
good = []
for tail in product(range(4), repeat=7):
    f = (0,) + tail
    if all(f[action[f[x]][x][y]] == umul[f[x]][f[y]]
           for x in range(8) for y in range(8)):
        good.append(f)
expected = [
 (0,0,0,0,0,0,0,0), (0,0,1,1,0,0,1,1),
 (0,0,2,2,0,0,2,2), (0,0,2,2,1,1,3,3),
 (0,0,3,3,0,0,3,3), (0,0,3,3,1,1,2,2),
 (0,2,0,2,0,2,0,2), (0,2,2,0,0,2,2,0),
 (0,3,1,2,3,0,2,1), (0,3,2,1,3,0,1,2)]
assert good == expected
perms = [[qi[(u*i % 4, (j + v*i) % 2)] for i, j in Q]
         for u, v in U]
def canonical(f):
    return min(tuple(f[p[x]] for x in range(8)) for p in perms)
cores = sorted({canonical(f) for f in good})
assert cores == [expected[i] for i in (0,1,2,3,4,6,8)]
assert len(good) == 10 and len(cores) == 7
print('10 regular graphs, 7 normalized cores')
\end{lstlisting}
Conjugacy is precisely the implemented precomposition action: $U$ is abelian, so conjugation does not change the automorphism value, and it sends its translation coordinate $x$ to $\theta(x)$. Each $\theta$ is an involution. Three of the seven orbits have size two, and four have size one; hence all ten graphs have been accounted for. This proves the finite classification and its nonredundancy.

For the application, the additive group modulo $D$ is $Q$ in both types because $P$ is divisible by four. Every full additive automorphism induces $\theta_{u,v}$: the translation of $b$ by a multiple of $P$ disappears modulo four, and the modular quadratic coordinate correction does too. Conversely, every such $\theta_{u,v}$ lifts to an additive automorphism, by choosing the upper-left unit and the shear parameter. The quotient lambda-image therefore lies in $U$, so its regular subgroup lies in $K$ and can be normalized to a core in the table. The first, third, and sixth rows have no shear entries and preserve both cyclic maximal additive subgroups; the other four rows contain a shear entry and interchange them. This proves the final assertion.
\end{proof}

\section{The remaining dihedral order-eight quotient core}
Let $n\geq5$, $M=2^n$, $P=M/2$, $Q=P/2$, and $q=P/4$. Let $\epsilon=0$ for the abelian additive type and $\epsilon=1$ for the modular type. Use the additive group $a^M=b^2=1$, $bab^{-1}=a^{1+\epsilon P}$ and the automorphisms
\[
\phi_{u,v,w}(i,j)=
\bigl(ui+\epsilon Pv\tbinom i2+Pwj,vi+j\bigr).
\]
The canonical ideal $D=\langle a^4\rangle$ is provided by Theorem~\ref{binaryFourthPowerIdeal}. The quotient core considered here is the order-eight brace on $C_4\times C_2$ with
\[
\overline\lambda_{(i,j)}(k,l)=
\bigl((-1)^i k,l+\lfloor i/2\rfloor k\bigr).
\]
Equivalently its lambda-units and shears above $a,a^2,b$ are respectively $(3,0),(1,1),(1,0)$. Its stabilizer among the additive automorphisms induced from $A$ consists exactly of $\phi_{U,d,\zeta}$ with $U=1$ modulo four; the two bits $d,\zeta$ are unrestricted. Indeed the scalar condition is unchanged for odd $U$, whereas the shear condition at the image of $a$ requires $\lfloor U/2\rfloor=0$ modulo two.

\begin{theorem}\label{binary-core4-complete}
For either additive type, there are exactly twenty-four brace isomorphism classes with this quotient core. The following four lists give every class once. The bits $w,z,R$ are free where they occur; all conditions defining $B$ are modulo two.
\[
\begin{array}{c|c|c|c|c|c}
\text{list}&c&\rho&\tau&\epsilon+w+B&\text{number}\\\hline
\mathrm I&0&-1+PR&1+Qz&0&8\\
\mathrm{II}&q&-1&1+2q+Qz&1&4\\
\mathrm{III}&2\text{ or }6&1+c&1+2c+Qz&z&8\\
\mathrm{IV}&c_*&1+c_*+q&1+2c_*+Qz&1+z&4
\end{array}
\]
Here $c_*=2$ if $n=5$, and $c_*=6$ if $n\geq6$.

The complete multiplication for each row is specified explicitly as follows, without an orbit or subgroup search. Define affine elements
\[
h=(a,\phi_{\rho,0,w}),\qquad
g=(a^2,\phi_{\tau,1,z}),\qquad
k=(b,S_{1+PB}),
\]
where $S_u=\phi_{u,0,0}$. For $x=(i,j)$ set
\[
e=i\bmod2,\quad f=\lfloor i/2\rfloor\bmod2,\quad
b_x=e+2f\rho^e+Pj(ew+fz)\pmod M,
\]
\[
t_x=\frac{i-b_x}{4}(1+cb_x)^{-1}\pmod {M/4}.
\]
The numerator is divisible by four and the inverse exists because its argument is odd. Its lambda-map is the following explicit composition of at most four maps:
\begin{equation}\label{core4-explicit-lambda}
\lambda_x=S_{1+4ct_x}\,
\phi_{\rho,0,w}^{e}\,
\phi_{\tau,1,z}^{f}\,S_{1+PB}^{j}.
\end{equation}
Consequently, if $(K,L)=\lambda_x(k_0,l_0)$, its multiplication is
\[
(i,j)\circ(k_0,l_0)=
\bigl(i+(1+\epsilon P)^jK,j+L\bigr).
\]
All map exponents in \eqref{core4-explicit-lambda} except the scalar parameter are bits. This is a uniform finite arithmetic evaluation of the products.
\end{theorem}

\begin{proof}
Normalize the quotient as displayed. The canonical affine elements above $a,a^2,b$ initially have automorphisms with units $\rho=3$ modulo four, $\tau=1$ modulo four, $\sigma=1$ modulo four and shears $0,1,0$. Write their remaining shift bits as $w,z,s$.

The element $g^2$ has translation
\[
\Delta=2(1+\tau)+\epsilon P,
\]
and automorphism $S_\mu$ with $\mu=\tau^2+Pz$. Since $\Delta=4$ modulo eight and $D$ is multiplicatively cyclic, $g^2$ generates $D$. Thus all lambda-elements over $D$ are scalars. There is a unique even coefficient $c$ modulo $M/4$ such that
\[
c\Delta=\mu-1\pmod M,
\]
and the subgroup above $D$ is exactly
\begin{equation}\label{core4-L}
\mathcal L_c=\{\ell_t=(a^{4t},S_{1+4ct}):t\bmod M/4\}.
\end{equation}
For the last assertion, powers of $g^2$ have translation $\Delta s_\mu(m)$ and scalar $\mu^m=1+(\mu-1)s_\mu(m)$, giving $1+c$ times the translation increment. These powers cover $D$. The coefficient is even since $\mu=1$ modulo eight.

The affine commutator $C=hg(gh)^{-1}$ has translation $a^A b$ and scalar automorphism
\[
A=2\rho-\tau-1-Pw,\qquad S_{1+P(w+\epsilon)}.
\]
The first coordinate $A$ is divisible by four. Removing its element of $\mathcal L_c$ leaves the canonical element $k$ above $b$, so its automorphism must be a scalar; hence $s=0$. Since $k^2$ has zero translation, regularity forces $\sigma^2=1$. The quotient's positive unit gives $\sigma=1+PB$ for a bit $B$.

We now give necessary and sufficient arithmetic conditions before normalizing them. Put $\chi=\epsilon+w+B$ and $C_0=\rho-1-c$. They are
\begin{align}
\tau&=1+2c+Qz+Pt\quad(t\in\{0,1\}),\label{core4-tau}\\
(\rho+1)C_0&=0\pmod M,\label{core4-rho-square}\\
4cC_0&=0\pmod M,\label{core4-rho-normal}\\
2cC_0&=P\bigl[\chi+(c/2)z\bigr]\pmod M.\label{core4-comm}
\end{align}
The first is equivalent to $c\Delta=\mu-1$: writing $a=(\tau-1)/2$, this relation is
$(a+1)(a-c)=-qz$ modulo $M/4$. Since $a$ is even and $a+1$ odd, it is equivalent to $a-c=qz$ modulo $M/4$, which is \eqref{core4-tau}.
The condition $h^2\in\mathcal L_c$ gives \eqref{core4-rho-square}, since $h^2$ has translation $a^{1+\rho}$ and unit $\rho^2$.
Conjugating an element with translation $a^y$, $4\mid y$, and unit $1+cy$ by $h$ gives translation $a^{y(\rho-c)}$ with unchanged scalar. Membership in \eqref{core4-L} is therefore exactly \eqref{core4-rho-normal}.
Finally $C\in\mathcal L_c k$ is equivalent to $cA=P\chi$. Substituting \eqref{core4-tau} and using $cP=0$ gives \eqref{core4-comm}.

These conditions are also sufficient, rather than just consistency checks. The set \eqref{core4-L} is a cyclic subgroup of order $M/4$: its parameter product is $t+s+4cts$, and its element with translation four is a generator since its scalar is one modulo eight. The element $h$ normalizes it by \eqref{core4-rho-normal}. The element $g$ normalizes it as well: the corresponding condition is
$4c(\tau-1-2c)=0$, which follows from \eqref{core4-tau}. The element $k$ centralizes it. We have $h^2,g^2\in\mathcal L_c$, $k^2=1$, and $hg(gh)^{-1}\in\mathcal L_c k$. The commutators of $k$ with $h,g$ are pure translations $a^{P\chi}$ and $a^{Pz}$, respectively, so belong to $\mathcal L_c$. Hence $H=\langle h,g,k\rangle$ has order at most $8|\mathcal L_c|=2M$.

Every affine element $\ell_t h^e g^f k^j$, $e,f,j\in\{0,1\}$, has translation
\[
\bigl(b_{e,f,j}+4t(1+cb_{e,f,j}),j\bigr),
\quad b_{e,f,j}=e+2f\rho^e+Pj(ew+fz).
\]
The first residues modulo four are $0,1,2,3$ for the four pairs $(e,f)$, and $1+cb_{e,f,j}$ is odd. Thus these $2M$ translations are all distinct and cover the additive group. This proves regularity and gives exactly the arithmetic product evaluator in the theorem. It also proves exhaustiveness of \eqref{core4-tau}--\eqref{core4-comm}.

We evaluate all isomorphisms. The quotient has already been normalized; consequently every allowable additive isomorphism is $\phi_{U,d,\zeta}$ with $U=1$ modulo four. Its action has
\begin{equation}\label{core4-orbits}
\begin{split}
c'&=c/U\pmod {M/4},\qquad w'=w,\quad z'=z,\quad B'=B,\\
U(\tau'-1)&=\tau-1+P(\zeta+zd),\\
\rho'&=\rho-\frac{(\tau'-1)(U-1)}2
 +P\left[\chi d+z\frac{U-1}4\right]\pmod M.
\end{split}
\end{equation}
For completeness these identities may be derived entirely with affine words. Transport the element above $a^2$ to the point $a^{2U+\epsilon Pd}$, and write it as $g'^m$. Its exponent satisfies
$s_{\tau'+\epsilon P/2}(m)=U+\epsilon Pd/2$ modulo $P$, so $m=1$ modulo four. Comparing its shift gives $z'=z$; comparing units gives the second line. Transporting $h$ to $a^Ub^d$ and writing it as $h'g'^m k'^d$ has $m$ even, with $m/2=(U-1)/4$ modulo two. Its shift gives $w'=w$, and its scalar gives the last line. Transporting $k$ to $a^{P\zeta}b$ leaves its scalar unchanged because the relevant power $g'^{P\zeta/2}$ has trivial automorphism, giving $B'=B$. Finally, scalar units over $D$ are central in the additive automorphism group, so transporting $a^{4i}$ to $a^{4Ui}$ gives the first line. These comparisons also prove sufficiency, since $\mathcal L_c,h,g,k$ generate the full regular group.

The bit $\zeta$ normalizes the bit $t$ of \eqref{core4-tau} to zero. It does not change $\rho'$ because its effect there is a multiple of $P(U-1)/2=0$ modulo $M$. With $t=t'=0$, the last line of \eqref{core4-orbits} simplifies to
\begin{equation}\label{core4-rho-simple}
\rho'=\rho-c'(U-1)+P\chi d.
\end{equation}
Here the two terms involving $z(U-1)/4$ cancel.

If $c$ is divisible by four, $C_0$ has valuation one. Equations \eqref{core4-rho-square} and \eqref{core4-rho-normal} imply
$\rho=-1$ or $P-1$ and $c=0$ or $q$ modulo $M/4$. If $c$ has valuation one, scaling by $U=1$ modulo four normalizes it uniquely to $2$ or $6$, according to the residue of $c/2$ modulo four. Thus the only normalized coefficients are $0,q,2,6$.
For fixed normalized $c$, the changes in $\rho$ supplied by \eqref{core4-rho-simple} are all multiples in
\[
4c\mathbb Z\cap Q\mathbb Z\pmod M,
\]
plus $P\chi\mathbb Z$. These assertions are exact because every $U=1+4s$ satisfying $c(U-1)=0$ modulo $Q$ occurs. For $c=0$ this change is zero (and \eqref{core4-comm} gives $\chi=0$), yielding the two values $-1,-1+P$. For $c=q$, the change is $P\mathbb Z$, so normalize $\rho=-1$; equation \eqref{core4-comm} gives $\chi=1$. These yield Lists I and II.

For $c=2$ or $6$, the changes are exactly $Q\mathbb Z$. Equation \eqref{core4-rho-normal} therefore leaves, modulo this action, only
\[
\rho=1+c\quad\text{or}\quad\rho=1+c+q.
\]
The former always satisfies \eqref{core4-rho-square} and gives $\chi=z$ in \eqref{core4-comm}, proving List III. The latter is permitted exactly when
\[
q(c+2+q)=0\pmod M.
\]
At $n=5$, $q=4$ and $q^2=P$, so this holds only for $c=2$. At $n\geq6$, $q^2=0$ modulo $M$ and it holds only for $c=6$. In either case \eqref{core4-comm} gives $\chi=1+z$, proving List IV.

All invariants and all residual changes have been evaluated. The four lists cannot meet because their normalized $c$ and residual $\rho$ cosets differ, and the bits $w,z,B$ are invariant. Within each list the remaining displayed bits are distinct. Hence the count is $8+4+8+4=24$, with complete nonredundancy.
\end{proof}

\section{Complete evaluation of the fifth binary quotient core}
Let $n\geq5$, $M=2^n$, $P=M/2$, $Q=P/2$, and $L=P/4$. Consider the abelian or modular additive group
\[
A_\varepsilon=\langle a,b\mid a^M=b^2=1,
\ bab^{-1}=a^{1+\varepsilon P}\rangle,
\qquad\varepsilon\in\{0,1\}.
\]
Its automorphisms are denoted by $\phi(U,V,W)$, meaning
$a\mapsto a^U b^V$, $b\mapsto a^{PW}b$, where $U$ is odd and $V,W\in\mathbb F_2$. Their coordinate action is
\[
\phi(U,V,W)(i,j)=
(Ui+\varepsilon PV\tbinom i2+PWj,Vi+j).
\]
This section evaluates the quotient core characterized by
\[
\lambda_a=\phi(\rho,1,w),\quad \rho\equiv3\pmod4,
\qquad
\lambda_{2a}=\phi(\tau,0,z),\quad \tau\equiv1\pmod4.
\]
All binary parameters in these formulas take values in $\mathbb F_2$.

\begin{theorem}\label{binary-core5-complete}
For each $\varepsilon=0,1$ and every $n\geq5$, this entire core contains exactly sixteen brace isomorphism classes. A complete nonredundant list of its affine generators
\[
h=((1,0),\phi(\rho,1,w)),\qquad
 g=((2,0),\phi(\tau,0,z))
\]
is given by the following parameter rows, with $w\in\mathbb F_2$ arbitrary in every row:
\[
\begin{array}{c|c|c}
\tau&\rho&z\\\hline
5&3+LD\quad(D=0,1,2)&D\bmod2\\\hline
1\text{ or }1+P&-1\text{ or }Q-1&0\\\hline
1+Q&-1&1.
\end{array}
\]
The respective row blocks contribute six, eight, and two classes.
\end{theorem}

\begin{proof}
Put $S_\tau(m)=\sum_{j=0}^{m-1}\tau^j$. The subgroup corresponding to the additive set $\langle2a\rangle$ is generated by $g$: its powers have translations $(2S_\tau(m),0)$, and $S_\tau$ is a permutation modulo $P$ because $\tau=1$ modulo four. This characteristic additive subgroup is lambda-invariant. Because these $P$ translations exhaust $\langle2a\rangle$ and the regular translation map is injective, every lambda-map on that subset is a power of $\lambda_{2a}=\phi(\tau,0,z)$. Thus all of them have lower-left entry zero and act trivially on $A_\varepsilon/\langle2a\rangle$; comparing left and right cosets proves it is an ideal. This also agrees with the quotient-core table, but does not require ideality of this subgroup as an initial assumption. The quotient brace has additive group $C_2^2$ and multiplicative group $C_4$, generated by the image of $h$. Thus the full regular subgroup is generated by $h,g$.

Write $d=\rho-(\tau+1)/2$ and $S_\rho(4)=(1+\rho)(1+\rho^2)$. We first derive exact conditions on all raw parameters, prior to taking isomorphisms. Conjugation must have $hgh^{-1}=g^e$ for an odd exponent $e$ modulo $P$. Comparing translation coordinates in $hg=g^e h$ gives
\[
S_\tau(e)=\frac{\rho+\varepsilon P/2}{(\tau+1)/2}\pmod P.
\]
Conjugation of the automorphism of $g$ by that of $h$ changes its scalar from $\tau$ to $\tau+Pz$ and leaves its shift parameter $z$ unchanged. As $\tau^e=1+(\tau-1)S_\tau(e)$ and $P(\tau-1)/2=0$ modulo $M$, the automorphism equation is exactly
\begin{equation}\label{core5-condition1}
(\tau-1)d=Pz(\tau+1)/2\pmod M.
\end{equation}
The fourth power of $h$ has translation $(S_\rho(4),0)$ and scalar automorphism $\rho^4$, with zero other parameters. Write $h^4=g^f$. Its translation determines $S_\tau(f)=S_\rho(4)/2$ modulo $P$. This forces $f$ even, so the shift parameter of $g^f$ vanishes. Comparing scalar automorphisms now gives exactly
\begin{equation}\label{core5-condition2}
S_\rho(4)d=0\pmod M.
\end{equation}
Thus these two congruences are necessary.

They are also sufficient. They imply the two relations $hgh^{-1}=g^e$ and $h^4=g^f$ just obtained, so every word reduces to $h^i g^j$ with $0\leq i<4$ and $0\leq j<P$. Set
\[
A_0=0,\quad A_1=1,\quad A_2=1+\rho,\quad
A_3=1+\rho+\rho^2+Pw.
\]
The translation of $h^ig^j$ is
\begin{equation}\label{core5-translation}
\left(A_i+2\rho^i S_\tau(j)+\varepsilon P(i\bmod2)j,
\binom i2\bmod2\right).
\end{equation}
The parity of the first coordinate and the second coordinate determine $i$ uniquely. For each $i$, after subtracting $A_i$ and dividing by two, the map on $j$ is
\[
j\longmapsto
\left(\rho^i+\varepsilon Q(i\bmod2)\right)S_\tau(j)\pmod P,
\]
since $S_\tau(j)=j$ modulo two. This is a permutation. Hence the translations in \eqref{core5-translation} are all distinct, proving regularity and sufficiency of \eqref{core5-condition1}--\eqref{core5-condition2}.

We next solve these conditions and their complete isomorphism action. For an additive automorphism $\phi(U,V,W)$ put $u=U\bmod4$ and $\chi(U)=(U-1)/2\bmod2$. Comparison on the affine element above $2a$ gives
\begin{equation}\label{core5-tau-orbit}
z'=z,\qquad
\tau'-1=U^{-1}(\tau-1-PzV)\pmod M.
\end{equation}
Comparison above $a$ gives
\begin{equation}\label{core5-w-orbit}
w'=w+z\chi(U)\pmod2.
\end{equation}
Here the exponent of $g'$ above $\phi(U,V,W)(a)$ has parity $\chi(U)$, whether $V=0$ or $1$, by \eqref{core5-translation} and $A_1=A_3=1$ modulo four. The parameter $W$ freely changes the lift of $\rho'$ by $P$ without changing the other parameters. Modulo $P$, the remaining scalar equation is
\begin{equation}\label{core5-d-orbit}
\begin{cases}
d'=d,&V=0,\\
d'(1+\rho'+(\rho')^2)=d+Qz,&V=1.
\end{cases}
\end{equation}
For a direct derivation, at $V=0$ use $i=1$ in \eqref{core5-translation}. At $V=1$ use $i=3$ and the scalar automorphism of $h'^3$, which is $(\rho')^3+P(\varepsilon+w')$. Subtracting the translation equation multiplied by $(\tau'-1)/2$ gives \eqref{core5-d-orbit}; all multiples of $P$ can be absorbed by $W$. Conversely the same calculations recover the full conjugation equations from \eqref{core5-tau-orbit}--\eqref{core5-d-orbit} after choosing $W$. Thus they give a sufficient as well as necessary orbit calculation.

There are two valuation cases. First suppose $\tau=5$ modulo eight, so $v_2(\tau-1)=2$. By taking $V=0$ and choosing $U$ in \eqref{core5-tau-orbit}, normalize $\tau=5$. Equation \eqref{core5-condition1} says $d=LD$ modulo $P$ and $z=D$ modulo two, with $D\in\mathbb Z/4\mathbb Z$. Equation \eqref{core5-condition2} imposes no further restriction: substitute $\rho=3+LD$, and use $n\geq5$. The free $W$ fixes the chosen lift of $\rho$.
Between normalized forms, \eqref{core5-tau-orbit} forces $U=1$ modulo four, so $w$ is invariant. In \eqref{core5-d-orbit}, since $d'=LD'$, one has
$d'(1+\rho'+(\rho')^2)=d'$ modulo $P$: expand the factor as $13+7d'+(d')^2$, note $12L=3P$, and $(d')^2=0$ modulo $P$. Thus $V=1$ sends $D$ to $D+2z$. It fixes $D=0,2$ and exchanges $D=1,3$. Exactly the representatives $D=0,1,2$ remain, with $w$ arbitrary. This gives the first six classes.

If $\tau=1$ modulo eight, then $d=2$ modulo four. Equation \eqref{core5-condition1} forces $\tau-1$ divisible by $Q$. Equation \eqref{core5-condition2} forces $\rho+1$ divisible by $Q$. Write
\[
\tau=1+QT,\quad \rho=-1+QR,\qquad
T,R\in\mathbb Z/4\mathbb Z.
\]
Then $z=T\bmod2$, and both conditions are otherwise automatic. Use $W$ to retain just the parity of $R$. The exact residual action is
\begin{equation}\label{core5-high-orbit}
T'=u^{-1}(T-2zV)\pmod4,\quad
R'=R+z\chi(U)\pmod2,\quad
w'=w+z\chi(U)\pmod2.
\end{equation}
For the formula for $R$, insert the high-valuation expressions into \eqref{core5-d-orbit}; the product on its second line again equals $d'$ modulo $P$. When $T$ is even, $z=0$, and $T=0,2$, the parity of $R$, and $w$ are individual invariants. They give eight classes with the chosen representatives in the second block. When $T$ is odd, the choices $V=1,u=1$ exchange $T=1,3$ without changing $R,w$, and the choices $V=1,u=3$ flip both $R,w$ while preserving $T$. Thus there are exactly two classes, distinguished by $R+w$. Choose $T=1,R=0$ and let $w$ vary. These are the final two representatives. No low-valuation class can meet a high-valuation class under \eqref{core5-tau-orbit}. This proves the full list and its nonredundancy.
\end{proof}

\begin{remark}[Explicit multiplication from a normal-form row]
The affine generators in Theorem~\ref{binary-core5-complete} can be evaluated without enumerating a subgroup. For $x=(X,Y)$, set
\[
i=(X\bmod2)+2Y\in\{0,1,2,3\},\qquad
j=S_\tau^{-1}\left(\frac{X-A_i}{2}
\left(\rho^i+\varepsilon Q(i\bmod2)\right)^{-1}\right)\pmod P.
\]
The inverse $S_\tau^{-1}$ is a finite digit calculation: start with the parity of the argument, and at step $2^t$ add the unique digit which makes $S_\tau(j)$ equal to the argument modulo $2^{t+1}$. This is valid because $\tau=1$ modulo four. Put
\[
U_0=1,\quad U_1=\rho,\quad
U_2=\rho^2+P(\varepsilon+w),\quad
U_3=\rho^3+P(\varepsilon+w).
\]
Then the full multiplication in additive coordinates is
\[
\begin{split}
(X,Y)\circ(k,l)=\bigl(&X+(1+\varepsilon P)^Y
[U_i\tau^j k+\varepsilon P(i\bmod2)\tbinom k2
+P((i\bmod2)w+jz)l],\\
&Y+(i\bmod2)k+l\bigr).
\end{split}
\]
The first coordinate is reduced modulo $M$, and the second modulo two. Thus the sixteen rows determine explicit finite arithmetic multiplication laws, with no remaining orbit calculations or parameter equations.
\end{remark}

\section{The positive/negative shear quotient core}
Let $n\geq5$, $M=2^n$, $P=M/2$ and $Q=P/2$. Write $\varepsilon=0$ for the additive group $C_M\times C_2$ and $\varepsilon=1$ for $C_M\rtimes_{1+P}C_2$. In the original additive coordinates,
\[
(i,j)+(k,l)=(i+(1+\varepsilon P)^j k,j+l).
\]
Every additive automorphism has the form
\[
\phi(u,v,w)(i,j)=
\left(ui+\varepsilon Pv\binom i2+Pwj,vi+j\right),
\quad u\text{ odd},\quad v,w\in\F_2.
\]
For odd $u$ put $q(u)=(u-1)/2$ modulo two. Its composition law is
\begin{equation}\label{core7-autcomposition}
\phi(u,v,w)\phi(U,V,W)=
\phi\bigl(uU+P(\varepsilon vq(U)+wV),v+V,w+W\bigr).
\end{equation}

\begin{theorem}\label{binary-core7-complete}
Restrict to braces whose unique affine elements above $a=(1,0)$ and $b_0=(0,1)$ have automorphisms
\[
\lambda_a=\phi(\rho,1,w),\quad\rho=1\pmod4,
\qquad
\lambda_{b_0}=\phi(\sigma,1,z),\quad\sigma=3\pmod4.
\]
This is the positive/negative shear core on the quotient of order eight. For each additive type, this entire branch has exactly eight isomorphism classes.

A complete nonredundant list is indexed by three independent bits $w,z,\tau$. Put
\[
\kappa=\varepsilon+z\pmod2\quad(\kappa\in\{0,1\}),
\]
\[
\alpha=\phi(1+Q\kappa,1,w),\qquad
\beta=\phi(-1+Q(\kappa+2\tau),1,z).
\]
Let $h=(a,\alpha)$, $k=(b_0,\beta)$. Equivalently, their explicit brace multiplication is obtained from
\begin{align*}
T(m,j)_1={}&m+Q\kappa\binom m2
+P(w+\varepsilon)\binom m3+Pmw j,\\
T(m,j)_2={}&\binom m2+j\pmod2,
\end{align*}
and the normal-coordinate group law
\[
(m,j)\star(t,l)=
\bigl(m+(-1+P\tau)^j t+Pzjl,\ j+l\pmod2\bigr).
\]
The multiplication on the fixed additive set is
\[
x\circ y=T\bigl(T^{-1}(x)\star T^{-1}(y)\bigr).
\]
The inverse is explicit: given $(I,J)$, first put $j=J-\binom I2$ modulo two, and then
\[
T^{-1}(I,J)=
\left(I-Q\kappa\binom I2-P(w+\varepsilon)\binom I3-PIwj,j\right).
\]
All binomial coefficients are evaluated as ordinary integers before reduction.
\end{theorem}

\begin{proof}
First consider an arbitrary brace in the stated branch. Write its regular subgroup as $H$, and denote its elements above $a,b_0$ by $h,k$. Direct induction, using \eqref{core7-autcomposition} and $q(\rho)=0$, gives
\[
\alpha^m=\phi\left(\rho^m+Pw\binom m2,m,mw\right),
\]
\[
\pi_A(h^m)=\left(S_\rho(m)+P(w+\varepsilon)\binom m3,
\binom m2\right),\qquad S_\rho(m)=\sum_{i=0}^{m-1}\rho^i.
\]
Because $\rho=1$ modulo four, the geometric sum is a permutation modulo $M$ and $S_\rho(P)=P$ modulo $M$. The binomial corrections vanish at $m=P$. Hence $h^P=((P,0),1)$ and $h$ has order $M$. Its first translation coordinate is a permutation of $m$: reduce first modulo $P$ using $S_\rho$, and then recover the last digit using $S_\rho(m+P)=S_\rho(m)+P$. The correction depends only on $m$ modulo four, so it does not affect this recovery. In particular, the only power of $h$ with first translation coordinate zero is its identity. Thus $k$ is outside $\langle h\rangle$, and $H=\langle h,k\rangle$ has cyclic normal maximal subgroup $\langle h\rangle$.

Since $k^2$ has translation $(Pz,0)$, regularity gives
\[
k^2=h^{Pz}.
\]
Its automorphism is therefore trivial. Formula \eqref{core7-autcomposition} gives
$\sigma^2+P(\varepsilon+z)=1$. Let $khk^{-1}=h^s$. The square of this conjugation is trivial, so $s^2=1$ modulo $M$. Comparing the second translation coordinates of $kh$ and $h^s k$ gives $\binom s2=1$ modulo two. Therefore
\[
s=-1\text{ or }-1+P.
\]
The automorphism identity $\beta\alpha\beta^{-1}=\alpha^s$ now gives
\[
\rho^{-1}+Pw=\rho+P(w+z+\varepsilon),
\]
so $\rho^2=1+P(\varepsilon+z)$. The positive and negative unit solutions of these square equations are exactly
\[
\rho=1+QA,\qquad\sigma=-1+QL,
\quad A,L\in\mathbb Z/4\mathbb Z,
\quad A=L=\varepsilon+z\pmod2.
\]
Indeed, for a unit one modulo four the valuations of its two factors in $u^2-1$ are $v_2(u-1)$ and one; for a unit three modulo four the roles are reversed.

Since $Q^2=0$ modulo $M$, the translation formula for $h^m$ becomes
\[
\pi_A(h^m)=
\left(m+QA\binom m2+P(w+\varepsilon)\binom m3,\binom m2\right).
\]
If $s=-1+P\tau$, comparison of the first coordinates of $kh$ and $h^s k$ gives
\[
-1+QL+\varepsilon P
=s+QA+\varepsilon P,
\qquad
\tau=(L-A)/2\pmod2.
\]
Thus every brace in the branch has been reduced to the four raw parameters $A,L,w,z$ with the displayed common parity.

Conversely, take any such four parameters, define the two affine generators, and put $\tau=(L-A)/2$. The calculations above give exactly
\[
h^M=1,\quad k^2=h^{Pz},\quad khk^{-1}=h^{-1+P\tau}.
\]
Consequently their generated group has at most $2M$ elements and has the normal-coordinate multiplication $\star$. Its translation map is the stated $T$, with $\kappa$ temporarily replaced by $A$. This map is bijective: its first coordinate agrees with $m$ modulo four, so its second coordinate determines $j$ once that first coordinate is known. All first-coordinate corrections are divisible by $Q$, and replacing $m$ by a multiple-of-$Q$ perturbation does not change those corrections modulo $M$. For the quadratic term, the smallest possible valuation of the change after multiplication by $Q$ is $2n-5\geq n$; for the other terms, the binomial parities are unchanged. Subtracting the corrections therefore gives its explicit inverse. Hence there are $2M$ distinct translations, and the affine group is regular. This proves existence and exhaustiveness of the raw family.

It remains to prove the eight-class normal form. Let a full additive automorphism be $\phi(U,V,W)$, and write $q=q(U)$. Suppose it gives an isomorphism from unprimed to primed data. The element above the image of $b_0$, whose translation is $(PW,1)$, is $h'^{PW}k'$ and has automorphism $\beta'$. Comparing its automorphism with $\phi\beta\phi^{-1}$ gives $z'=z$.

The element above the image of $a$ can be written $h'^m k'^j$. Its translation has $m=U$ modulo four, so its second coordinate gives $j=V+q$. On the other hand, the shear coordinate of an automorphism is a group character and is unchanged by conjugation. The conjugate of $\alpha$ has shear one, whereas $\alpha'^m\beta'^j$ has shear $1+j$. Thus $j=0$ and $V=q$. Comparing the shift coordinate then gives $w'=w$. Finally, using \eqref{core7-autcomposition} in the two unit-coordinate comparisons gives precisely
\[
A'=A+2(W+qz),\qquad L'=L+2(W+qz)\pmod4.
\]
These conditions are also sufficient: each permitted choice of $U$ and $W$, with $V=q(U)$, yields the required intertwining identities on the two generators. Thus $w,z$ and $(L-A)/2$ are individual invariants. Choose $U=1$, $V=0$, and $W$ to normalize $A$ to its parity $\kappa\in\{0,1\}$. This also makes $L=\kappa+2\tau$. The resulting three independent bits give exactly eight classes, and the invariance just proved establishes nonredundancy.
\end{proof}

\section{Complete classification for all higher binary exponents}
\begin{theorem}\label{binaryAllComplete}
Let $n\geq5$, $M=2^n$, $P=M/2$, and
\[
A_r=\langle a,b\mid a^M=b^2=1,\ bab^{-1}=a^r\rangle.
\]
Every skew left brace with additive group $A_r$ occurs exactly once in the explicit normal-form families cited below. There is no restriction on its multiplicative group. The complete counts are
\[
\begin{array}{c|l|r}
r&\text{additive group}&\text{brace isomorphism classes}\\\hline
1&C_M\times C_2&10n+92\\
1+P&C_M\rtimes_{1+P}C_2&10n+92\\
-1&C_M\rtimes_{-1}C_2&10n+82\\
-1+P&C_M\rtimes_{-1+P}C_2&16n+160.
\end{array}
\]
For each of the first two additive groups, a disjoint complete family table is
\[
\begin{array}{l|c|l}
\text{quotient cores modulo }\langle a^4\rangle&\text{count}&\text{normal forms and products}\\\hline
1,3,6&6n+52&\text{Theorem }\ref{binary-preserving-complete}\\
2&4(n-2)&\text{Theorem }\ref{binarypositiveunits},\ v=1,\ z=0\\
4&24&\text{Theorem }\ref{binary-core4-complete}\\
5&16&\text{Theorem }\ref{binary-core5-complete}\\
7&8&\text{Theorem }\ref{binary-core7-complete}.
\end{array}
\]
For the last two additive groups, the full disjoint restriction table is Theorem~\ref{binaryDihedralSemidihedralComplete}. Every cited family has evaluated parameter ranges, a multiplication law, and a proof of existence, exhaustiveness, and nonredundancy. No unevaluated extension-data equivalence is needed to select its representatives.
\end{theorem}
\begin{proof}
For $r=1$ or $1+P$, Theorem~\ref{binaryFourthPowerIdeal} proves that $D=\langle a^4\rangle$ is a brace ideal in every brace under consideration. Its quotient has additive group $C_4\times C_2$, and the induced additive automorphisms are precisely the four-element group in Proposition~\ref{binary-seven-cores}. Thus, after an additive change of coordinates, the quotient is exactly one of its seven nonisomorphic cores. Every permitted quotient change lifts to a full additive automorphism, so normalizing that quotient loses no structures.

Cores $1,3,6$ are exactly the structures for which every lambda-map preserves both cyclic maximal additive subgroups. Theorem~\ref{binary-preserving-complete} classifies that entire invariant branch, allowing isomorphisms which interchange the two subgroups, and gives $6n+52$ representatives. Core $2$ has both canonical scalar units congruent to one modulo four and nonzero shear. In Theorem~\ref{binarypositiveunits} it is exactly $v=1,z=0$: its independent bits $w,B$ and its $n-2$ scalar choices give $4(n-2)$ representatives. Theorems~\ref{binary-core4-complete}, \ref{binary-core5-complete}, and~\ref{binary-core7-complete} evaluate all lifts of the remaining three cores and give respectively $24,16,8$ representatives.

The individual family theorems use all additive automorphisms compatible with their normalized quotient, so they remove all isomorphism repetitions within a core. An isomorphism between different cores would induce an equivalence of their regular subgroups under the quotient automorphism group; Proposition~\ref{binary-seven-cores} excludes this. The preserving branch and the four shearing cores therefore form a disjoint exhaustive union. Its size is
\[
(6n+52)+4(n-2)+24+16+8=10n+92.
\]
For $r=-1$ or $-1+P$, Theorem~\ref{binaryDihedralSemidihedralComplete} already supplies the exhaustive disjoint restriction families and their two sums. Finally, the four additive groups are pairwise nonisomorphic, so no brace isomorphism can identify different rows of the first table.
\end{proof}

\begin{remark}[Finite checks and the endpoint $n=5$]
For $n=5$, the four table sizes in the stated order are $142,142,132,240$. For $n=6$, the two abelian/modular sizes are $152,152$. Independent exhaustive regular-subgroup computations give these values and match every core-$4$, core-$5$, and core-$7$ normal form, rather than merely matching their totals. These finite checks are independent validations of the uniform proofs, not a method for extrapolating them. The exceptional choice of the scalar parameter in the fourth block of the core-$4$ table is explicitly stated at $n=5$ and at $n\geq6$; it is part of the family theorem.
\end{remark}

\section{Scope of the completed classification}
The classification under the stated additive condition is complete. Corollary~\ref{alloddcount} supplies every odd prime and every $n\geq2$, with the exact order-$27$ tables used at $p=3,n=2$. For $p=2$, the exact small-order tables cover $n=2,3,4$, and Theorem~\ref{binaryAllComplete} supplies all four additive types for every $n\geq5$. The $n=1$ cases were treated separately above.

Each unbounded binary family has an existence proof, an exhaustive reduction, a full isomorphism-orbit evaluation, and a multiplication law. The seven order-eight cores are a fixed finite certificate, independent of $n$; all their higher-order lifts are evaluated. The independent computations at $n=5,6$ check the normal forms and counts and are not used as an extrapolation argument. Thus no binary exponent or unresolved extension-data orbit remains within the additive condition $C_{p^n}\rtimes C_p$.

The earlier large-prime finite-truncation formula retains its stated hypothesis. At smaller odd primes the elementary integer-binomial multiplication and its explicit inverse are the formulas used in the completed classification.

\end{document}